\documentclass[11pt,a4paper]{article}

\usepackage[T1]{fontenc}
\usepackage{times}
\usepackage{amsmath}
\usepackage{amsthm,amssymb,bm}
\usepackage{algorithm,algpseudocode}
\usepackage{tikz-cd}
\usepackage{microtype}
\usepackage[english]{babel}
\usepackage[margin=1.0in]{geometry}
\usepackage[hypertexnames=false,bookmarksnumbered=true,bookmarksopen=true,bookmarksopenlevel=1,bookmarksdepth=2,linktoc=all,colorlinks=true,linkcolor=blue,citecolor=blue,urlcolor=blue]{hyperref}

\numberwithin{equation}{section}
\newcommand{\md}{\mathrm{d}}

\newtheoremstyle{statement}{\topsep}{\topsep}{\itshape}{}{\bfseries}{.}{0.5em}{}
\newtheoremstyle{description}{\topsep}{\topsep}{\normalfont}{}{\bfseries}{.}{0.5em}{}
\theoremstyle{statement}
\newtheorem{theorem}{Theorem}[section]
\newtheorem{corollary}[theorem]{Corollary}
\newtheorem{lemma}[theorem]{Lemma}
\newtheorem{proposition}[theorem]{Proposition}
\theoremstyle{description}
\newtheorem*{assumption}{Assumption}
\newtheorem{remark}[theorem]{Remark}

\makeatletter
\def\institute#1{\gdef\@institute{#1}}
\gdef\@institute{}
\def\email#1{{Email: \ttfamily #1}}

\renewcommand\maketitle{\par
  \begingroup
    \renewcommand\thefootnote{\@fnsymbol\c@footnote}
    \newpage
    \null
    \begin{center}
      {\Large\bfseries \@title\par}\vskip0.6truecm
      \normalsize\@date
    \end{center}
    \vskip 0.8cm
    \setbox\@tempboxa\hbox{\large\bfseries\quad1}
    \@tempdimb\wd\@tempboxa
    \@tempdima\linewidth\advance\@tempdima by -2\@tempdimb
    \noindent\hspace{\@tempdimb}%
    \begin{minipage}{\@tempdima}
      {\large\bfseries\@author}\par
      \vskip 1em
      \normalfont\small\rmfamily
      \@institute
    \end{minipage}
    \par
    \vskip 1.5em
    \thispagestyle{empty}\@thanks
  \endgroup
  \setcounter{footnote}{0}
}

\renewenvironment{abstract}{
  \setbox\@tempboxa\hbox{\bfseries\large\quad1}
  \@tempdimb\wd\@tempboxa
  \@tempdima\linewidth\advance\@tempdima by -2\@tempdimb
  \noindent\hspace{\@tempdimb}%
  \begin{minipage}{\@tempdima}
  \subsection*{\abstractname}\small\parindent1em\ignorespaces
}{
  \end{minipage}\par\vskip1em
}
\def\keywords#1{\@tempdimb\parindent\parindent0em
  \vspace{1em}{\small\textit{Keywords:} #1}
  \parindent \@tempdimb}

\renewcommand\section{\@startsection {section}{1}{\z@}
                                   {-3ex \@plus -1ex \@minus -.2ex}
                                   {2ex \@plus.2ex}
                                   {\normalfont\large\bfseries}}
\renewcommand\subsection{\@startsection{subsection}{2}{\z@}
                                     {-2ex\@plus -1ex \@minus -.2ex}
                                     {0.8ex \@plus .2ex}
                                     {\normalfont\normalsize\bfseries}}

\newcommand{\ps@MHheadings}{
  \renewcommand{\@oddhead}{{\leftmark}\hfil\hyperref[sec:contents]{\textbf{\thepage}}}
  \renewcommand{\@oddfoot}{}
}
\makeatother

\begin{document}
\allowdisplaybreaks
\date{\today}
\title{Cumulative collisions and quantitative chaos in Kac's program}
\author{Kai Du}
\institute{Shanghai Center for Mathematical Sciences, Fudan University, Shanghai, China. \\
\email{kdu@fudan.edu.cn}}

\maketitle
\thispagestyle{empty}

\begin{abstract}
This paper quantifies the propagation of chaos in the Boltzmann--Kac model for a class of soft potentials without angular cutoff, including inverse power laws with $-3<\gamma\le-1$.
For product data satisfying Gaussian and logarithmic derivative bounds, the relative entropy per particle with respect to the Boltzmann product law is $O_T(N^{-1}\log^4 N)$ on $[0,T]$.
For each fixed kernel, this quantity can be as large as $cN^{-1}\log^3 N$ at times tending to zero, even against the best product law.
The proof rests on a finite-rate regularization by cumulative collisions. Each jump captures the net effect of infinitely many deflections of an isolated pair over an exponential time of mean $h$. This adds only $O_T(h)$ to the bound.

\end{abstract}

\phantomsection\label{sec:contents}
\pdfbookmark[1]{Contents}{CBKcontents}
\setcounter{tocdepth}{1}
\begingroup
\small
\tableofcontents
\endgroup

\section{Introduction}\label{sec:introduction}

Boltzmann's derivation of his kinetic equation in 1872~\cite{Boltzmann1872} rested on what is now known as the hypothesis of molecular chaos, or \emph{Sto{\ss}zahlansatz}.
For a spatially homogeneous gas in three dimensions, the Boltzmann equation for the velocity density $f_t$ reads
\begin{equation}\label{eq:boltzmann}
 \partial_t f_t=\mathcal{Q}_{\rm B}(f_t,f_t)
 :=\int_{\mathbb R^3}\!\int_{\mathbb S^2}
 [f_t(v')f_t(w')-f_t(v)f_t(w)]\,B(r,\omega\cdot\sigma)\,\md\sigma\,\md w.
\end{equation}
The hypothesis of molecular chaos enters through the product $f_t(v)f_t(w)$ for the incoming velocities.
The incoming relative velocity $v-w=r\omega$ has magnitude $r=|v-w|$ and direction $\omega\in\mathbb S^2$.
An elastic collision preserves $r$ and changes the direction from $\omega$ to $\sigma$.
For two molecules of unit mass, the outgoing velocities are
\[
v'=\frac{v+w}{2}+\frac r2\sigma,\qquad w'=\frac{v+w}{2}-\frac r2\sigma .
\]
Here $B$ is the collision kernel and $\md\sigma$ is surface measure on $\mathbb S^2$.

\smallskip

Deriving the Boltzmann equation from Newton's laws is a central problem of kinetic theory.
For hard spheres in the Boltzmann--Grad limit, Lanford~\cite{Lanford1975} justified this passage for short times, and Deng--Hani--Ma~\cite{DHM} extended the result to any finite interval on which the Boltzmann solution satisfies their regularity and decay assumptions.
Deng--Jiang--Wu~\cite{DJW} proved a quantitative analogue for a class of finite-range repulsive potentials.
For truncated inverse power potentials more singular at the origin than the Coulomb potential, Le Bihan~\cite{LeBihan} derived the linearized Boltzmann equation without angular cutoff from equilibrium fluctuations.

Kac~\cite{Kac1956} took a different approach to Boltzmann's hypothesis of molecular chaos.
He replaced Newtonian dynamics with a stochastic model of binary collisions.
Suppose that for every fixed $k$ the joint law of $k$ initial velocities converges weakly to $f_0^{\otimes k}$ as $N\to\infty$.
Does this factorization persist at later times despite the correlations that collisions can create?
This is the problem of \emph{propagation of chaos}, another central question in kinetic theory.
The quantitative question here concerns the full system. How much relative entropy can collisions generate with respect to $f_t^{\otimes N}$ over a finite time interval?

\subsection{The Boltzmann--Kac model}\label{sec:bk}

In Kac's original model, particles have scalar velocities and collide in randomly chosen pairs.
In three dimensions, the Boltzmann--Kac (BK) model is a pure-jump Markov process on the velocity space $\mathbb R^{3N}$.
Given $\bm v=(v_1,\ldots,v_N)$, let $\bm v^{ij,\sigma}$ be the configuration obtained by replacing $v_i,v_j$ with the outgoing velocities $v',w'$ defined above.
The generator is
\begin{equation}\label{eq:bk}
 \mathcal{L}_N=\frac1{N-1}\sum_{i<j} \mathcal{L}_{ij},
 \qquad
 \mathcal{L}_{ij}\Phi(\bm v)
 =\int_{\mathbb S^2}
 [\Phi(\bm v^{ij,\sigma})-\Phi(\bm v)]\,B(r,\omega\cdot\sigma)\,\md\sigma .
\end{equation}
Here $v=v_i$, $w=v_j$, and the pair generator is set to zero at $r=0$. Each collision conserves momentum and energy.
In~\eqref{eq:boltzmann} and~\eqref{eq:bk}, azimuthal averaging precedes removal of the grazing cutoff (\S\ref{sec:resolvent}).

\smallskip

\noindent\textbf{Propagation of chaos.}
For exchangeable BK laws, propagation of chaos means that the convergence of marginals above persists at each time $t$ with $f_0$ replaced by the solution $f_t$ of~\eqref{eq:boltzmann}.
Kac~\cite{Kac1956} proved propagation of chaos for his one-dimensional model.
On the sphere of fixed momentum and energy, Mischler--Mouhot~\cite{MM} proved quantitative propagation of chaos uniformly in time for hard spheres and for Maxwell molecules with or without angular cutoff.
Cortez--Fontbona~\cite{CF} obtained polynomial rates in $W_2$ for Maxwell molecules. For hard potentials with a moderate angular singularity, see Heydecker~\cite{Heydecker} and Liu--Xu--Zhang~\cite{LXZhard}.

Kac's program also seeks to explain Boltzmann's $\mathcal H$-theorem (Remark~\ref{rem:h-theorem}) and the approach to equilibrium through the particle dynamics.
Weak convergence of all fixed marginals does not by itself imply convergence of the entropy per particle.
On Kac's sphere, \emph{entropic chaos} in the sense of Carlen--Carvalho--Le Roux--Loss--Villani~\cite{CCLRV} requires this additional convergence relative to equilibrium.
Mischler--Mouhot~\cite{MM} also considered a time-dependent reference law, the product $f_t^{\otimes N}$ conditioned on the prescribed momentum and energy.
In this formulation the relative entropy per particle must tend to zero as $N\to\infty$.
Carrapatoso~\cite{Carrapatoso} proved propagation of this property for cutoff Maxwell molecules and observed that the argument extends to hard spheres.

Soft potentials without angular cutoff have two singularities, one at grazing incidence and the other at zero relative speed, where the factor $r^\gamma$ diverges.
For inverse power laws and product data on $\mathbb R^{3N}$, Fournier--Mischler~\cite{FM} ($-2<\gamma<0$) and Tabary~\cite{Tabary} ($-3<\gamma\le-2$) constructed Kac systems for which chaos propagates and the entropy per particle converges at each fixed time.
For $-1<\gamma<0$ and milder angular singularities, Xu~\cite{Xu} and Liu--Xu--Zhang~\cite{LXZ} obtained polynomial Wasserstein rates for the empirical measure of a cutoff Nanbu system and a non-cutoff Kac system, respectively. For $-2<\gamma<-1$, Salem~\cite{Salem} proved qualitative convergence of a perturbed Nanbu system when $\gamma+2s>0$ in the notation of \S\ref{sec:kernel}.

How many particles can be observed at once? For bounded collision kernels, Paul--Pulvirenti--Simonella~\cite{PPS} obtained an $L^1$ bound of order $k^2/N$ on finite time intervals. For spatially delocalized collisions, including the homogeneous case, Nguyen~\cite{Nguyen} proved $L^1$ convergence for every $k=o(N)$, uniformly on finite intervals. The hypotheses include weighted $L^2$ bounds on the initial density ratio, uniform in $N$, and on the two-body collision term divided by $f_t^{\otimes2}$, uniform in time.
For each fixed non-cutoff kernel studied here, the two beams of Proposition~\ref{prop:lower} violate the \hyperlink{square-obstruction}{corresponding two-body bound}~\cite[Eq.~(1.14)]{Nguyen}. At times tending to zero, the marginal of order $k=\lfloor N/(\log N)^{3/2}\rfloor$ stays a positive $L^1$ distance from every product law (Remark~\ref{rem:chaos}).

\subsection{The cumulative Boltzmann--Kac model}\label{sec:cbk}

Without angular cutoff, even an isolated pair can undergo infinitely many deflections in finite time. The \emph{cumulative Boltzmann--Kac model} (CBK) uses the pair's transition over a positive time (Lemma~\ref{lem:binary-kernel}) as a single update.
At each ring of an independent Poisson clock of rate $N/(2h)$, $h>0$, an unordered pair $\{i,j\}$ is chosen uniformly.
It scatters in isolation for an independent exponential time $\tau_h$ of mean $h$, with no advance of the clock. Only the final velocities are recorded.
The pair transition is the \emph{binary collision resolvent}
\[
\mathcal{P}_{ij,h}=\mathbb E[e^{\tau_h \mathcal{L}_{ij}}]
 =\int_0^\infty e^{-u}e^{uh\mathcal{L}_{ij}}\,\md u = (\mathrm{Id}-h\mathcal{L}_{ij})^{-1}.
\]
Each pair is selected at rate $1/((N-1)h)$. The generator of the CBK model is therefore
\begin{equation}\label{eq:cbk}
\mathcal{L}_{N,h}=\frac1{N-1}\sum_{i<j}\bar{\mathcal{L}}_{ij}^{h},
 \qquad \bar{\mathcal{L}}_{ij}^{h}=\frac{\mathcal{P}_{ij,h}-\mathrm{Id}}{h}=\mathcal{L}_{ij}\mathcal{P}_{ij,h}.
\end{equation}
This is the Yosida approximation applied to each binary generator before summation.
The CBK model has the same conservation laws and permutation symmetry as the BK model.
For fixed $N$, kernel and initial density, the CBK density converges in $L^1$ to the BK density as $h\downarrow0$, uniformly on bounded time intervals (Lemma~\ref{lem:fixed-n}).

\smallskip

\noindent\textbf{Why an exponential time?}
Suppose the incoming joint density $F_{\rm in}$ is exchangeable. Conditional on the chosen pair $\{i,j\}$, the outgoing density $F_{\rm out}$ generally singles out those two labels. Returning to $F_{\rm in}$ lets the proof average over all possible partners under one exchangeable law.

For an exponential duration, the density at the end of the update equals the expected occupation density divided by the mean duration,
\[
F_{\rm out}=\mathcal{P}_{ij,h} F_{\rm in}
 =\mathbb E\big[e^{\tau_h\mathcal L_{ij}}F_{\rm in}\big]
 =\frac1h\,\mathbb E\!\int_0^{\tau_h} e^{u\mathcal L_{ij}}F_{\rm in}\,\md u .
\]
Indeed, $\mathbb P(\tau_h\in\md u)=h^{-1}\mathbb P(\tau_h>u)\,\md u$.
The resolvent identity now gives
\[
\bar{\mathcal{L}}_{ij}^{h} F_{\rm in}=\frac{F_{\rm out}-F_{\rm in}}{h}=\mathcal{L}_{ij} F_{\rm out}.
\]
In the time derivative of relative entropy, $\mathcal L_{ij}$ thus acts on $F_{\rm out}$ while the logarithm involves $F_{\rm in}$.
On a collision sphere where both densities are bounded above and away from zero (\S\ref{sec:entropy}), writing $\log F_{\rm in}=\log F_{\rm out}-\log(F_{\rm out}/F_{\rm in})$ gives the dissipation
\[
 -\frac1h\int_{\mathbb S^2}(F_{\rm out}-F_{\rm in})
     \log\frac{F_{\rm out}}{F_{\rm in}}\,\md\omega\le0 .
\]
This dissipation pays for replacing $F_{\rm out}$ by $F_{\rm in}$ in the remaining estimate (see~\eqref{eq:resolvent-identity} and Lemma~\ref{lem:entropy-transfer}).

A fixed duration $h$ maximizes the damping of each harmonic of eigenvalue $-a$, since $\mathbb E e^{-a\tau}\ge e^{-ah}$ whenever $\mathbb E\tau=h$. In that case $\mathcal L_{ij}$ acts on the average density over $[0,h]$, which generally differs from $F_{\rm out}$.

\smallskip

The idea of cumulative collisions goes back to plasma simulation.
Nanbu~\cite{Nanbu} proposed sampling the net deflection of many small-angle encounters in a single step, and Bobylev--Nanbu~\cite{BN} related this procedure to the Landau equation.
Dimarco--Caflisch--Pareschi~\cite{DCP} developed Monte Carlo schemes based on the Bobylev--Nanbu approximation, which uses the binary semigroup at a fixed time.
For Landau-type equations, Du--Li~\cite{DL} proposed a model in which particles are paired at random and each pair evolves by diffusion for a fixed time before the next pairing.
In the conservative Landau model of Du~\cite{DuMBC,Du}, each Poisson jump advances a single randomly chosen pair by a fixed time.
Section~\ref{sec:simulation} describes two ways to use the resolvent in simulations, one exact at grid times and the other suited to parallel updates.

\subsection{Collision kernels}\label{sec:kernel}

This paper considers collision kernels of the form
\[
B(r,\mu)=r^\gamma b_s(\mu),\qquad \mu=\omega\cdot\sigma=\cos\theta,
\]
where $\gamma$ governs the dependence on relative speed and $1/2\le s<1$ measures the angular singularity at grazing incidence.

The guiding examples are the exact collision kernels, without angular cutoff, generated by the repulsive inverse power potentials
\[
U(x)=\kappa |x|^{-1/s},\qquad \kappa>0,\qquad \tfrac12\le s<1 .
\]
At separation $(4\kappa/r^2)^s$ the potential energy equals the incoming kinetic energy $r^2/4$ in the center-of-mass frame.
Multiplying this length squared by $r$ gives $r^{1-4s}$ up to a constant.
The estimates cover the physical curve $\gamma=1-4s$ and extend to the region
\[
\tfrac12\le s<1,\qquad -1\le\gamma+2s\le0 .
\]
For $s=1$ this region closes on the segment $-3\le\gamma\le-2$ of Landau equations.

\begin{assumption}[Angular kernels]
Let $\Lambda_b$ denote the best constant for even densities in the spherical Fisher information inequality~\eqref{eq:a-isv} of Imbert--Silvestre--Villani~\cite{ISV}. For each $1/2\le s<1$, let $b_s$ be a nonnegative angular density and set $\hat b_s(\mu)=b_s(\mu)+b_s(-\mu)$.
Assume that $\hat b_s\in C^2(-1,1)$ and that
\begin{equation}\tag{K}\label{eq:kernel}
\begin{gathered}
 2\pi\int_{-1}^1(1-\mu^2)b_s(\mu)\,\md\mu
 =4,\qquad \int_{-1}^0 b_s(\mu)\,\md\mu<\infty,\\
 \hat b_s(\cos\theta) \asymp
 (1-s)(\sin\theta)^{-2-2s},\\
 (\sin\theta)^j\left|\frac{\md^j}{\md\theta^j}\hat b_s(\cos\theta)\right|
 \le C\hat b_s(\cos\theta),\quad j=1,2,\\
 4\Lambda_{b_s}-\gamma^2 \ge\eta>0 .
\end{gathered}
\end{equation}
The Fisher gap is required for each pair $(\gamma,s)$ under consideration. The constants are uniform over these pairs and $0<\theta\le\pi/2$.
No regularity in $s$ or uniform bound on the backward scattering rate is required.
\end{assumption}

For inverse power laws, Lemma~\ref{lem:a-physical} verifies~\eqref{eq:kernel} after normalization of the second angular moment, uniformly in $s$.
The Fisher gap holds with $\eta=7/5$ throughout the strip, including the physical curve $\gamma=1-4s$.
The normalized law $b_s(\cos\theta)\propto\sin^{-2-2s}(\theta/2)$ also works throughout the strip. Remark~\ref{rem:angular} gives a test for the gap and further examples.

Condition~\eqref{eq:kernel} requires infinite angular mass and a finite second moment, whose normalization fixes the time scale in~\eqref{eq:landau}.
The Rutherford cross section has a logarithmically divergent second moment. Coulomb interactions enter through the Landau equation at $(\gamma,s)=(-3,1)$.

Grad cutoff kernels have finite angular mass. Their CBK update reduces to the geometric mixture~\eqref{rem:sampling}.
For soft potentials with smooth, strictly positive $b$ on $[-1,1]$ and $4\Lambda_b>\gamma^2$, an analogous quantitative entropy bound remains conjectural here.

\subsection{The main results}\label{sec:results}

For $s<1$ let $f_t^{\gamma,s}$ solve~\eqref{eq:boltzmann} from $f_0$.
The second reference is the homogeneous Landau equation
\begin{equation}\label{eq:landau}
 \partial_t f_t=\mathcal{Q}_{\rm L}^{\gamma}(f_t,f_t)
 =\frac14\nabla_v\cdot\int_{\mathbb R^3}
 r^{\gamma+2}(\mathrm{Id}-\omega\otimes\omega)
 \big[f(w)\nabla f(v)-f(v)\nabla f(w)\big]\,\md w .
\end{equation}
Denote its solution with the same initial datum $f_0$ by $f_t^{\mathrm L,\gamma}$.
In the corresponding particle systems the direction of $v_i-v_j$ evolves by spherical Brownian motion during an isolated collision. The BK generator is a diffusion operator and for $h>0$ the CBK process still jumps at rate $N/(2h)$.

For probability measures $P$ and $Q$, the Kullback--Leibler divergence, or relative entropy, is defined by
\[
D_{\mathrm{KL}}(P\,\|\,Q)=
\begin{cases}
 \displaystyle\int \log\!\bigg(\frac{\md P}{\md Q}\bigg)\,\md P, & \text{if } P\ll Q,\\[6pt]
 +\infty, & \text{otherwise}.
\end{cases}
\]
The same notation applies to densities. Write $\langle v\rangle=(1+|v|^2)^{1/2}$.

\begin{theorem}[Quantitative propagation of chaos in relative entropy]\label{thm:main}
Fix $(\gamma,s)$ with $1/2\le s\le1$ and $-1\le\gamma+2s\le0$.
For $s<1$ take $B(r,\mu)=r^\gamma b_s(\mu)$ with $b_s$ satisfying~\eqref{eq:kernel}.
Suppose that $f_0$ is a strictly positive $C^2$ probability density on $\mathbb R^3$ with mean zero and second moment three, and that for some $c_0,C_0>0$ and all $v\in\mathbb R^3$,
\[
f_0(v)\le C_0 e^{-c_0|v|^2},\qquad
 |\nabla^j\log f_0(v)|\le C_0\langle v\rangle^j,\quad j=1,2 .
\]
Let $F_0^N$ be any exchangeable probability density on $\mathbb R^{3N}$ with
\[
 \mathcal H_0^N:=D_{\mathrm{KL}}(F_0^N\,\|\,f_0^{\otimes N})<\infty .
\]
Starting from $F_0^N$, write $F_t^{N,h,\gamma,s}$ for the joint density in the CBK model~\eqref{eq:cbk} if $h>0$, and $F_t^{N,0,\gamma,s}=F_t^{N,\gamma,s}$ for the BK density~\eqref{eq:bk}.
Use the conservative classical solutions with datum $f_0$ described in \S\ref{sec:reference-solutions}, namely $f_t^{\gamma,s}$ of~\eqref{eq:boltzmann} for $s<1$ and $f_t^{\mathrm L,\gamma}$ of~\eqref{eq:landau}.
At $s=1$ use the binary generator $r^\gamma\Delta_{\mathbb S^2}$ and set $f_t^{\gamma,1}=f_t^{\mathrm L,\gamma}$.

Then, for every $T<\infty$, $N\ge2$ and $0\le h\le1$,
\begin{align}
\sup_{0\le t\le T}D_{\mathrm{KL}}\bigl(F_t^{N,h,\gamma,s}\,\|\,(f_t^{\gamma,s})^{\otimes N}\bigr)
 &\le C_T\bigl[\mathcal H_0^N+Nh+\log^4(e+N(1-s))\bigr],\tag{B}\label{eq:boltzmann-bound}\\[4pt]
\sup_{0\le t\le T}D_{\mathrm{KL}}\bigl(F_t^{N,h,\gamma,s}\,\|\,(f_t^{\mathrm L,\gamma})^{\otimes N}\bigr)
 &\le C_T\bigl[\mathcal H_0^N+Nh+1+N(1-s)\bigr].\tag{L}\label{eq:landau-bound}
\end{align}
The constant $C_T$ depends only on $T$, $f_0$ and, for $s<1$, the uniform constants in~\eqref{eq:kernel}. In particular it is independent of $F_0^N$.
\end{theorem}

Only $f_0$ needs the regularity and decay above. The particles may be correlated and their initial marginal need not equal $f_0$.
If $\mathcal H_0^N=o(N)$ and $h=h_N\to0$, the relative entropy per particle in~\eqref{eq:boltzmann-bound} tends to zero uniformly on $[0,T]$.
If also $s\uparrow1$, the same holds relative to the Landau solution at exponent $\gamma$ by~\eqref{eq:landau-bound}, and to $f_t^{\mathrm L,-3}$ along $\gamma=1-4s$ by Corollary~\ref{cor:coulomb}.
For $\mathcal H_0^N=O(1)$, choosing $h=1/N$ and $s=1-1/N$ keeps all three \emph{joint} relative entropies bounded on this curve.

\smallskip
\noindent\textbf{The limit at fixed mean duration.}
Fix the kernel and take exchangeable data with $\mathcal H_0^N=o(N)$. At fixed $0<h\le1$, the bound per particle in~\eqref{eq:boltzmann-bound} retains a term of order $h$ as $N\to\infty$.
The \hypertarget{limits-diagram}{limiting one-particle density} solves
\[
\partial_t g_t^{h,\gamma,s}
 =\pi_1\bar{\mathcal{L}}_{12}^{h}
    (g_t^{h,\gamma,s}\otimes g_t^{h,\gamma,s}),
 \qquad g_0^{h,\gamma,s}=f_0 ,
\]
where $\pi_1$ integrates out the second velocity. For each fixed marginal the two limits commute in $L^1$, uniformly on $[0,T]$.
\[
\begin{tikzcd}[column sep=9em, row sep=4em]
 F_t^{N,h,\gamma,s}
   \arrow[r,"h\downarrow0"]
   \arrow[d,"N\to\infty"']
   \arrow[dr,semithick,"{\text{Theorem~\ref*{thm:main}}}" {sloped,above},
                     "{N\to\infty,\ h\downarrow0}" {sloped,below}]
 & F_t^{N,\gamma,s} \arrow[d,"N\to\infty"] \\
 g_t^{h,\gamma,s} \arrow[r,"h\downarrow0"']
 & f_t^{\gamma,s}
\end{tikzcd}
\]
The vertical arrows give convergence of fixed marginals to product laws. The upper arrow holds in $L^1$ at fixed $N$ (Lemma~\ref{lem:fixed-n}), the lower in relative entropy (Corollary~\ref{cor:one-particle}).

On the left,~\eqref{eq:fixed-h} gives an $L^1$ error of order $\sqrt{\mathcal H_0^N/N}+1/N$ for fixed $h,k,T$, but contains the factor $e^{2T/h}$. For small $h$ the diagonal and the lower arrow instead compare both laws with $(f_t^{\gamma,s})^{\otimes k}$. Combining the two estimates gives~\eqref{eq:uniform-marginals} uniformly in $0\le h\le1$.

\smallskip
\noindent\textbf{The unregularized model.}
Along the upper arrow, letting $h\downarrow0$ at fixed $N$ in~\eqref{eq:boltzmann-bound} preserves the rate in $N$.
For inverse power laws this gives a quantitative bound throughout $-3<\gamma\le-1$, allowing initial correlations. The range includes $-2<\gamma\le-1$, where Liu--Xu--Zhang~\cite[Remark~1.5]{LXZ} explain the difficulty with their Wasserstein estimate. The bound requires more regularity and decay of $f_0$ than the results for product data in~\cite{FM,Tabary}.

\begin{corollary}[Quantitative propagation of chaos for the BK model]\label{cor:bk}
Under the assumptions of Theorem~\ref{thm:main}, setting $h=0$ in~\eqref{eq:boltzmann-bound} gives
\[
\sup_{0\le t\le T}D_{\mathrm{KL}}\bigl(F_t^{N,\gamma,s}\,\|\,(f_t^{\gamma,s})^{\otimes N}\bigr)
 \le C_T\big[\mathcal H_0^N+\log^4(e+N(1-s))\big].
\]
\end{corollary}
Section~\ref{sec:endpoints} gives the \hyperlink{bk-limit-proof}{BK limit} and the \hyperlink{diffusion-limit-proof}{diffusion endpoint}. For the BK diffusion ($s=1$, $h=0$), bounded initial joint relative entropy stays bounded uniformly in $N$ on each finite time interval.

Carrillo--Guo~\cite{CG} used decay of the particle Fisher information to derive the Landau--Coulomb hierarchy.
Feng--Wang~\cite{FWKac} proved propagation of chaos for the conservative Landau particle system up to the Coulomb potential.
For $-3\le\gamma\le-2$, Tabary~\cite{TabaryL} proved convergence in probability of the empirical measure process for a diffusion with an $N$-dependent regularization.
Uniform-in-time relative entropy estimates were obtained by Feng--Liu--Wang~\cite{FLW} for Maxwell molecules and by Feng--Wang~\cite{FW} for Coulomb interactions.
Starting from product data, Du~\cite{Du} obtained a relative entropy bound per particle of order $N^{-1}+h$ for fixed-duration collisions and hence of order $N^{-1}$ for the diffusion, on finite time intervals for each $\gamma\in[-3,-2]$.
\smallskip

For a fixed Boltzmann kernel with $s<1$, can the joint relative entropy still be bounded independently of $N$ on finite time intervals?
Even for product data close to equilibrium, the joint relative entropy can exceed $c(\log N)^3$ against every product law. Some of these correlations are already visible among $o(N)$ particles.

\begin{proposition}[A logarithmic lower bound on correlations]\label{prop:lower}
Fix $0<\rho<1/2$. There are analytic densities $f_0$ satisfying the one-particle assumptions of Theorem~\ref{thm:main}, arbitrarily close to the standard Maxwellian in the Schwartz topology, with the following property. Start the particles from $F_0^N=f_0^{\otimes N}$.
For each fixed Boltzmann kernel of that theorem with $s<1$, there exist $c>0$ and times $t_N\to0$ such that for all sufficiently large $N$, $0\le h\le1$, $t_N/2\le t\le t_N$ and $2\le k\le N$, the $k$-particle marginal $F_k$ of $F_t^{N,h,\gamma,s}$ satisfies
\[
 D_{\mathrm{KL}}(F_k\,\|\,\nu)\ge c\,\frac{k^2}{N^2}(\log N)^3,\qquad
 \|F_k-\nu\|_1\ge c\min\!\left\{1,\frac{k^2}{N^2}(\log N)^3\right\}
\]
for every product probability law $\nu=\nu_1\otimes\cdots\otimes\nu_k$, with $\|\mu\|_1=|\mu|(\mathbb R^{3k})$.
For families with common constants in~\eqref{eq:kernel}, $c$ and the threshold in $N$ can be chosen uniformly provided
\[
 \delta=1-s\ge N^{-1/2+\rho},\qquad
 h(\log N)^{\gamma/2}\log^2(e/\delta)\le1 .
\]
The times $t_N=t_N(\gamma,s)$ are independent of $h$ and tend to zero uniformly in this range.
\end{proposition}

Section~\ref{sec:lower-matching} proves the proposition for the two beams of Lemma~\ref{lem:incident-beams}. By~\eqref{eq:lower-chain} the product of the marginals minimizes the divergence even among products with different factors.
Taking $k=N$ shows that for these data, a fixed Boltzmann kernel and any $T>0$, the BK bounds differ by one logarithm for large $N$,
\[
 c\,\frac{(\log N)^3}{N}
 \le \sup_{0\le t\le T}\frac1N D_{\mathrm{KL}}\bigl(F_t^{N,\gamma,s}\,\|\,(f_t^{\gamma,s})^{\otimes N}\bigr)
 \le C_T\,\frac{(\log N)^4}{N}.
\]
Since $t_N\to0$, the lower bound makes no assertion at a fixed positive time.

\subsection{Marginal convergence and the \texorpdfstring{$\mathcal H$}{H}-theorem}\label{sec:kac-consequences}

\begin{remark}[Chaos in $L^1$]\label{rem:chaos}
Let $F$ be an exchangeable density on $\mathbb R^{3N}$, $F_k$ its $k$-particle marginal and $u$ any probability density on $\mathbb R^3$.
For $1\le k\le N$,
\[
\|F_k-u^{\otimes k}\|_1^2
 \le 2D_{\mathrm{KL}}(F_k\,\|\,u^{\otimes k})
 \le \frac{2k}{N}D_{\mathrm{KL}}(F\,\|\,u^{\otimes N}).
\]
The first inequality is Pinsker's. For the second, exchangeability identifies the $j$th chain rule term with the expected relative entropy of $v_1$ given $v_2,\ldots,v_j$ relative to $u$.
These terms increase with $j$ by convexity, so the average of the first $k$ is at most the average of all $N$.
For $u=f_t^{\gamma,s}$,~\eqref{eq:boltzmann-bound} makes both the $L^1$ distance and the $k$-particle relative entropy tend to zero uniformly on $[0,T]$ whenever
\[
 k\left(h+\frac{\mathcal H_0^N+\log^4(e+N(1-s))}{N}\right)\longrightarrow0 .
\]
For the BK model with product data this permits every $k=o(N)$ at $s=1$. For each fixed kernel with $s<1$, $k=o(N/(\log N)^4)$ suffices. The \hyperlink{restricted-matching}{two-beam example} of Proposition~\ref{prop:lower} requires $k=o(N/(\log N)^{3/2})$ even for uniform $L^1$ convergence on $[0,T]$, $T>0$. These bounds leave a gap between the two scales. For the CBK limit at fixed $h>0$ see~\eqref{eq:fixed-h}.

Exchangeability matters for specified labels and for the \hyperlink{odd-mode}{grazing limit at fixed $N$}. The joint estimates~\eqref{eq:boltzmann-bound} and~\eqref{eq:landau-bound} extend to arbitrary initial densities of finite relative entropy. Indeed, let $\overline F$ be the average of $F$ over permutations. For any symmetric reference $G$, the symmetry of $\log(\overline F/G)$ gives
\[
 D_{\mathrm{KL}}(F\,\|\,G)
 =D_{\mathrm{KL}}(F\,\|\,\overline F)+D_{\mathrm{KL}}(\overline F\,\|\,G).
\]
The particle semigroup commutes with permutations by~\eqref{eq:cbk} and the \hyperlink{bk-semigroup}{$L^1$ limit at fixed kernel}. Thus data processing bounds the first term by its initial value. Applying Theorem~\ref{thm:main} to the second and using the same identity at time zero gives the claim.
\end{remark}

\begin{remark}[The $\mathcal{H}$-theorem]\label{rem:h-theorem}
For exchangeable BK data with $\mathcal H_0^N=o(N)$, put $F=F_t^{N,\gamma,s}$ and $u=f_t^{\gamma,s}$. To recover the $\mathcal H$-theorem from the master equation, write
\[
\frac1N\int F\log F-\int u\log u
 =\frac1N D_{\mathrm{KL}}(F\,\|\,u^{\otimes N})+\int (F_1-u)\log u .
\]
By the Gaussian bounds in Proposition~\ref{prop:reference}, $\log u$ has a uniform exponential moment under $u$.
The entropy variational inequality bounds the last term in absolute value by $C_T\sqrt{D_{\mathrm{KL}}(F_1\,\|\,u)}$ whenever $D_{\mathrm{KL}}(F_1\,\|\,u)\le1$.
Both terms on the right tend to zero by Corollary~\ref{cor:bk} and Remark~\ref{rem:chaos}.
The \hyperlink{bk-semigroup}{BK semigroup} preserves positivity, constants and Lebesgue measure, so Jensen's inequality makes $\int F\log F$ nonincreasing.
Passing to the limit at any two times gives the same monotonicity for $\int u\log u$.
\end{remark}

\subsection{One-particle limits and grazing collisions}\label{sec:grazing-limits}

Changing the reference from Boltzmann to Landau in a joint entropy estimate requires control of the likelihood ratio. For positive densities $p,u$ and $\lambda>0$ the R\'enyi divergence of order $1+\lambda$ is
\[
 D_{1+\lambda}(p\,\|\,u)=\lambda^{-1}\log\int p(p/u)^\lambda .
\]
It dominates $D_{\mathrm{KL}}(p\,\|\,u)$ by Jensen's inequality. The change of reference in \S\ref{sec:landau-outline} uses precisely this exponential moment of $\log(p/u)$.

\begin{corollary}[The one-particle limits]\label{cor:one-particle}
Let $f_0$ and the kernel satisfy the hypotheses of Theorem~\ref{thm:main}, and let $g_t^{h,\gamma,s}$ solve the \hyperlink{limits-diagram}{one-particle CBK equation} from $f_0$. For each $T<\infty$ there exists $\lambda>0$, depending only on the data determining $C_T$, such that for all $0<h\le1$,
\[
\begin{aligned}
 \sup_{t\le T}D_{\mathrm{KL}}(g_t^{h,\gamma,s}\,\|\,f_t^{\gamma,s})&\le C_T h,\\
 \sup_{t\le T}D_{\mathrm{KL}}(g_t^{h,\gamma,s}\,\|\,f_t^{\mathrm L,\gamma})&\le C_T(h+1-s),\\
 \sup_{t\le T}D_{1+\lambda}(f_t^{\gamma,s}\,\|\,f_t^{\mathrm L,\gamma})&\le C_T(1-s).
\end{aligned}
\]
\end{corollary}
The \hyperlink{one-particle-proof}{proof in \S\ref*{sec:c-diagram}} takes the one-particle limit for the first two estimates. Lemma~\ref{lem:renyi} proves the third for $s<1$. At $s=1$ the two references coincide.

The last estimate gives the grazing limit at fixed $\gamma$ for $-3<\gamma\le-2$.
Indeed, $\gamma>-2$ forces $s\le-\gamma/2<1$, while $\gamma=-3$ forces $s=1$.
Along the physical curve one can vary the particle exponent and keep the Landau--Coulomb reference fixed.

\begin{corollary}[From inverse power laws to Coulomb interactions]\label{cor:coulomb}
Under the assumptions of Theorem~\ref{thm:main} with $\gamma=1-4s$ and the time normalization in~\eqref{eq:kernel} for $s<1$, the following estimates hold for $0\le h\le1$ with the order $1+\lambda$ of Corollary~\ref{cor:one-particle}.
\[
\begin{aligned}
 \sup_{0\le t\le T} D_{\mathrm{KL}}\big(F_t^{N,h,\gamma,s}
   \,\|\,(f_t^{\mathrm L,-3})^{\otimes N}\big)
 &\le C_T\big[\mathcal H_0^N+Nh+1+N(1-s)\big],\\
 \sup_{0\le t\le T} D_{1+\lambda}\big(f_t^{\gamma,s}\,\|\,f_t^{\mathrm L,-3}\big)
 &\le C_T(1-s).
 \end{aligned}
\]
\end{corollary}
\begin{proof}
For $s<1$ take $\beta=-3$ in~\eqref{eq:landau-beta} and~\eqref{eq:renyi-limit}, respectively, using $3+\gamma=4(1-s)$.
At $s=1$ the first estimate is~\eqref{eq:landau-bound} and the second holds with zero on both sides.
\end{proof}
Godinho~\cite{Godinho} obtained Wasserstein estimates for the homogeneous grazing limit with soft and Coulomb potentials, local in time for $-3\le\gamma\le-1$.
Near a Maxwellian, Yang--Zhou~\cite{YZ} obtained a global expansion as $s\uparrow1$ at fixed $-5<\gamma<-2$ for the model angular law proportional to $\sin^{-2-2s}(\theta/2)$. They also discussed the inverse power law limit.
Corollary~\ref{cor:coulomb} follows the physical curve on every finite interval for data that may be far from equilibrium. For the grazing limit of $g_t^{h,\gamma,s}$ itself, uniform in $0\le h\le1$, see~\eqref{eq:uniform-flow}.

\subsection{Reference solutions and angular kernels}\label{sec:reference-solutions}

Theorem~\ref{thm:main} assumes the bounds on $f_0$ and its logarithmic derivatives only at time zero.
Section~\ref{sec:app-b} proves existence and uniqueness for the Boltzmann equation among conservative classical solutions with trace $f_0$ in $L^1(\langle v\rangle^2\,\md v)$ satisfying, for every $0<\tau<T$,
\[
 \sup_{\tau\le t\le T}\sup_v\langle v\rangle^{10}|\nabla^j f_t(v)|<\infty,\qquad j=0,1,2 .
\]

\begin{proposition}[Uniform bounds on the reference solutions]\label{prop:reference}
Under the kernel and one-particle hypotheses of Theorem~\ref{thm:main}, let $f$ be the conservative classical solution of~\eqref{eq:boltzmann} for $s<1$ or of~\eqref{eq:landau} for $-3\le\gamma\le-2$.
Uniformly over these parameters and $0\le t\le T$,
\begin{equation}\label{eq:reference-bounds}
c_T e^{-C_T|v|^2}\le f_t(v)\le C_T e^{-c_T|v|^2},\qquad
 |\nabla^j\log f_t(v)|\le C_T\langle v\rangle^j,\quad j=1,2 .
\end{equation}
For the remaining Landau exponents $-2<\gamma\le-1$, the two Gaussian bounds hold with the same uniformity.
\end{proposition}

The Boltzmann proof concludes in \S\ref{sec:b-limit}. Lemmas~\ref{lem:landau-regularity} and~\ref{lem:landau-change} cover the two Landau ranges.

Integrating $\nabla\log f_0$ along segments gives the initial Gaussian lower bound.
For each fixed kernel, Lemma~\ref{lem:b-data} follows the continuation argument of Imbert--Silvestre--Villani~\cite{ISV} using the local theory and continuation criterion of Henderson--Snelson--Tarfulea~\cite{HSTrough,HST,HSTc}.
The \hyperlink{matrix-start}{matrix comparison} propagates the derivative bounds uniformly from time zero.

Guillen--Silvestre~\cite{GS} give global well-posedness and Fisher monotonicity for the Landau equation.
Feng--Wang~\cite{FW} obtained logarithmic derivative bounds uniform in time in the Coulomb case, and Du~\cite{Du} proved finite-time bounds for each fixed $\gamma\in[-3,-2]$.
Here the grazing limit gives both bounds in~\eqref{eq:reference-bounds} uniformly on $[-3,-2]$. Above $-2$ the Gaussian bounds alone suffice for the Landau reference in \S\ref{sec:diffusion}.

\begin{remark}[A comparison criterion for angular kernels]\label{rem:angular}
The Fisher gap in~\eqref{eq:kernel} can be checked directly from the scattering law.
For $U(x)=\kappa |x|^{-1/s}$ with $\kappa>0$, measure the impact parameter $\beta$ in units of $(4\kappa/r^2)^s$.
Classical scattering gives
\[
b_s^{\mathrm{phys}}(\cos\theta)
 =(4\kappa)^{2s}\,\frac{\beta}{\sin\theta}\left|\frac{\md\beta}{\md\theta}\right|.
\]
In the time unit of \S\ref{sec:kernel}, $b_s=c_s b_s^{\mathrm{phys}}$, where the second moment fixes $c_s>0$.
It suffices to compare the folded densities. For $k_s(\cos\theta)=\sin^{-2-2s}(\theta/2)$ and $\widehat k_s(\mu)=k_s(\mu)+k_s(-\mu)$, the \hyperlink{angular-remainder}{comparison in \S\ref*{sec:a-scattering}} gives
\[
 a\,\widehat k_s\le\hat b_s\le A\,\widehat k_s \quad (0\le\mu<1)
 \qquad\Longrightarrow\qquad
 \Lambda_{b_s}\ge1+\frac{13a}{4A} .
\]
The constants $0<a\le A$ may depend on $s$. Since $|\gamma|\le3$, the gap $\eta=13\inf_s(a/A)-5$ works throughout the strip if $\inf_s(a/A)>5/13$. The derivative bounds in~\eqref{eq:kernel} require a separate check.
For example, $k_s(\mu)(1+\varepsilon\mu^2)$ with $0\le\varepsilon<8/5$ satisfies~\eqref{eq:kernel} after normalization, with $a/A=1/(1+\varepsilon)$.
By linearity of~\eqref{eq:a-isv}, positive mixtures of the physical law and $k_s$ retain the gap of Lemma~\ref{lem:a-physical} after normalization.
\end{remark}

\subsection{Simulation at fixed time steps}\label{sec:simulation}

Suppose $\mathcal P_{ij,h}$ can be sampled exactly. At each step of length $h$, draw an independent Poisson count of mean $N/2$. Choose that many unordered pairs independently and uniformly with replacement and update them in order.
By the clock rate in \S\ref{sec:cbk} this samples CBK exactly at the grid times, so both estimates of Theorem~\ref{thm:main} apply for $0<h\le1$.

At $s=1$ and $r>0$ one can use the spherical Brownian sampler of Mijatovi\'c--Mramor--Uribe Bravo~\cite{MMU} at time $2r^\gamma\tau_h$ for the generator $\tfrac12\Delta_{\mathbb S^2}$.

Under an angular cutoff write $\mathcal L=\lambda(\mathcal K-\mathrm{Id})$ on a collision sphere, with rate $\lambda$ and single-deflection transition $\mathcal K$. Then
\begin{equation}\label{rem:sampling}
\mathcal{P}_h=\frac{1}{1+h\lambda}
 \sum_{k=0}^\infty\left(\frac{h\lambda}{1+h\lambda}\right)^k \mathcal{K}^k .
\end{equation}
Thus a single update combines a geometric number of deflections with mean $h\lambda$, including the possibility of none.
As the cutoff is removed this count tends to infinity in probability at $r>0$, while the transition converges to $\mathcal{P}_h$ (\S\ref{sec:resolvent}).

Each ring selects a given particle with probability $2/N$, so its number of updates per step is Poisson with mean one. The \emph{synchronous CBK scheme} (S-CBK) updates each particle exactly once per step, allowing all $N/2$ pairs to be processed in parallel.

\begin{algorithm}[H]
\caption{The synchronous CBK scheme (S-CBK)}\label{rem:synchronous}
\begin{algorithmic}
\State For even $N$, draw the initial velocities jointly from $F_0^N$.
\For{$m=1,\ldots,n$}
  \State Draw a fresh uniform permutation of the labels and pair consecutive entries.
  \State Update all pairs $\{i,j\}$ independently in parallel using $\mathcal P_{ij,h}$.
  \State Record the velocities at time $mh$.
\EndFor
\end{algorithmic}
\end{algorithm}

Du--Li--Xie--Yu~\cite{DLXY} retained the random pairing of Du--Li~\cite{DL} and used a fixed-time spherical heat flow to conserve the momentum and energy of each pair. For Maxwell molecules, Carrillo--Huang--Li~\cite{CHL} obtained Wasserstein bounds for the empirical measure of that scheme and an $O(h^2)$ relative entropy bound for its mean-field law at the grid times. The disjoint pairing in Algorithm~\ref{rem:synchronous} changes the joint transition law. Convergence rates for S-CBK are left for a separate paper.
\medskip

The remainder of the paper is organized as follows.
Section~\ref{sec:proof} proves Theorem~\ref{thm:main} using estimates for one collision, the average over partners and large relative speeds (Sections~\ref{sec:collision}--\ref{sec:boltzmann}), followed by a change of reference (Section~\ref{sec:landau}).
Section~\ref{sec:lower} proves the two lower bounds and locates the extra logarithm in the entropy estimate.
Section~\ref{sec:app-b} establishes the Boltzmann reference bounds using the Fisher dissipation in Appendix~\ref{sec:app-a}, which also verifies~\eqref{eq:kernel} for inverse power laws.
Appendix~\ref{sec:app-c} proves the limits in the \hyperlink{limits-diagram}{diagram} and the grazing limit at fixed $N$.

\subsection*{Acknowledgment}
This work was financially supported by the National Natural Science Foundation of China (42450269, 12222103) and by LMNS at Fudan University.

\subsection*{AI disclosure}
The central idea of this work originated with the author.
It was to use cumulative collisions as a finite-rate regularization of the Boltzmann--Kac model.
As $h\downarrow0$, the relative entropy bound for the regularized system carries over to the original model with the same rate in $N$.
The author directed the research and used OpenAI's Codex extensively in developing the proofs, particularly the entropy estimates and the two-beam construction in Proposition~\ref{prop:lower}.
Codex also assisted with the literature review, drafted substantial parts of the manuscript, and helped identify and correct errors in the proofs.
The author takes full responsibility for the entire content of the paper.

\section{Proof of the main theorem}\label{sec:proof}

The entropy identity~\eqref{eq:entropy-identity} compares one CBK collision with the evolution of the Boltzmann product law.
At small relative speeds the main difficulty is the singular collision rate. At larger speeds it is the effect of large deflections, which the proof marks individually within each update.
The first three estimates below give~\eqref{eq:boltzmann-bound}. The fourth changes the reference law to obtain~\eqref{eq:landau-bound}.
\begin{center}
\small
\begin{tabular}{@{}llll@{}}
\hline
Contribution & Estimate & Used in & Proof\\
\hline
Small relative speeds & Lemma~\ref{lem:small-speed} & \eqref{eq:boltzmann-remainder} & \S\ref{sec:small-speed-proof}\\
No mark & Lemma~\ref{lem:unmarked} & \eqref{eq:boltzmann-integral} & \S\ref{sec:unmarked}\\
At least one mark & Lemma~\ref{lem:marked} & \eqref{eq:boltzmann-integral} & \S\ref{sec:marked}\\
Change of reference & Lemma~\ref{lem:renyi} & \eqref{eq:landau-beta} & \S\ref{sec:diffusion}\\
\hline
\end{tabular}
\end{center}
The reference bounds in Proposition~\ref{prop:reference} are proved independently in Section~\ref{sec:app-b} and \S\S\ref{sec:uniform-landau}--\ref{sec:change-exponent}. Section~\ref{sec:endpoints} passes to $h=0$ and $s=1$.

\subsection{Initial correlations and the entropy identity}\label{sec:entropy}

Fix $T<\infty$, $s<1$ and $0<h\le1$. Write
\[
 F_t=F_t^{N,h,\gamma,s},\qquad f_t=f_t^{\gamma,s},\qquad
 G_t=f_t^{\otimes N},\qquad \mathcal H(t)=D_{\mathrm{KL}}(F_t\,\|\,G_t).
\]
The proof needs a bound on the total energy, even when individual particles have no fourth moment. Since collisions conserve energy, it suffices to discard a tail at time zero and charge it to the initial entropy.

\begin{lemma}[Reduction to an energy ball]\label{lem:energy-ball}
To prove~\eqref{eq:boltzmann-bound} it suffices to consider exchangeable initial densities supported on
\begin{equation}\label{eq:energy-ball}
 A=\{|\bm v|^2\le RN\},\qquad 0<c\le F_0\le C\quad\text{on }A ,
\end{equation}
where $R$ is fixed by $f_0$. The estimate must be independent of $c,C$.
\end{lemma}

\begin{proof}
Relative entropy with respect to the invariant Maxwellian product is nonincreasing. Changing the reference at $0$ and $t$ by~\eqref{eq:reference-bounds} and using energy conservation gives
\begin{equation}\label{eq:entropy-linear}
 \mathcal H(t)\le\mathcal H(0)+C_T\mathbb E_{F_0}(N+|\bm v|^2).
\end{equation}
The initial second moment is finite by entropy duality. In fact, for small $\lambda>0$ and $B=|\bm v|^2$,
\[
 \int_{A^c}e^{\lambda(N+B)}G_0\,\md\bm v
 \le\left(e^{\lambda(1-R)}\int e^{2\lambda|v|^2}f_0(v)\,\md v\right)^N
 \le e^{-N}
\]
if $R$ is large. Entropy duality with test $\lambda(N+B)\mathbf1_{A^c}$ now gives
\[
 \lambda\mathbb E_{F_0}[(N+B)\mathbf1_{A^c}]\le\mathcal H(0)+e^{-N}.
\]
Condition $F_0$ on $A$ and $A^c$. By the chain rule the average of the two initial entropies relative to $G_0$ is at most $\mathcal H(0)+\log 2$.
Apply~\eqref{eq:boltzmann-bound} on $A$ and~\eqref{eq:entropy-linear} on $A^c$, then use linearity of the evolution and convexity of relative entropy. The tail thus costs at most $C_T(\mathcal H(0)+1)$.

On $A$, approximate the conditional density $P$ by the normalized densities $(\min(P,j)+j^{-1})\mathbf1_A$. They converge in $L^1$ and in initial entropy by domination, since $\log G_0$ is bounded there. Contractivity and lower semicontinuity at each $t$ finish the reduction.
\end{proof}

Assume~\eqref{eq:energy-ball} through \S\ref{sec:boltzmann-outline}. Since each collision sphere lies in $A$ or in $A^c$, the bounds on $F_0$ persist. Integrals involving $\log F_t$ are taken on $A$. The reference law and its projections remain on the full space.

By reversibility and the product structure of the reference,
\[
 \partial_t F_t=\frac1{N-1}\sum_{i<j}\bar{\mathcal{L}}_{ij}^{h}F_t,
 \qquad
 \partial_t\log G_t=\sum_{i=1}^N\partial_t\log f_t(v_i).
\]
Write $F_1$ for the first marginal of $F_t$. By exchangeability it suffices to consider
\[
 v=v_1,\qquad w=v_2,\qquad
 \mathcal{L}=\mathcal{L}_{12},\qquad
 \mathcal{P}_h=\mathcal{P}_{12,h},\qquad
 \bar{\mathcal{L}}^{h}=\bar{\mathcal{L}}_{12}^{h}.
\]
Unless a collision sphere is specified, integrals in $\bm v$ are over $\mathbb R^{3N}$.
Reversing $\omega$ interchanges $v,w$, so $F_t$ and $G_t$ are even in $\omega$.
Replacing $b_s(\mu)$ by $\mathbf1_{\{\mu\ge0\}}\hat b_s(\mu)$ thus leaves $\mathcal P_h F_t$ and $\mathcal L f_t^{\otimes2}$ unchanged (\S\ref{sec:resolvent}). Each deflection then has $\theta\le\pi/2$.

\begin{lemma}[Entropy identity]\label{lem:entropy}
Under~\eqref{eq:energy-ball}, $\mathcal H$ is absolutely continuous on $[0,T]$ and for almost every $t$,
\begin{equation}\label{eq:entropy-identity}
\frac{\mathcal{H}'(t)}{N}=
 \frac 12\int \bar{\mathcal{L}}^{h}F_t\log\frac{F_t}{G_t}\,\md\bm v
 -\int F_t\,\partial_t\log f_t(v)\,\md\bm v .
\end{equation}
\end{lemma}

\begin{proof}
On $A$ both logarithms are bounded, $|\partial_t F_t|\le NC/h$ and $\int_0^T|\partial_t\log f_t(v)|\,\md t\le C_T\langle v\rangle^2$ by the calculation following~\eqref{eq:reference-time}.
The chain rule and Fubini therefore apply. Substituting the two evolution equations gives~\eqref{eq:entropy-identity} by mass conservation, exchangeability and $\binom N2/(N-1)=N/2$.
\end{proof}

\subsection{The collision integral at small relative speeds}\label{sec:pair}

The factor $1/2$ in~\eqref{eq:entropy-identity} sets the target. The collision integral must supply \emph{two copies} of the reference term, up to a small error.
By~\eqref{eq:boltzmann},
\begin{equation}\label{eq:projection}
\begin{gathered}
 \partial_t\log f_t(v)
 =\frac{\mathcal Q_{\rm B}(f_t,f_t)(v)}{f_t(v)}
   =\int_{\mathbb R^3}\frac{(\mathcal L f_t^{\otimes 2})(v,w)}{f_t(v)f_t(w)}f_t(w)\,\md w,\\
 \int F_t\,\partial_t\log f_t(v)\,\md\bm v
 =\iint\frac{F_1(v)}{f_t(v)}\,(\mathcal L f_t^{\otimes 2})(v,w)\,\md v\,\md w .
\end{gathered}
\end{equation}
Call the last integral the \emph{projection} of the drift $\mathcal L f_t^{\otimes 2}/f_t^{\otimes 2}$ against $F_1\otimes f_t$. Conservation of $r=|v-w|$ allows a separate estimate near zero.

\begin{lemma}[Small relative speeds, \S\ref{sec:small-speed-proof}]\label{lem:small-speed}
Under the assumptions of Lemma~\ref{lem:entropy}, for almost every $t\in[0,T]$,
\begin{equation}\label{eq:small-speed-bound}
 \frac12\int_{r\le2}(\bar{\mathcal L}^{h}F_t)\log\frac{F_t}{G_t}\,\md\bm v
 \le \iint_{r\le2}\frac{F_1(v)}{f_t(v)}\,\mathcal L f_t^{\otimes 2}\,\md v\,\md w
      +C_T\left(h+\frac{\mathcal H(t)+1}{N}\right).
\end{equation}
Both integrands may carry the same measurable weight in $[0,1]$ depending on $r$.
\end{lemma}

\smallskip
\noindent\textbf{The cost of a cumulative collision.}
The incoming density $F_t$ need not belong to the domain of $\mathcal L$. The outgoing density $\mathcal P_h F_t$ does, with $\mathcal L\mathcal P_h F_t=(\mathcal P_h F_t-F_t)/h$. Splitting the logarithm gives, on almost every collision sphere in the energy ball~\eqref{eq:energy-ball},
\begin{equation}\label{eq:resolvent-identity}
\begin{aligned}
 \int (\bar{\mathcal L}^{h}F_t)\log\frac{F_t}{G_t}\,\md\omega
 &=\int (\mathcal L\mathcal P_h F_t)\log\frac{\mathcal P_h F_t}{G_t}\,\md\omega\\
 &\quad-\frac1h\int(\mathcal P_h F_t-F_t)\log\frac{\mathcal P_h F_t}{F_t}\,\md\omega .
\end{aligned}
\end{equation}
By~\eqref{eq:drift} the first term is at most the integral of the drift against $\mathcal P_h F_t$.
The second pays for replacing $\mathcal P_h F_t$ by $F_t$. Write $E=1+|v|^2+|w|^2$. By~\eqref{eq:entropy-transfer} the cost per unit mass for $0<r\le2$ is at most
\[
 C\min(M,hM^2),\qquad
 M=\left\|\frac{\mathcal L f_t^{\otimes 2}}{f_t^{\otimes 2}}\right\|_{L^\infty(\mathbb S^2)}\le \frac{C_T e^{C_T\sqrt E}}r .
\]
Under $F_t$, keeping the cost with the drift and using $M$ leaves at worst a $1/r$ singularity. After projection against $F_1\otimes f_t$, the bound $hM^2$ gives $O(h)$ by local integrability of $r^{-2}$ and Gaussian decay of $f_t$ (\S\ref{sec:small-speed-proof}).

\smallskip
\noindent\textbf{The cost of choosing a partner.}
The drift has mean zero under $f_t^{\otimes 2}$ on each sphere. Double centering~\eqref{eq:centering} separates the two equal projections against $F_1\otimes f_t$ and $f_t\otimes F_1$ from a remainder.
For $\gamma<-2$ direct entropy duality can give an infinite bound even for the Gaussian $f_0(v)\propto e^{-v^\top Dv}$ with $D=\operatorname{diag}(1/4,1,1)$. By concavity of $\log$ and the \hyperlink{degree-two}{degree-two multiplier},
\[
 \frac{\mathcal L f_0^{\otimes2}}{f_0^{\otimes2}}
 \ge\mathcal L\log f_0^{\otimes2}
 =3r^{\gamma+2}\big(\omega^\top D\omega-\tfrac13\operatorname{tr}D\big).
\]
The bracket is positive on an open set of directions. Even after subtracting the locally bounded projections, the drift has no positive exponential moment under $f_0^{\otimes 2}$ near $r=0$.

Instead, condition on $m=\lfloor N/2\rfloor$ candidate velocities $Y$. By Lemma~\ref{lem:conditional},
\[
 \mathbb E_{F_Y}D_{\mathrm{KL}}(F_{v_1\mid Y}\,\|\,f_t)
 \le\frac{\mathcal H(t)}{N-m}.
\]
Since $1/r$ is locally square integrable,~\eqref{eq:weighted-square} controls the centered average in a free velocity $v$. Evaluating it at $v_1$ is harder since $v_1$ may depend on all the candidates. Where a weighted sum of inverse distances is large, Lemma~\ref{lem:singular-selection} switches to the \hyperlink{small-alternative}{bound $CE^{3/2}$}.
Both estimates require angular integration. Measuring distances from the center $(v+w)/2$ keeps the choice constant on each sphere, even for the partner $w$ at distance $r/2$.
First center the original observable, including the transfer cost. Then switch only the pair values in the centered sum. This \hyperlink{preserve-projections}{leaves both projections intact}, and~\eqref{eq:selection} bounds the resulting remainder by $C_T(\mathcal H(t)+1)/N$.

\smallskip
\noindent\textbf{Large deflections.}
For $r\sin\theta\ge2$ the ratio $f_t(v')f_t(w')/[f_t(v)f_t(w)]$ can be exponentially large.
Section~\ref{sec:boltzmann-outline} exploits the small total rate of these deflections by marking them inside a cumulative collision.

\subsection{The entropy estimate for the Boltzmann solution}\label{sec:boltzmann-outline}

Insert~\eqref{eq:projection} in~\eqref{eq:entropy-identity}. Choose a smooth nondecreasing $\chi$ equal to zero on $[0,1]$ and one on $[2,\infty)$.
Lemma~\ref{lem:small-speed} handles the part with weight $1-\chi(2r)$. It remains to compare the two integrals with weight $\chi(2r)$.

\smallskip
\noindent\textbf{Marking individual deflections.}
On the forward hemisphere (\S\ref{sec:entropy}) the displacement of either particle satisfies
\[
 |v'-v|=|w'-w|=r\sin(\theta/2)\le r\sin\theta\le2|v'-v| .
\]
Mark every deflection with $r\sin\theta\ge2$. The displacement in any unmarked deflection is then at most two.
Two large deflections can nearly cancel, so a marked update can end close to its starting direction. The comparison~\eqref{eq:marked-comparison} with a single marked deflection therefore requires some small deflections to be marked as well.

At fixed center and relative speed $r>0$, the gain operator for one marked deflection is
\begin{equation}\label{eq:marked-kernel}
\begin{aligned}
 (\mathcal T\Phi)(\omega)
 &:=\int_{\omega\cdot\sigma\ge0} k_r(\theta)\,\Phi(\sigma)\,\md\sigma,\\
 k_r(\theta)
 &=r^\gamma\chi(r)
 \begin{cases}
 c(1-s)r^{2+2s}, & r\sin\theta\le1,\\
 \hat b_s(\cos\theta), & r\sin\theta\ge2 .
 \end{cases}
\end{aligned}
\end{equation}
For $1<r\sin\theta<2$, take the weighted mean of the two expressions at the same $\theta$, with weights $1-\chi(r\sin\theta)$ and $\chi(r\sin\theta)$, respectively.
By~\eqref{eq:kernel}, $c(1-s)r^{2+2s}\le\hat b_s(\cos\theta)$ for $r\sin\theta\le2$ if $c>0$ is sufficiently small. Thus the ratio of $k_r$ to the full forward density $r^\gamma\hat b_s(\cos\theta)$ is a marking probability.

The marking rate $a=\mathcal T1$ vanishes for $r\le1$. For $r>1$ the cap $\theta\le1/r$ has area comparable to $r^{-2}$ and $k_r$ is constant there. On the complement use $k_r\le C(1-s)r^\gamma\chi(r)\theta^{-2-2s}$. Thus
\[
 a\le C(1-s)r^\gamma\chi(r)
 \left(r^{2s}+\int_{1/r}^{\pi/2}\theta^{-1-2s}\,\md\theta\right)
 \le C'(1-s)\chi(r)r^{\gamma+2s}\le C'(1-s).
\]

\smallskip
\noindent\textbf{Splitting a cumulative collision.}
\hypertarget{first-ring}{Two independent clocks compete.} One stops the update at rate $1/h$, the other signals a mark at rate $a$. Until the first ring the pair evolves under $\mathcal L_0=\mathcal L-(\mathcal T-a\,\mathrm{Id})$.
The stopping clock rings first with probability $\alpha=(1+ha)^{-1}$. In either case the waiting time is exponential of mean $h\alpha$, giving the transition $\mathcal P^0_{h\alpha}=(\mathrm{Id}-h\alpha\mathcal L_0)^{-1}$.
If a mark comes first ($a>0$), the pair scatters according to $\mathcal T/a$ and the update starts afresh by memorylessness. Thus
\[
 \mathcal P_h
 =\underbrace{\alpha\mathcal P^0_{h\alpha}}_{\text{no mark}}
  +\underbrace{h\mathcal T_h}_{\text{at least one mark}},
 \qquad \mathcal T_h=\alpha\mathcal P^0_{h\alpha}\mathcal T\mathcal P_h .
\]
Indeed $(\mathrm{Id}-h\alpha\mathcal L_0)\mathcal P_h=\alpha(\mathrm{Id}-h\mathcal L+h\mathcal T)\mathcal P_h=\alpha(\mathrm{Id}+h\mathcal T\mathcal P_h)$.
Using $\mathcal T_h1=\alpha a=(1-\alpha)/h$ in $(\mathcal P_h-\mathrm{Id})/h$ gives the corresponding split of the generators,
\begin{equation}\label{eq:decomposition}
\begin{alignedat}{2}
 \mathcal L&=\mathcal L_0 &&{}+\mathcal T-a\,\mathrm{Id},\\
 \bar{\mathcal L}^{h}&=\alpha^2\bar{\mathcal L}_0^{h\alpha}
 &&{}+\mathcal T_h-\alpha a\,\mathrm{Id},
 \qquad \bar{\mathcal L}_0^{h\alpha}=\mathcal L_0\mathcal P^0_{h\alpha}.
\end{alignedat}
\end{equation}
Insert~\eqref{eq:decomposition} in~\eqref{eq:projection} and~\eqref{eq:entropy-identity}. Since $\chi(2r)=1$ wherever $a>0$, the unmarked and marked contributions are respectively
\begin{equation}\label{eq:boltzmann-terms}
\begin{aligned}
 \Theta_0(t)
 &=\frac12\int\chi(2r)\alpha^2\bar{\mathcal L}_0^{h\alpha}F_t
          \log\frac{F_t}{G_t}\,\md\bm v
 -\iint\chi(2r)\frac{F_1(v)}{f_t(v)}
          \mathcal L_0 f_t^{\otimes 2}\,\md v\,\md w,\\[4pt]
 \Theta_1(t)
 &=\frac12\int(\mathcal T_h F_t-\alpha a F_t)
          \log\frac{F_t}{G_t}\,\md\bm v
 -\iint\frac{F_1(v)}{f_t(v)}
          (\mathcal T-a\,\mathrm{Id}) f_t^{\otimes 2}\,\md v\,\md w .
\end{aligned}
\end{equation}
Thus
\begin{equation}\label{eq:boltzmann-remainder}
 \frac{\mathcal H'(t)}N
 \le \Theta_0(t)+\Theta_1(t)+C_T\left(h+\frac{\mathcal H(t)+1}{N}\right).
\end{equation}

\smallskip
\noindent\textbf{Choosing a tangent.}
For both $\Theta_0$ and $\Theta_1$, the choice of a tangent to $\log$ determines how much of the gain is charged to the actual partner.
On a collision sphere let $\mathcal A$ have jump kernel $\nu$ with $\md\omega\,\nu(\omega,\md\sigma)$ finite and symmetric.
Primes denote evaluation at $\sigma$. For any positive weight $\lambda=\lambda(\omega,\sigma)$ write $\lambda^\leftarrow=\lambda(\sigma,\omega)$.
For densities $q,p$ bounded above and away from zero, whenever the terms are integrable,
\begin{equation}\tag{T}\label{eq:tangent}
 \int (\mathcal A q)\log\frac qp\,\md\omega
 \le\iint q\left(\frac{p'}{p\lambda}-1+\log\lambda^\leftarrow\right)\md\nu\,\md\omega .
\end{equation}
Indeed, the left side equals $\iint q\log x\,\md\nu\,\md\omega$ with $x=(q'/p')/(q/p)$.
Take the tangent at $\lambda^\leftarrow$ and reverse the jump in the quotient alone,
\[
 \log x\le x/\lambda^\leftarrow-1+\log\lambda^\leftarrow,\qquad
 \iint\frac{qx}{\lambda^\leftarrow}\,\md\nu\,\md\omega
 =\iint\frac{qp'}{p\lambda}\,\md\nu\,\md\omega .
\]
In the application $p=G_t$, the ratio $p'/p$ is simply $f_t(v')f_t(w')/[f_t(v)f_t(w)]$.
Dividing it by $\lambda$ costs $\log\lambda$ on the reverse jump.
For infinite rates \S\ref{sec:drift} first cuts off the generator.

\begin{lemma}[Updates without a mark, \S\ref{sec:unmarked}]\label{lem:unmarked}
Under the assumptions of Lemma~\ref{lem:entropy}, the unmarked term in~\eqref{eq:boltzmann-terms} satisfies, for almost every $t\in[0,T]$,
\[
 \Theta_0(t)\le C_T\left(h+\frac{\mathcal H(t)+1}{N}\right).
\]
\end{lemma}

For $\Theta_0$ use~\eqref{eq:resolvent-identity} with $\mathcal L_0$ and mean $h\alpha$.
With $p=G_t$ and $\lambda=1$, the right side of~\eqref{eq:tangent} gives the drift $\chi(2r)\mathcal L_0 f_t^{\otimes 2}/f_t^{\otimes 2}$ up to the factor $\alpha^2$.
Its projections recover the reference term, but even a bounded displacement can make $G_t'/G_t$ exponentially large.
Assign gains with $\log(G_t'/G_t)>1$ to the faster particle, splitting ties equally. Its velocity alone then bounds the energy of the pair, as required to average over the other velocity.
In the centered average of these gains, replace the actual partner's summand by an upper bound depending only on the faster velocity. This gives a \hyperlink{unmarked-test}{test that uses the same spectators on reversal}. For such a gain with unequal speeds, take $\lambda=G_t'/G_t$ if the modified average exceeds one. The quotient then cancels the loss. Criterion~\eqref{eq:selection} controls the cost on reversal.
Returning to $F_t$ and removing $\alpha^2$ cost $O(h+\mathcal H(t)/N)$.

\begin{lemma}[Updates with a mark, \S\ref{sec:marked}]\label{lem:marked}
Under the assumptions of Lemma~\ref{lem:entropy}, there exists $h_0\in(0,1]$ independent of $N,\gamma,s$ such that the marked term in~\eqref{eq:boltzmann-terms} satisfies, for $0<h\le h_0$ and $0\le t\le T$,
\[
 \int_0^t\Theta_1(u)\,\md u
 \le C_T(1-s)\left(h+\frac1N\int_0^t\mathcal H(u)\,\md u\right)
     +C_T\frac{\log^4(e+N(1-s))}{N}.
\]
\end{lemma}

For $\Theta_1$, \hypertarget{partner-density}{normalize the marked gain} by its projection,
\[
 g(v)=\frac{(\pi_1\mathcal T f_t^{\otimes 2})(v)}{f_t(v)},\qquad
 S(v,w)=\frac{(\mathcal T f_t^{\otimes 2})(v,w)}{g(v)f_t(v)f_t(w)} .
\]
Under the marked gain, $S(v,w)f_t(w)$ is the conditional density of the partner $w$ given $v$. In $2\Theta_1$ the reference gain enters as $-2\int F_1g$. It suffices to bound the quotient and logarithm in~\eqref{eq:tangent} by one copy of $\int F_1g$ each, accounting separately for the losses and errors.

\emph{The quotient.}
After folding,~\eqref{eq:marked-comparison} gives $\mathcal T_h\le c_h\mathcal T$ with $c_h=1+Ch$. Applying this comparison directly would multiply the projected gain by $c_h$. Instead use $c_h\lambda$ in place of $\lambda$ in~\eqref{eq:tangent}, where $\lambda$ averages over $m=\lfloor N/2\rfloor$ candidates including the actual partner $v_2$,
\[
 \lambda=\frac1m\sum_{j=2}^{m+1}S(v_1,v_j),
 \qquad
 \frac1m\sum_{j=2}^{m+1}\frac{S(v_1,v_j)}{\lambda}
 =\mathbf1_{\{\lambda>0\}}\quad(0/0=0).
\]
The term with $j=2$ ensures $\lambda>0$ on marked jumps. The factor $c_h$ cancels in the quotient. By exchangeability the ratio $S(v_1,v_2)/\lambda$ in~\eqref{eq:tangent-bound} can be replaced by this average inside the expectation, giving at most $\int F_1g$.

\emph{The logarithm.}
The same cancellation is available on reversal. Write
\[
 \log(c_h\lambda^\leftarrow)=2\log c_h+\log(\lambda^\leftarrow/c_h).
\]
The first term costs $O(h(1-s))$ since the marking rate is $O(1-s)$. For the second, condition on the other $m-1$ candidates. If $z$ is the conditional density of the incoming pair relative to $f_t^{\otimes 2}$, then
\[
 z\log(\lambda^\leftarrow/c_h)
 \le2(z\log z-z+1)+2\big(\sqrt{\lambda^\leftarrow/c_h}-1\big).
\]
Lemma~\ref{lem:conditional} controls the entropy term. Reverse the jump in the square root and separate the actual partner,
\[
 \lambda=b+u,\qquad u=S(v_1,v_2)/m,\qquad
 2\big(\sqrt{\lambda/c_h}-1\big)\le -1+\frac{b+\min\{u,2\sqrt{c_hu}\}}{c_h}.
\]
The constant $-1$ supplies the second loss. On the positive terms use $\mathcal T_h/c_h\le\mathcal T$. For each spectator of velocity $y$, symmetry gives
\[
 \int f_t(v)g(v)S(v,y)\,\md v
 =\frac{1}{f_t(y)}\int(\mathcal T f_t^{\otimes 2})(v,y)\,\md v=g(y).
\]
Averaging $y$ under $F_1$, the $m-1$ spectators in $b$ thus contribute at most $\tfrac{m-1}{m}\int F_1g$. Together with the quotient and the reference gain this leaves at most $-m^{-1}\int F_1g\le0$. Double centering controls the losses in~\eqref{eq:marked-contribution}.
The actual partner $v_2$ is integrated against the marked gain itself, leaving the term with $\min\{S/N,\sqrt{S/N}\}$ in~\eqref{eq:candidate-ratio}.

\smallskip
\noindent\textbf{The fourth logarithm.}
After time integration, the contribution of the actual partner is bounded by a constant times
\[
 \int\min\{S/N,\sqrt{S/N}\}\,\md\mu,\qquad
 \md\mu=(\mathcal T f_t^{\otimes 2})\,\md v\,\md w\,\md t,\quad 0\le t\le T .
\]
For $E=1+|v|^2+|w|^2\le L$ the gain retains a fixed fraction of its value at $w$ on an outward half-ball of radius $c/\sqrt L$. Thus $S(v,w)f_t(w)\le C_T L^{3/2}$.
Here the time integral is crucial. The $w$ marginal of the gain is $f_t(w)g(w)$, and~\eqref{eq:integrated-gain} gives $\int_0^T g(w)\,\md t\le C_T\langle w\rangle^2$. Hence
\[
 \int_{E\le L}S\,\md\mu
 \le C_T L^{3/2}\int_{|w|\le\sqrt L}\langle w\rangle^2\,\md w
 \le C_T L^4 .
\]
Above $L$, Cauchy--Schwarz pairs the square root with the Gaussian tail in~\eqref{eq:integrated-count}. Taking $L$ a sufficiently large multiple of $\log(e+N(1-s))$ makes the tail cost $O(1/N)$ and leaves $L^4/N$ below the threshold.
For $T>0$ and $0<\rho<1/2$, Lemma~\ref{lem:gain-sharpness} gives data for which $\int\min\{S/N,\sqrt{S/N}\}\,\md\mu$ has order $(\log N)^4/N$ whenever $1-s\ge N^{-1/2+\rho}$. The entropy lower bound has one fewer logarithm.

Integrating~\eqref{eq:boltzmann-remainder} and applying Lemmas~\ref{lem:unmarked} and~\ref{lem:marked} gives, for $0<h\le h_0$,
\begin{equation}\label{eq:boltzmann-integral}
 \frac{\mathcal H(t)}N
 \le\frac{C_T}{N}\int_0^t\mathcal H(u)\,\md u
      +C_T\left(\frac{\mathcal H(0)}N+h+\frac{\log^4(e+N(1-s))}{N}\right).
\end{equation}
Gr\"onwall's inequality gives~\eqref{eq:boltzmann-bound} on the energy ball. For $h>h_0$ use~\eqref{eq:entropy-linear} and $N\le Nh/h_0$. Lemma~\ref{lem:energy-ball} now gives~\eqref{eq:boltzmann-bound} for every initial density in Theorem~\ref{thm:main}.

\subsection{Changing the reference to the Landau solution}\label{sec:landau-outline}

Put $p=f_t^{\gamma,s}$ and $u=f_t^{\mathrm L,\beta}$. By~\eqref{eq:boltzmann-bound}, $F=F_t^{N,h,\gamma,s}$ has finite relative entropy with respect to $p^{\otimes N}$. Entropy duality gives a finite second moment, so the Gaussian bounds justify the subtraction
\[
 D_{\mathrm{KL}}(F\,\|\,u^{\otimes N})-D_{\mathrm{KL}}(F\,\|\,p^{\otimes N})
 =\int F\sum_{i=1}^N\log\frac{p(v_i)}{u(v_i)}\,\md\bm v .
\]
In the entropy variational inequality relative to $p^{\otimes N}$, use $\lambda>0$ times this sum as the test function. The exponential moment factors as $(\int p(p/u)^\lambda)^N$, giving
\begin{equation}\label{eq:change-reference}
 D_{\mathrm{KL}}(F\,\|\,u^{\otimes N})
 \le (1+\lambda^{-1})D_{\mathrm{KL}}(F\,\|\,p^{\otimes N})
       +N D_{1+\lambda}(p\,\|\,u).
\end{equation}
The last term depends only on the two one-particle solutions.

\begin{lemma}[Grazing collisions in R\'enyi divergence, \S\ref{sec:diffusion}]\label{lem:renyi}
Let $s<1$ and take the kernel and $f_0$ of Theorem~\ref{thm:main}. For some $\lambda>0$ depending only on $T,f_0$ and the constants in~\eqref{eq:kernel}, uniformly for $-3\le\beta\le-1$,
\begin{equation}\label{eq:renyi-limit}
 \sup_{0\le t\le T} D_{1+\lambda}(f_t^{\gamma,s}\,\|\,f_t^{\mathrm L,\beta})
 \le C_T(1-s+|\gamma-\beta|).
\end{equation}
\end{lemma}

Differentiating $\int p(p/u)^\lambda$ and adding and subtracting $\mathcal Q_{\rm L}^\beta(p,p)$ separates the error in the grazing approximation from the evolution under a common Landau operator.
Moving an angular difference onto $(p/u)^\lambda$ in \S\ref{sec:arcs} introduces $\nabla\log(p/u)$. The Landau dissipation in \S\ref{sec:diffusion} controls precisely this gradient, even when no uniform bound on $\nabla\log u$ is available.

\subsection[Completion of the proof of Theorem~\ref*{thm:main}]{Completion of the proof of Theorem~\ref{thm:main}}\label{sec:endpoints}

\noindent\textbf{The Landau estimate.}
For $s<1$, $0<h\le1$ and any $-3\le\beta\le-1$, apply~\eqref{eq:change-reference} with $F=F_t^{N,h,\gamma,s}$.
By~\eqref{eq:boltzmann-bound}, \eqref{eq:renyi-limit} and $\log^4(e+x)\le C(1+x)$ for $x\ge0$,
\begin{equation}\label{eq:landau-beta}
 \sup_{t\le T}D_{\mathrm{KL}}\bigl(F_t^{N,h,\gamma,s}\,\|\,(f_t^{\mathrm L,\beta})^{\otimes N}\bigr)
 \le C_T\big[\mathcal H_0^N+Nh+1+N(1-s+|\gamma-\beta|)\big].
\end{equation}
Choosing $\beta=\gamma$ gives~\eqref{eq:landau-bound}. The freedom to fix $\beta$ will also give the diffusion endpoint.

\smallskip
\noindent\hypertarget{bk-limit-proof}{\textbf{The BK model.}}
Keep $N$ and $F_0^N$ fixed in both limits below. For fixed $\gamma,s$ with $s<1$, the $L^1$ limit~\eqref{eq:fixed-n} as $h\downarrow0$ and lower semicontinuity at each $t$ extend~\eqref{eq:boltzmann-bound} and~\eqref{eq:landau-beta} to $h=0$, since both references are independent of $h$.

\smallskip
\noindent\hypertarget{diffusion-limit-proof}{\textbf{The diffusion endpoint.}}
Fix $h\in[0,1]$ and $-3\le\beta\le-2$.
To keep the Landau reference fixed in~\eqref{eq:landau-beta} even at $\beta=-3$, approach $s=1$ along a line of constant $\gamma+2s$.
Take the normalized \emph{angular} densities of the inverse power laws and choose the radial exponents separately,
\begin{equation}\label{eq:diffusion-sequence}
 1/2\le s_n\uparrow1,\qquad
 \gamma_n=\beta+2(1-s_n),\qquad \gamma_n+2s_n=\beta+2\in[-1,0].
\end{equation}
Lemma~\ref{lem:a-physical} gives a uniform Fisher gap, so~\eqref{eq:landau-beta} holds uniformly in $n,\beta$.
Since $\gamma_n\to\beta$, the $L^1$ convergence~\eqref{eq:fixed-n-grazing} and lower semicontinuity at fixed reference give
\[
 D_{\mathrm{KL}}\bigl(F_t^{N,h,\beta,1}\,\|\,(f_t^{\mathrm L,\beta})^{\otimes N}\bigr)
 \le\liminf_{n\to\infty}
 D_{\mathrm{KL}}\bigl(F_t^{N,h,\gamma_n,s_n}\,\|\,(f_t^{\mathrm L,\beta})^{\otimes N}\bigr)
 \le C_T(\mathcal H_0^N+Nh+1).
\]
Since $f_t^{\beta,1}=f_t^{\mathrm L,\beta}$ and $\log^4 e=1$, this is both~\eqref{eq:boltzmann-bound} and~\eqref{eq:landau-bound} at $s=1$. \hfill$\square$

\section{Entropy and Fisher information for one collision}\label{sec:collision}

Sections~\ref{sec:resolvent} and~\ref{sec:drift} bound the collision term in~\eqref{eq:entropy-identity}. The Fisher information estimate in \S\ref{sec:fisher} enters the lower bound and the construction of the reference solution.

In Sections~\ref{sec:collision}--\ref{sec:boltzmann} use the notation of \S\ref{sec:entropy}, with $s<1$, $0<h\le1$ and~\eqref{eq:energy-ball} unless otherwise specified. Write $F=F_t$, $F_1$ for its first marginal and $G=f^{\otimes N}$ with $f=f_t^{\gamma,s}$. Constants may depend on $T,f_0$ and~\eqref{eq:kernel}, independently of the density bounds in~\eqref{eq:energy-ball}. On each collision sphere fix the spectators, center $y$ and speed $r>0$, and write
\[
 v=y+\tfrac r2\omega,\qquad w=y-\tfrac r2\omega,\qquad
 E=1+|v|^2+|w|^2,\qquad f^{\otimes 2}(v,w)=f(v)f(w).
\]
Since $G/f^{\otimes2}$ is constant on the sphere and $\int\bar{\mathcal L}^h F\,\md\omega=0$, replacing $G$ by $f^{\otimes2}$ leaves the collision integral unchanged.

\subsection{The binary collision resolvent}\label{sec:resolvent}

Instantaneous and cumulative collisions satisfy the same angular moment bound, even at infinite collision rate.

\begin{lemma}\label{lem:binary-kernel}
For any $r,h>0$, removing the angular cutoff gives reversible Markov operators $e^{t\mathcal L}$ and $\mathcal P_h$ by strong convergence in $L^1(\mathbb S^2)$.
Folding the kernel onto the forward hemisphere leaves both operators unchanged on even functions.
For the jump kernel $\nu$ of $\mathcal L$ or for $\nu=\mathcal P_h/h$, and every $k>0$,
\begin{equation}\label{eq:angular-moment}
 \int\min(1,k^2\sin^2\theta)\,\md\nu\le Cr^\gamma\min(k^2,k^{2s}).
\end{equation}
The bound also holds for any rotation invariant subkernel and the corresponding resolvent divided by $h$.
Let $\Phi(v,w)=\Phi(w,v)$ have velocity Hessian bounded by $A$ along a collision sphere. For the azimuthal average $\mathcal C_\theta$ on that sphere,
\[
 \|(\mathcal C_\theta-\mathrm{Id})\Phi\|_\infty\le CAr^2\sin^2\theta .
\]
The same holds if the velocity gradient is $A$-Lipschitz.
\end{lemma}

The moment bound controls individual deflections. The estimate for symmetric functions also applies to the approximations in Section~\ref{sec:app-b} before any logarithmic derivative bounds are available.

\begin{proof}
Swapping the labels sends $\omega$ to $-\omega$. For smooth even functions the substitution $\sigma\mapsto-\sigma$ on the backward hemisphere folds $b_s$ into $\hat b_s$ on the forward hemisphere, first with $|\omega\cdot\sigma|\le\cos\varepsilon$ and then as $\varepsilon\downarrow0$.
Indeed, for smooth functions the azimuthal mean increment is $O(\theta^2)$ at the forward pole, and
\[
 \md\hat\lambda_s=2\pi\hat b_s(\cos\theta)\sin\theta\,\md\theta,\qquad
 \int_0^{\pi/2}\sin^2\theta\,\md\hat\lambda_s=4 .
\]
By the Funk--Hecke formula the azimuthal average $\mathcal C_\theta$ acts on a harmonic $Y_\ell$ of degree $\ell$ by the Legendre polynomial $\mathsf P_\ell(\cos\theta)$.
For the forward generator the cutoff eigenvalues $a_{\ell,\varepsilon}$ of $-\mathcal L$ increase to $a_\ell$, where
\[
 a_\ell(r)=r^\gamma\int_0^{\pi/2}[1-\mathsf P_\ell(\cos\theta)]\,\md\hat\lambda_s,
 \qquad e^{t\mathcal L}Y_\ell=e^{-ta_\ell}Y_\ell,\qquad
 \mathcal P_hY_\ell=\frac{Y_\ell}{1+ha_\ell}.
\]
More precisely, for $P(\theta)=\mathsf P_\ell(\cos\theta)$ and $\ell\ge1$, put $\lambda_\ell^2=\ell(\ell+1)$. The \hypertarget{legendre-estimate}{Legendre equation} gives
\[
 -P'(\theta)=\frac{\lambda_\ell^2}{\sin\theta}\int_0^\theta P(t)\sin t\,\md t .
\]
Since $|P|\le1$ by contractivity, $|P'|\le\lambda_\ell^2\tan(\theta/2)\le\lambda_\ell^2\theta$ on the forward hemisphere. Thus $0\le1-P\le\lambda_\ell^2\theta^2/2$ and $a_\ell(r)\le Cr^\gamma\lambda_\ell^2$. For $\theta\le1/\lambda_\ell$ one has $P\ge1/2$, hence $-P'\ge\lambda_\ell^2\theta/4$ and $1-P\ge\lambda_\ell^2\theta^2/8$.
The original full-sphere multiplier is finite too, since the backward rate is finite.
The cutoff semigroup and the geometric mixture~\eqref{rem:sampling} are reversible Markov operators.
By contractivity and density of finite harmonic sums they converge uniformly on continuous functions and strongly in $L^1$, preserving both properties.
Integration in the fixed variables with radial weight $r^2$ gives strong $L^1$ convergence on configuration space by domination, also for $\mathcal P_h\to\mathrm{Id}$ as $h\downarrow0$.

The two conventions agree on even harmonics, hence on even functions. Averaging over pairs preserves exchangeability. For exchangeable data the Poisson series therefore gives the same CBK density at every time, though labelled paths may differ. For \hyperlink{odd-mode}{nonexchangeable data} even the grazing limits can differ.

\smallskip
\noindent\textbf{Angular moments.}
A sequence of forward deflections can end in the backward hemisphere. Folding the final transition on even functions preserves $\sin^2\theta$.
In particular, $1-\mathsf P_2(\cos\theta)=\tfrac32\sin^2\theta$ gives \hypertarget{degree-two}{$a_2=6r^\gamma$} and
\[
 \frac1h\int\sin^2\theta\,\mathcal P_h(\omega,\md\sigma)
 =\frac{2}{3h}\left(1-\frac1{1+6hr^\gamma}\right)=\frac{4r^\gamma}{1+6hr^\gamma}.
\]
For the jump kernel of $\mathcal L$, the second moment proves~\eqref{eq:angular-moment} if $k\le1$. For $k>1$,~\eqref{eq:kernel} bounds the integral by
\[
 C(1-s)r^\gamma\left(k^2\int_0^{1/k}\theta^{1-2s}\,\md\theta+
 \int_{1/k}^{\pi/2}\theta^{-1-2s}\,\md\theta\right)\le Cr^\gamma k^{2s}.
\]
For $\mathcal P_h$ fix $\omega$ and replace the integrand by the comparable function
$\varphi(\sigma)=1-\exp[-k^2(1-(\omega\cdot\sigma)^2)]$.
Its spherical Hessian is bounded by $Ck^2$, so cancellation of the linear term gives
$\|(\mathcal C_\theta-\mathrm{Id})\varphi\|_\infty\le C\min(1,k^2\sin^2\theta)$ by evenness.
As $\varphi(\omega)=0$, the resolvent identity gives
$\mathcal P_h\varphi(\omega)/h=\mathcal P_h\mathcal L\varphi(\omega)\le\|\mathcal L\varphi\|_\infty$, bounded as above.
The same proof applies to every rotation invariant subkernel and its resolvent.

\smallskip
\noindent\hypertarget{pair-taylor}{\textbf{Symmetric functions.}}
Along a unit-speed great circle, $v,w$ have opposite velocities and opposite accelerations, all of length $r/2$. A half-circle interchanges $v,w$, so symmetry gives $|\nabla_v\Phi-\nabla_w\Phi|\le CAr$ by integration along that arc. The acceleration term and the Hessian term in the second derivative are thus both $O(Ar^2)$. Taylor's formula, azimuthal cancellation and folding prove the estimate, also for Lipschitz gradients.
\end{proof}

\subsection{Two bounds for the entropy change}\label{sec:drift}

The two entropy bounds below allow a choice of drift on each sphere.

\begin{lemma}\label{lem:entropy-transfer}
For the finite reversible kernel and densities in~\eqref{eq:tangent},
\begin{equation}\label{eq:drift}
 \int\mathcal A q\log\frac qp\le
 \begin{cases}
 \displaystyle\int q\,\frac{\mathcal A p}{p},\\[4pt]
 \displaystyle \tfrac18\int q\int|\log(p'/p)|^2\,\md\nu .
 \end{cases}
\end{equation}
For $q=\mathcal P_h F$ and $p=f^{\otimes 2}$, both bounds extend to $\mathcal A=\mathcal L$ and to the generator of any rotation invariant subkernel on the sphere.
For any $q,F$ of equal mass, if $\int(\mathcal A q)\log(q/p)\le\int q\Phi$ and $|\Phi|\le M$, then
\begin{equation}\label{eq:entropy-transfer}
 \int(\mathcal A q)\log\frac qp-\frac1h\int(q-F)\log\frac qF
 \le\int F\big[\Phi+C\min(M,hM^2)\big].
\end{equation}
\end{lemma}

With $q=\mathcal P_hF$, $p=f^{\otimes 2}$ and $\mathcal A=\mathcal L$, the left side of~\eqref{eq:entropy-transfer} is the CBK collision integral by~\eqref{eq:resolvent-identity}.

\begin{proof}
The first bound in~\eqref{eq:drift} follows from~\eqref{eq:tangent} at $\lambda=1$.
For the second, symmetrize the integral over jumps. Its integrand becomes
$\tfrac12(q'-q)[\log(p'/p)-\log(q'/q)]$.
For $a,b>0$ and $u\in\mathbb R$ use the logarithmic mean inequality and complete the square,
\[
 (a-b)\big[u-\log(a/b)\big]\le(a-b)u-\frac{2(a-b)^2}{a+b}
 \le\tfrac18(a+b)u^2 .
\]
Taking $(a,b,u)=(q',q,\log(p'/p))$ and using reversibility gives the second bound.
Either estimate applies to any part of $\nu$ selected by a weight in $[0,1]$ invariant under reversal.

\smallskip
\noindent\textbf{Returning to the incoming density.}
In~\eqref{eq:entropy-transfer} the excess over $\int F\Phi$ is at most
$h^{-1}\int(q-F)[h\Phi-\log(q/F)]$.
The same square with $(a,b,u)=(q,F,h\Phi)$ and $\int q=\int F$ bounds it by $(hM^2/4)\int F$.
Dropping the dissipation instead gives $2M\int F$. Together these bounds prove~\eqref{eq:entropy-transfer}.

To apply~\eqref{eq:drift} to $\mathcal L$, truncate only the generator, keeping $q=\mathcal P_h F$ fixed.
Its truncated action on $q$ has multipliers $-a_{\ell,\varepsilon}/(1+ha_\ell)$ on $F$, converging to $-a_\ell/(1+ha_\ell)$ and bounded in modulus by $1/h$.
Thus Parseval gives convergence in $L^2$ to $(q-F)/h$. On spheres in $A$ the logarithm $\log(q/p)$ is bounded by~\eqref{eq:energy-ball} and the Gaussian bounds on $f$.
The right sides converge by the angular cancellation below. The same argument applies to a rotation invariant subkernel, with the full resolvent since its truncated eigenvalues are bounded by $a_\ell$, or with its own resolvent using its own eigenvalues.

\smallskip
\noindent\textbf{Angular cancellation.}
For $p=f^{\otimes 2}$ the bounds needed in~\eqref{eq:drift} are, for $0\le\theta\le\pi/2$,
\begin{equation}\label{eq:angular-cancellation}
\begin{aligned}
 \left|\log\frac{f(v')f(w')}{f(v)f(w)}\right|&\le C\min(r\sqrt E,r^2E)\sin\theta,\\
 \left|\frac{\mathcal C_\theta f^{\otimes 2}}{f^{\otimes 2}}-1\right|&\le CEr^2\sin^2\theta
 \qquad(r\sqrt E\sin\theta\le2).
\end{aligned}
\end{equation}
For $\Phi=\log f^{\otimes2}$, \eqref{eq:reference-bounds} gives $A=CE$ in the \hyperlink{pair-taylor}{great-circle calculation} and $|\nabla_v\Phi-\nabla_w\Phi|\le C\sqrt E$. Hence
\[
 |\nabla_\omega\log f^{\otimes 2}|\le C\min(r\sqrt E,r^2E),\qquad
 |\nabla_\omega^2\log f^{\otimes 2}|+|\nabla_\omega^2 f^{\otimes 2}|/f^{\otimes 2}\le CEr^2 .
\]
Integrating the first bound gives the log increment since $\theta\le(\pi/2)\sin\theta$.
Thus $f^{\otimes 2}$ stays comparable along the arc if $r\sqrt E\sin\theta\le2$, and Taylor's formula with the linear term canceled gives the second line of~\eqref{eq:angular-cancellation}.
Without the restriction, the same formula and the Gaussian bounds give
\[
 |(\mathcal C_\theta-\mathrm{Id}) f^{\otimes 2}|\le Cr^2 e^{-cE}\sin^2\theta,\qquad
 |(\mathcal C_\theta-\mathrm{Id})\log f^{\otimes 2}|\le CE\min(1,r^2\sin^2\theta).
\]
This justifies the cutoff limit in~\eqref{eq:drift}.
\end{proof}

By~\eqref{eq:angular-moment} with $k=r$, both generators acting on $\log f^{\otimes 2}$ are bounded by $CEr^\gamma\min(r^2,r^{2s})$. Since $\gamma\ge-3$ and $\gamma+2s\le0$,
\begin{equation}\label{eq:log-bound}
 |\bar{\mathcal L}^{h}\log f^{\otimes 2}|+|\mathcal L\log f^{\otimes 2}|\le CE(1+1/r).
\end{equation}
The same estimate holds for every rotation invariant subkernel and its own resolvent by~\eqref{eq:angular-moment}.
\hypertarget{small-alternative}{For $r\le2$}, the second bound in~\eqref{eq:drift},~\eqref{eq:angular-cancellation} and the angular second moment give, for $q=\mathcal P_hF$ and any such restriction $\mathcal A$,
\[
 \int(\mathcal A q)\log(q/f^{\otimes 2})
 \le C\min(Er^{\gamma+2},E^2r^{\gamma+4})\int q\le CE^{3/2}\int F .
\]
The geometric mean is $E^{3/2}r^{\gamma+3}\le4E^{3/2}$ and $\int q=\int F$.

\smallskip
\noindent\textbf{The reference equation.}
For $f=f_t^{\gamma,s}$ or $f=f_t^{\mathrm L,\beta}$ with $-3\le\beta\le-2$, $\partial_t f=\pi_1\mathcal A f^{\otimes 2}$, where $\mathcal A$ is $\mathcal L$ or $r^\beta\Delta_{\mathbb S^2}$, respectively.
Indeed, $\nabla_v-\nabla_w=2\nabla_{v-w}$ at fixed $y$ gives
\[
 r^\beta\Delta_{\mathbb S^2}=\tfrac14(\nabla_v-\nabla_w)\cdot
 \big[r^{\beta+2}(\mathrm{Id}-\omega\otimes\omega)(\nabla_v-\nabla_w)\big].
\]
Applying this to $f^{\otimes 2}$ and integrating in $w$ gives~\eqref{eq:landau}. The flux is tangent to $r=\varepsilon$ even for $\beta=-3$, and decays at infinity by~\eqref{eq:reference-bounds}.
The angular Hessian bound gives $|r^\beta\Delta_{\mathbb S^2}\log f^{\otimes 2}|\le CEr^{\beta+2}\le CE(1+r^{-1})$, as in~\eqref{eq:log-bound}. Concavity therefore gives
\begin{equation}\label{eq:reference-time}
 \partial_t\log f(v)=\int f(w)\frac{\mathcal A f^{\otimes 2}}{f^{\otimes 2}}\,\md w
 \ge\int f(w)\mathcal A\log f^{\otimes 2}\,\md w\ge-C\langle v\rangle^2 .
\end{equation}
The negative part of the quotient in~\eqref{eq:reference-time} is at most $CE(1+r^{-1})$, whose $f(w)$-average is at most $C\langle v\rangle^2$. Integrating from positive times and using continuity at zero gives
\[
 \int_0^T|\partial_t\log f_t(v)|\,\md t
 =\log\frac{f_T(v)}{f_0(v)}+2\int_0^T(\partial_t\log f_t(v))_-\,\md t
 \le C_T\langle v\rangle^2 .
\]
Thus $\int_0^T\!\int f_t(w)|\mathcal A f_t^{\otimes 2}/f_t^{\otimes 2}|\,\md w\,\md t\le C_T\langle v\rangle^2$. Under~\eqref{eq:energy-ball}, $F_1$ is bounded with compact support, justifying~\eqref{eq:projection} for almost every time.

For the Boltzmann reference and any subkernel $\mathcal T$ of the jump kernel $\nu$ of $\mathcal L$ with uniformly bounded mass,
\begin{equation}\label{eq:integrated-gain}
\begin{gathered}
 0\le\frac{(\pi_1\mathcal T f^{\otimes 2})(v)}{f(v)}\le\partial_t\log f(v)+C\langle v\rangle^2,\\
 \int_0^T\left(\frac{(\pi_1\mathcal T f^{\otimes 2})(v)}{f(v)}+|\partial_t\log f(v)|\right)\,\md t
 \le C_T\langle v\rangle^2 .
\end{gathered}
\end{equation}
Indeed, for $x=f(v')f(w')/[f(v)f(w)]$ the \hypertarget{before-projection}{remainder} in~\eqref{eq:reference-time} satisfies
\[
 \begin{aligned}
 \frac{\mathcal L f^{\otimes 2}}{f^{\otimes 2}}-\mathcal L\log f^{\otimes 2}
 &=\int(x-1-\log x)\,\md\nu\\
 &\ge\int(x-1-\log x)\,\md\mathcal T
 \ge\frac{\mathcal T f^{\otimes 2}}{f^{\otimes 2}}-CE
 \end{aligned}
\]
since $|\log x|\le CE$, with $C$ depending also on the mass bound.
Average against $f(w)\,\md w$ and use~\eqref{eq:log-bound}, then integrate in time.

\subsection{Fisher information for a binary collision}\label{sec:fisher}

The following estimate applies without the energy restriction~\eqref{eq:energy-ball}. Only the lower bound in Section~\ref{sec:lower} uses its particle version.

\begin{lemma}\label{lem:pair-fisher}
Write $I(P)=4\int|\nabla\sqrt P|^2$. For $h>0$, $I(\mathcal P_h P)\le I(P)$ whenever $P$ is a density symmetric in the colliding pair.
For exchangeable initial data with $I(F_0)<\infty$, the CBK law satisfies, for $t\ge0$,
\begin{equation}\label{eq:particle-fisher}
 I(F_1)\le\frac{I(F)}N\le\frac{I(F_0)}N,\qquad
 \int\frac{F(\bm v)}{|v_1-v_2|^2}\,\md\bm v\le\frac{I(F)}N .
\end{equation}
\end{lemma}

Fournier--Mischler~\cite{FM} and Tabary~\cite{Tabary} use particle Fisher information for the BK dynamics. For the resolvent, the spherical Fisher gap absorbs the derivative of $r^\gamma$ and leaves the dissipation used in Lemma~\ref{lem:a-flow}.

\begin{proof}
Cauchy--Schwarz for the marginal and Hardy's inequality in $v_1$ bound both left sides of~\eqref{eq:particle-fisher} by $4\int|\nabla_{v_1}\sqrt F|^2=I(F)/N$.
It suffices to prove $I(\mathcal P_h F)\le I(F)$ for $F$ symmetric in the selected pair. Convexity then gives the bound for the average over pairs, which preserves exchangeability, hence for its iterates and their Poisson mixture starting from $F_0$.

For smooth positive $F$ put $q=\mathcal P_h F$ and $J(q)=\int|\nabla_{\bm v}q|^2/q\,\md\omega$, differentiating before restriction to the sphere.
For $r>0$, $q$ is smooth by rapid decay of the harmonic coefficients of $F$ and local bounds on radial derivatives of $(1+ha_\ell)^{-1}$ uniform in $\ell$.
Since $q-F=h\mathcal L q$, convexity gives $J(q)-J(F)\le hJ'(q)[\mathcal L q]$.
To estimate this derivative write $\mathcal R=\omega\times\nabla_\omega$ and use
\[
 |\nabla_v u|^2+|\nabla_w u|^2
 =\tfrac12|\nabla_y u|^2+2r^{-2}\big(|r\partial_r u|^2+|\mathcal R u|^2\big).
\]
Only $D=r\partial_r$ fails to commute with $\mathcal L$, since $\mathcal L$ is rotation invariant and independent of $y$ and the other velocities. Its commutator is $[r\partial_r,\mathcal L]=\gamma\mathcal L$.

Write $\Delta u=u'-u$ and $\md\pi=\mathbf1_{\{\omega\cdot\sigma\ge0\}}\hat b_s(\omega\cdot\sigma)\,\md\omega\,\md\sigma$.
For each derivative $D$ above or in a spectator velocity, put $X=D\log q$.
Differentiating $\int|Dq|^2/q\,\md\omega$ along $\mathcal L q$ gives the commutator term $2\int X[D,\mathcal L]q\,\md\omega$ plus
\[
 \int[2X\mathcal L(qX)-X^2\mathcal L q]\,\md\omega
 =-r^\gamma\iint q|\Delta X|^2\,\md\pi
\]
by reversibility. For $X=r\partial_r\log q$ the extra term is $-\gamma r^\gamma\iint\Delta X\,\Delta q\,\md\pi$.
These identities follow first with an angular cutoff, removable since products of differences are $O(\theta^2)$. Discarding the nonpositive center and spectator terms gives
\begin{equation}\label{eq:fisher-balance}
\begin{aligned}
 \frac{r^{2-\gamma}}2J'(q)[\mathcal L q]
 &\le-\iint\left[q|\Delta\mathcal R\log q|^2
       +\frac{q+q'}2|\Delta X|^2+\gamma\Delta X\,\Delta q\right]\md\pi\\
 &\le-\left(1-\frac{\gamma^2}{4\Lambda_{b_s}}\right)
       \iint q|\Delta\mathcal R\log q|^2\,\md\pi\le0 .
\end{aligned}
\end{equation}
Indeed the last two terms in brackets sum to at least $-\gamma^2|\Delta q|^2/[2(q+q')]$.
By Imbert--Silvestre--Villani~\cite[Eq.~(1.4)]{ISV} in the form~\eqref{eq:a-isv}, the integral of $|\Delta q|^2/(q+q')$ is bounded by the angular square divided by $2\Lambda_{b_s}$. Folding preserves both integrals since $\mathcal R$ preserves evenness.
By~\eqref{eq:kernel} the remaining fraction is at least $\eta/(9+\eta)$, which gives the dissipation in~\eqref{eq:a-step}.

Integrate $J(q)\le J(F)$ off the diagonal. A cutoff at $r=\varepsilon$ costs $O(\varepsilon^{-2}\varepsilon^3)$ locally in squared gradient norm, since energy conservation makes $q$ locally bounded.
Approximation of $\sqrt F$ in $H^1$ by smooth positive symmetric functions, $L^1$ contractivity and lower semicontinuity of $I$ give the general case.
\end{proof}

\section{Averaging over particle pairs}\label{sec:averaging}

This section proves Lemma~\ref{lem:small-speed} for drifts as singular as $1/r$. The conditional entropy estimate also controls the choice of tangents for both kinds of updates in Section~\ref{sec:boltzmann}.

For a pair observable $\Phi$, subtract the mean in each variable,
\begin{equation}\label{eq:centering}
 \Phi^\circ(v,w)=\Phi(v,w)-\int\Phi(v,z)f(z)\,\md z
 -\int\Phi(z,w)f(z)\,\md z+\iint\Phi f^{\otimes 2} .
\end{equation}
By exchangeability,
\[
 \mathbb E_F(\Phi-\Phi^\circ)(v_1,v_2)
 =\iint F_1(v)f(w)[\Phi(v,w)+\Phi(w,v)]\,\md v\,\md w-\iint\Phi f^{\otimes 2} .
\]
For symmetric $\Phi$ the first term is twice the desired projection. The last term vanishes for a drift and is nonpositive for a nonnegative error.
For a singular drift, the difficulty is to retain both projections when bounding the centered term.

\subsection{Conditioning on the other particles}\label{sec:conditioning}

Why use only half the particles as possible partners? The average still has order $N$ summands, and after conditioning on all of them at least $N/2$ exchangeable particles remain to share the conditional entropy.

\begin{lemma}\label{lem:conditional}
Fix disjoint sets of labels. Let $Y$ consist of at most $m=\lfloor N/2\rfloor$ velocities and $X$ of $k=1$ or $2$ others.
The expected conditional entropy satisfies
\[
 \mathbb E_{F_Y}D_{\mathrm{KL}}(F_{X\mid Y}\,\|\,f^{\otimes k})
 \le\frac{k}{N-\#Y}\mathcal H(t).
\]
Consequently, for any integrable $Z(X,Y)$ and $\lambda>0$,
\begin{equation}\label{eq:conditional-entropy}
 \lambda\mathbb E_F Z(X,Y)
 \le\frac{2k}N\mathcal H(t)+\mathbb E_{F_Y}\log\int e^{\lambda Z(x,Y)}f^{\otimes k}(x)\,\md x .
\end{equation}
For $|\Phi(v,w)|\le C(1+|v|^2+|w|^2)$, centering as in~\eqref{eq:centering} gives, with $C_T$ depending also on $C$,
\begin{equation}\label{eq:centered-bound}
 \big|\mathbb E_F\Phi^\circ(v_1,v_2)\big|\le\frac{C_T}N\big(\mathcal H(t)+1\big).
\end{equation}
\emph{Averaging over partners.} Take $X=v_1$ and $Y=(v_2,\ldots,v_{m+1})$. Write $\|\cdot\|_\delta$ for the norm in $L^2(e^{-\delta\langle v\rangle^2}\,\md v)$, $\delta>0$.
If $g$ takes values in this space, $\sup_w\|g(w)\|_\delta\le C$ and $\int g(w)f(w)\,\md w=0$, then
\begin{equation}\label{eq:weighted-square}
 \mathbb E_F\left\|\frac1m\sum_jg(Y_j)\right\|_\delta^2\le\frac{C_T}N\big(\mathcal H(t)+1\big).
\end{equation}

\emph{Changing the summands.} Let $Z_0,Z$ be integrable functions of $(v,Y)$ with $\int Z_0(v,Y)f(v)\,\md v=0$ for each $Y$.
Fix $2\delta>0$ below the Gaussian decay exponent in~\eqref{eq:reference-bounds}. Assume
\begin{equation}\label{eq:selection}
 Z(v,Y)\le C\langle v\rangle^2,\qquad
 \mathbb E_F\int\big[Z_0^2+(Z-Z_0)_+\big]e^{-\delta\langle v\rangle^2}\,\md v
 \le\frac{C_T}N\big(\mathcal H(t)+1\big),
\end{equation}
with the pointwise bound for all $v$ and $F_Y$-almost every $Y$. Then $\mathbb E_F Z(v_1,Y)\le C_T(\mathcal H(t)+1)/N$.
\end{lemma}

Jabin--Wang~\cite{JW} use double centering for bounded observables. The one-sided criterion~\eqref{eq:selection} handles the singular drift in \S\ref{sec:small-speeds} and large gains in \S\ref{sec:unmarked}.

\begin{proof}
Given $Y$, the remaining $N-\#Y$ particles are exchangeable. Their expected conditional relative entropy is $\mathcal H(t)-D_{\mathrm{KL}}(F_Y\,\|\,f^{\otimes\#Y})$ by the chain rule. By Remark~\ref{rem:chaos}, $X$ accounts for at most the fraction $k/(N-\#Y)$ of this amount. The conditional variational inequality and $N-\#Y\ge N/2$ give~\eqref{eq:conditional-entropy}.

Put $V=m^{-1}\sum_jg(Y_j)$. In every off-diagonal term, exchangeability permits replacing $Y_i$ by $v_1$. Sum over $i\ne j$, then condition on $Y$ and use $\int gf=0$,
\[
\begin{aligned}
 \mathbb E_F\|V\|_\delta^2
 &=m^{-1}\mathbb E_F\|g(Y_1)\|_\delta^2+(1-m^{-1})\mathbb E_F\langle g(v_1),V\rangle_\delta\\
 &\le C^2/m+C\mathbb E_F\big[\|F_{v_1\mid Y}-f\|_1\|V\|_\delta\big]\\
 &\le C^2/m+2C^2\mathcal H(t)/N+\tfrac12\mathbb E_F\|V\|_\delta^2
\end{aligned}
\]
by Pinsker's inequality and the conditional entropy bound. Since $m\ge N/3$, this proves~\eqref{eq:weighted-square}.

Under~\eqref{eq:selection}, expand the exponential at zero up to $\min(Z_0,C\langle v\rangle^2)$ and use the mean value theorem for any further increase. Then
\[
 e^{\lambda Z}\le1+\lambda Z_0+
 e^{\lambda C\langle v\rangle^2}\big[\tfrac12\lambda^2 Z_0^2+\lambda(Z-Z_0)_+\big].
\]
Integrate against $f$ using $\int Z_0 f=0$. For small $\lambda>0$, $fe^{\lambda C\langle v\rangle^2}\le C_T e^{-\delta\langle v\rangle^2}$.
Now~\eqref{eq:selection} and $\log x\le x-1$ bound the logarithmic term in~\eqref{eq:conditional-entropy} by $C_T(\mathcal H(t)+1)/N$.

For~\eqref{eq:centered-bound} split $\Phi$ at $|v|=|w|$ \emph{before} centering and transpose the part on $|v|<|w|$. By exchangeability and linearity it suffices to consider $|\Phi(v,w)|\le C\langle v\rangle^2$. Take $Z=Z_0=m^{-1}\sum_j\Phi^\circ(v,Y_j)$.
Then $|Z|\le C\langle v\rangle^2$, and~\eqref{eq:weighted-square} applies to $g(w)=\Phi^\circ(\cdot,w)$ by centering in $w$.
Apply~\eqref{eq:selection} to both signs and use exchangeability.
\end{proof}

\noindent\hypertarget{preserve-projections}{\textbf{Keeping the two projections.}}
For $Z_0=m^{-1}\sum_j\Phi^\circ(v,Y_j)$, replacing $\Phi(v,Y_j)$ by $\widetilde\Phi_j(v)$ depending on $Y$ gives by exchangeability
\[
\begin{aligned}
 \frac1m\sum_j\mathbb E_F\widetilde\Phi_j(v_1)
 &=\mathbb E_F(\Phi-\Phi^\circ)(v_1,v_2)+\mathbb E_F Z(v_1),\\
 Z(v)&=Z_0(v)+\frac1m\sum_j[\widetilde\Phi_j(v)-\Phi(v,Y_j)] .
\end{aligned}
\]
For integrable summands, both projections still involve $\Phi$. Only the positive part of the change enters~\eqref{eq:selection}.

\subsection{Pairs with small relative speed}\label{sec:small-speeds}

Near $r=0$, switching to a second bound on selected spheres preserves both projections of the singular drift up to the same error as in~\eqref{eq:centered-bound}.

\begin{lemma}\label{lem:singular-selection}
Assume~\eqref{eq:energy-ball}. Let $\Phi$ vanish outside $0<r\le2$ and satisfy $|\Phi(v,w)|\le Ce^{C\langle v\rangle}/r$ there.
Fix $L>0$ and take $Y=(v_2,\ldots,v_{m+1})$, $m=\lfloor N/2\rfloor$.
For $0<|v-Y_j|\le2$ one can choose $\widetilde\Phi_j(v)$ equal to either $\Phi(v,Y_j)$ or $L(1+|v|^2+|Y_j|^2)^{3/2}$, and zero elsewhere, so that
\[
 \frac1m\sum_j\mathbb E_F\widetilde\Phi_j(v_1)
 \le \mathbb E_F(\Phi-\Phi^\circ)(v_1,v_2)
     +\frac{C_T}N(\mathcal H(t)+1).
\]
The decision between the two bounds is constant on each collision sphere at fixed spectators. The constant $C_T$ may also depend on $C,L$.
\end{lemma}

Constancy on each sphere is essential since the bounds in Lemma~\ref{lem:entropy-transfer} hold only after integration over the relative direction.

\begin{proof}
Both projections of $\Phi$ are bounded since $|v-w|\le2$ on its support and $f$ has Gaussian decay.

For large $A$ put
\[
 V(v)=\frac{e^{A\langle v\rangle}}m\sum_{|v-Y_i|\le6}\frac1{|v-Y_i|},
 \qquad \bar V(v)=e^{A\langle v\rangle}\int_{|v-w|\le6}\frac{f(w)}{|v-w|}\,\md w .
\]
To keep the choice fixed on the collision sphere, test at its center $y=(v+Y_j)/2$. For $r=|v-Y_j|\in(0,2]$ retain $\Phi(v,Y_j)$ precisely when
\[
 \frac{e^{A\langle y\rangle}}m\sum_{|y-Y_i|\le4}\frac1{r+|y-Y_i|}\le K .
\]
Here $|y-Y_j|=r/2$ is fixed. On failure take $\widetilde\Phi_j=L E^{3/2}$ with $w=Y_j$, and set $\widetilde\Phi_j=0$ off the speed range.

If any term is retained, take the nearest retained partner, with distance $r$ and center $y$. For every retained $Y_i$,
\[
 |y-Y_i|\le3,\qquad r+|y-Y_i|\le\tfrac32r+|v-Y_i|\le\tfrac52|v-Y_i| .
\]
Since $|\langle y\rangle-\langle v\rangle|\le1$, this test bounds $m^{-1}\sum_{\rm retained}|\Phi(v,Y_i)|$ by $CK$.
Conversely, a failed test implies $V(v)\ge cK$, since every term tested has $|v-Y_i|\le r+|y-Y_i|\le6$.
The Gaussian bound makes $\bar V$ bounded. Fix $cK\ge2\|\bar V\|_\infty+1$. As both bounds cost at most $Ce^{A\langle v\rangle}/r$,
\[
 (Z-Z_0)_+\le CV\mathbf1_{\{V\ge cK\}}\le C(V-\bar V)^2.
\]
The centered summands of $V-\bar V$ and $Z_0$ have uniformly bounded norms by local integrability of $r^{-2}$ and Gaussian decay of the weight. Thus~\eqref{eq:weighted-square} gives the integral bound in~\eqref{eq:selection}.

For $|v-Y_j|\le2$ the replacement value satisfies $LE^{3/2}\le C\langle v\rangle\langle Y_j\rangle^2$. By~\eqref{eq:energy-ball}, $\sum_j|Y_j|^2\le RN$ for $F_Y$-almost every $Y$. Hence $m\ge N/3$ gives, for every $v$,
\[
 |Z(v)|\le C+C\langle v\rangle\,m^{-1}\sum_j\langle Y_j\rangle^2
 \le C_R\langle v\rangle .
\]
Now~\eqref{eq:selection} and the \hyperlink{preserve-projections}{projection identity} give the claim.
\end{proof}

\subsection[Proof of Lemma~\ref*{lem:small-speed}]{Proof of Lemma~\ref{lem:small-speed}}\label{sec:small-speed-proof}

Let $\nu$ be the jump kernel of $\mathcal L$.
For $0<r\le2$, let $u=\log\big(f(v')f(w')/[f(v)f(w)]\big)$. By~\eqref{eq:angular-cancellation}, $|u|\le Cr\sqrt E\sin\theta$.
Taylor's inequality,~\eqref{eq:log-bound} and the angular second moment give
\[
 \left|\frac{\mathcal L f^{\otimes 2}}{f^{\otimes 2}}\right|
 \le|\mathcal L\log f^{\otimes 2}|+\tfrac12\int u^2e^{|u|}\,\md\nu
 \le CE(1+1/r)+CEr^{\gamma+2}e^{C\sqrt E}
 \le \frac{Ce^{C\sqrt E}}r=:M .
\]
Thus~\eqref{eq:drift} and~\eqref{eq:entropy-transfer} bound the right side of~\eqref{eq:resolvent-identity} by
\[
 \int F\Phi(v,w)\,\md\omega,\qquad
 \Phi=\frac{\mathcal L f^{\otimes 2}}{f^{\otimes 2}}+C\min(M,hM^2).
\]
Dropping the dissipation and using the \hyperlink{small-alternative}{second drift bound} gives $CE^{3/2}\int F\,\md\omega$ instead.
For a radial weight in $[0,1]$ multiply $\Phi$ by the weight. The same alternative remains an upper bound.

Extend $\Phi$ by zero outside $0<r\le2$. The first entry of the minimum gives $|\Phi|\le Ce^{C\langle v\rangle}/r$ since $|w|\le|v|+2$.
Average over the $m$ partners and apply Lemma~\ref{lem:singular-selection}. The radial weight is constant on each sphere, $\Phi$ is symmetric and $\int\mathcal L f^{\otimes 2}\,\md\omega=0$.
After integration with $\md v\,\md w=r^2\,\md r\,\md y\,\md\omega$, the collision term including its factor $1/2$ is therefore at most
\[
 \iint F_1(v)f(w)\Phi(v,w)\,\md v\,\md w
 -\tfrac12\iint\Phi f^{\otimes 2}+\frac{C_T}N\big(\mathcal H(t)+1\big)
\]
by~\eqref{eq:centering}. The subtracted integral is nonnegative. In the projection the second entry of the minimum now costs at most $C_T h$, since $|v|\le|w|+2$ gives
\[
 \sup_v\int_{0<r\le2}M^2 f(w)\,\md w
 \le C_T\int_{|z|\le2}|z|^{-2}\,\md z\le C_T .
\]
Canceling $f(w)$ in the drift gives the projection in~\eqref{eq:small-speed-bound} and proves Lemma~\ref{lem:small-speed}. \hfill$\square$

\section{Comparison with the Boltzmann solution}\label{sec:boltzmann}

For the two terms in~\eqref{eq:boltzmann-terms}, Lemma~\ref{lem:marked} compares $\mathcal T_h$ with $\mathcal T$ and Lemma~\ref{lem:unmarked} uses the bounded displacement of each unmarked deflection. Use the forward kernel of \S\ref{sec:boltzmann-outline} and write $f=f_t^{\gamma,s}$, $U=F/G$ and $\langle D\rangle=\iint F_1(v)f(w)D(v,w)\,\md v\,\md w$.

\subsection[Updates with a mark. Proof of Lemma~\ref*{lem:marked}]{Updates with a mark. Proof of Lemma~\ref{lem:marked}}\label{sec:marked}

To bound $\int_0^t\Theta_1(u)\,\md u$, the key step is to control the effect of the deflections before and after the first mark on the density $k_r$ in~\eqref{eq:marked-kernel}.

\noindent\textbf{Comparison of the marked kernels.}
The factors of $\mathcal T_h$ are real spherical harmonic multipliers. Thus they commute and $\mathcal T_h$ is reversible with mass $\alpha a$.
By the \hyperlink{first-ring}{first ring identity}, $\alpha\mathcal P^0_{h\alpha}\le\mathcal P_h$ on nonnegative functions. Consequently
\[
 \mathcal T_h\le\mathcal P_h\mathcal T\mathcal P_h=\mathcal P_h^2\mathcal T .
\]
It suffices to bound $\mathcal P_h$ on the marking density. After folding onto the forward hemisphere, the kernels satisfy, uniformly in $r>1$, $0<h\le h_0$ and all admissible $\gamma,s$,
\begin{equation}\label{eq:marked-comparison}
 \mathcal T_h\le (1+Ch r^{\gamma+2s})\mathcal T\le(1+Ch)\mathcal T .
\end{equation}
Both kernels vanish for $r\le1$.

On even functions $\mathcal T$ may be represented on the full sphere by half the even extension of $k_r$. For fixed outgoing direction $\sigma$ its density in the incoming direction $x$ is $k(x)=\tfrac12 k_r(\arccos|x\cdot\sigma|)$. By Fubini the density for $\mathcal P_h^2\mathcal T$ is $\mathcal P_h^2 k$. With $\theta=\arccos(x\cdot\sigma)$ and $d=\max(\sin\theta,1/r)$,
\[
 k(x)\asymp(1-s)r^\gamma\chi(r)d^{-2-2s},\qquad
 \sup_{\operatorname{dist}(x,\cdot)\le d/4}|\nabla^2 k|\le Ck(x)/d^2 .
\]
Indeed $d$ varies by at most a factor two on this ball. The density is constant near the poles. Elsewhere~\eqref{eq:kernel} and the cutoff at $r\sin\theta\asymp1$ bound both Hessian eigenvalues $k''$ and $\cot\theta\,k'$ as stated. Evenness of $\hat b_s$ gives $C^2$ regularity across the equator.

For jumps of length at most $d/4$, azimuthal averaging cancels the linear term. By~\eqref{eq:angular-moment} with parameter $1/d$, their contribution to $\mathcal L k(x)$ is at most $Ck(x)r^\gamma d^{-2s}$. For longer jumps the forward density is at most $C(1-s)r^\gamma d^{-2-2s}$. Drop the loss and use $\int k=a\le C(1-s)\chi(r)r^{\gamma+2s}$ to get
\[
 \mathcal L k(x)\le C r^\gamma d^{-2s}k(x)
   +C(1-s)r^\gamma d^{-2-2s}a\le C r^{\gamma+2s}k(x).
\]
Apply $\mathcal P_h$ to this inequality and use $\mathcal P_h k-k=h\mathcal P_h\mathcal L k$ as in \S\ref{sec:resolvent}. Since $r^{\gamma+2s}\le1$, positivity gives, for $Ch_0\le1/2$,
\[
 \mathcal P_h^2 k\le(1-Chr^{\gamma+2s})^{-2}k\le (1+C'hr^{\gamma+2s})k .
\]
Folding doubles the even densities on the forward hemisphere, proving~\eqref{eq:marked-comparison}. The folded kernel still depends only on the scattering angle, hence is reversible. Hereafter $\mathcal T_h$ denotes this kernel. Folding preserves its action on $F$ and $f^{\otimes 2}$ and precedes the choice of $\lambda$, which need not be even.

\smallskip
\noindent\textbf{Recovering the two projections.}
In the \hyperlink{partner-density}{factorization} $(\mathcal T f^{\otimes2})(v,w)=f(v)g(v)S(v,w)f(w)$, $g(v)>0$ since $a>0$ for $r\ge2$. Symmetry gives $g(v)S(v,w)=g(w)S(w,v)$.

Fix $c_h=1+Ch$ as in~\eqref{eq:marked-comparison}, independently of $r$. Let $m=\lfloor N/2\rfloor$ and $Y=(v_3,\ldots,v_{m+1})$. With $v=v_1$, $w=v_2$, put
\[
 \lambda=\frac{S(v,w)+\sum_{j=1}^{m-1}S(v,Y_j)}m,\qquad
 \lambda^\leftarrow=\frac{S(v',w')+\sum_{j=1}^{m-1}S(v',Y_j)}m .
\]
Both are positive on $a>0$, even for $m=1$. Off this set the kernel vanishes and quotients $0/0$ are set to zero.
Apply~\eqref{eq:tangent} with $q=F$, $p=G$, $\nu=\mathcal T_h$ and weight $c_h\lambda$. Since $\mathcal T_h1=\alpha a$,
\[
 \int(\mathcal T_h F-\alpha a F)\log U\,\md\bm v
 \le\mathbb E_F\frac{\mathcal T_h f^{\otimes 2}}{c_h f^{\otimes 2}\lambda}
     -\mathbb E_F\alpha a+\mathbb E_F\mathcal T_h\log(c_h\lambda^\leftarrow) .
\]
The bounds below justify the integrals for almost every $t$.

For the quotient,~\eqref{eq:marked-comparison} and exchangeability give
\begin{equation}\label{eq:tangent-bound}
 \mathbb E_F\frac{\mathcal T_h f^{\otimes 2}}{c_h f^{\otimes 2}\lambda}
 \le\mathbb E_F\!\left[g(v)\frac{S(v,w)}{\lambda}\right]
 \le\int F_1g .
\end{equation}
Indeed, averaging $S(v,w)/\lambda$ over the $m$ choices of $w$ gives $\mathbf1_{\{\lambda>0\}}$. The integral is finite since $F_1$ has bounded support and $g$ is locally bounded by the Gaussian bounds and energy conservation.
This also controls the negative part of the logarithm. For $x=U'/U$ on $A$,
$(\log(c_h\lambda^\leftarrow))_-\le x/(c_h\lambda^\leftarrow)+|\log x|$.
The first term gives the quotient upon reversal, and $|\log x|$ is bounded for fixed $N,c,C$ by~\eqref{eq:energy-ball} and the Gaussian bounds.

For the logarithm, condition on $Y$ and put $z=F_{(v,w)\mid Y}/f^{\otimes 2}$. Writing $\log(c_h\lambda^\leftarrow)=2\log c_h+\log(\lambda^\leftarrow/c_h)$ gives
\[
 z\log(c_h\lambda^\leftarrow)
 \le 2z\log c_h+2(z\log z-z+1)+2\big(\sqrt{\lambda^\leftarrow/c_h}-1\big).
\]
Integrate against $f^{\otimes 2}\,\md v\,\md w\,\mathcal T_h(\omega,\md\sigma)$ on the full space, with $0\log0=0$, and average over $Y$. Since $\alpha a\le C(1-s)$, Lemma~\ref{lem:conditional} with $k=2$ bounds the first two terms together by $C(1-s)(h+\mathcal H(t)/N)$.

Reverse the jump in the last term. For $\lambda=b+u$ with $u=S(v,w)/m$, use $2\sqrt x\le1+x$ first on $\lambda/c_h$, then on $b/c_h$ after separating $\sqrt{u/c_h}$. This gives
\[
 2\big(\sqrt{\lambda/c_h}-1\big)
 \le -1+\frac{b+\min\{u,2\sqrt{c_hu}\}}{c_h}.
\]
Integrate $-1$ exactly against $\mathcal T_h f^{\otimes 2}$ and use $\mathcal T_h/c_h\le\mathcal T$ only on the positive terms. Each spectator contributes through
\[
 \iint(\mathcal T f^{\otimes 2})S(v,Y_j)\,\md v\,\md w
 =\int f(v)g(v)S(v,Y_j)\,\md v=g(Y_j).
\]
Thus $b$ contributes at most $\tfrac{m-1}{m}\int F_1g$. Since $m\ge N/3$ and $c_h$ is bounded,
\begin{equation}\label{eq:candidate-ratio}
\begin{aligned}
 \mathbb E_F\mathcal T_h\log(c_h\lambda^\leftarrow)
 &\le \frac{m-1}{m}\int F_1g-\iint\alpha a\,f^{\otimes 2}
 +C(1-s)\left(h+\frac{\mathcal H(t)}N\right)\\
 &\quad+C\iint(\mathcal T f^{\otimes 2})\min\{S/N,\sqrt{S/N}\}.
\end{aligned}
\end{equation}
In $2\Theta_1$ the projected gains in~\eqref{eq:tangent-bound} and~\eqref{eq:candidate-ratio} together with the reference gain leave at most $-m^{-1}\int F_1g\le0$. For the losses,~\eqref{eq:centering} gives
\[
 \langle a\rangle-\tfrac12\left(\mathbb E_F\alpha a+\iint\alpha a\,f^{\otimes 2}\right)
 =\langle(1-\alpha)a\rangle-\tfrac12\mathbb E_F(\alpha a)^\circ .
\]
Use $(1-\alpha)a\le ha^2$ and~\eqref{eq:centered-bound} for $\alpha a/(1-s)$ to conclude that
\begin{equation}\label{eq:marked-contribution}
 \Theta_1(t)\le C_T(1-s)\left(h+\frac{\mathcal H(t)+1}N\right)
 +C\iint(\mathcal T f^{\otimes 2})\min\{S/N,\sqrt{S/N}\}.
\end{equation}

\smallskip
\noindent\textbf{The density of the actual partner.}
Let $\md\mu=(\mathcal T f^{\otimes 2})\,\md v\,\md w\,\md t$ on $[0,T]$. For some $0<c\le1$ and every $L\ge1$,
\begin{equation}\label{eq:integrated-count}
 \int e^{cE}\,\md\mu\le C_T(1-s),\qquad
 \int_{E\le L} S\,\md\mu\le C_T L^4.
\end{equation}
For the first, reversibility and conservation of $E$ replace $\mathcal T f^{\otimes 2}$ by $a f^{\otimes 2}$ under the integral. Use $a\le C(1-s)$ and Gaussian decay.
The second estimate rests on a bound for the conditional density,
\[
 S(v,w)f(w)=\frac{(\mathcal T f^{\otimes 2})(v,w)}{\int(\mathcal T f^{\otimes 2})(v,z)\,\md z}
 \le CE^{3/2}.
\]
Indeed, the numerator vanishes for $r\le1$. Otherwise take $|z-w|\le c/\sqrt E$ with $(z-w)\cdot(w-v)\ge0$.
Then $|v-z|\ge r$. Rotate the incoming and outgoing directions together through the angle $O(1/(r\sqrt E))$ from $v-w$ to $v-z$.
The scattering angle stays fixed and the outgoing velocities change by $O(1/\sqrt E)$.
Thus the outgoing densities stay comparable by~\eqref{eq:reference-bounds}.
In~\eqref{eq:marked-kernel}, $\chi(r)$ can only increase and the other factors stay comparable by the estimate on $k$ following~\eqref{eq:marked-comparison}.
Hence $(\mathcal T f^{\otimes 2})(v,z)\ge c(\mathcal T f^{\otimes 2})(v,w)$ on a half-ball of volume comparable to $E^{-3/2}$.

By symmetry $\int(\mathcal T f^{\otimes 2})(v,w)\,\md v=f(w)g(w)$. Thus~\eqref{eq:integrated-gain} gives
\[
 \int_{E\le L} S\,\md\mu
 \le CL^{3/2}\int_{|w|\le\sqrt L}\int_0^T g(w)\,\md t\,\md w
 \le C_T L^{3/2}L^{5/2}.
\]
Integrating this bound against $(c/2)e^{-cL/2}\,\md L$ gives $\int e^{-cE/2}S\,\md\mu\le C_T$.
Use the linear bound up to $L$ and Cauchy--Schwarz above $L$ to obtain
\[
\begin{aligned}
 \int\min\{S/N,\sqrt{S/N}\}\,\md\mu
 &\le \frac{C_T L^4}N+
 \left(\frac1N\int e^{-cE/2} S\,\md\mu
                 \int_{E>L}e^{cE/2}\,\md\mu\right)^{1/2}\\
 &\le \frac{C_T}N\left(L^4+\sqrt{N(1-s)}\,e^{-cL/4}\right).
\end{aligned}
\]
Taking $L=(2/c)\log(e+N(1-s))$ bounds the second term in parentheses by one.
Integrating~\eqref{eq:marked-contribution} up to $t\le T$ proves Lemma~\ref{lem:marked}. \hfill$\square$

\subsection[Updates without a mark. Proof of Lemma~\ref*{lem:unmarked}]{Updates without a mark. Proof of Lemma~\ref{lem:unmarked}}\label{sec:unmarked}

With $D_0=\chi(2r)\mathcal L_0 f^{\otimes 2}/f^{\otimes 2}$, the required bound on $\Theta_0(t)$ in~\eqref{eq:boltzmann-terms} reads
\begin{equation}\label{eq:unmarked-bound}
 \frac12\int\chi(2r)\alpha^2\bar{\mathcal L}_0^{h\alpha}F\log U\,\md\bm v
 \le\langle D_0\rangle+C_T\left(h+\frac{\mathcal H(t)+1}{N}\right).
\end{equation}
Apply~\eqref{eq:resolvent-identity} with generator $\mathcal L_0$, mean $h\alpha$ and $q=\mathcal P^0_{h\alpha}F$. Each deflection moves either particle by at most two, yet the drift $D_0$ can grow exponentially in $\sqrt E$. The tangent in~\eqref{eq:tangent} will depend on the centered average of the large gains.

\smallskip
\noindent\textbf{Separating the large gains.}
Let $\nu_0$ be the folded jump kernel of $\mathcal L_0$ on $0\le\theta\le\pi/2$ and put
\[
 u=\log\frac{f(v')f(w')}{f(v)f(w)} .
\]
Since $r\sin\theta\le2$ on its support,~\eqref{eq:angular-cancellation}, \eqref{eq:angular-moment} at $k=r$ and~\eqref{eq:log-bound} give for $r>1/2$
\begin{equation}\label{eq:gradient-bound}
 |u|\le C\sqrt E\min(1,r\sin\theta),\qquad
 |\mathcal L_0\log f^{\otimes 2}|+\int u^2\,\md\nu_0\le CE .
\end{equation}
Assign each gain with $u>1$ to the faster particle, splitting ties equally. With $\psi(v,w)=\mathbf1_{\{|v|>|w|\}}+\frac12\mathbf1_{\{|v|=|w|\}}$, put
\[
 \Phi(v,w)=\chi(2r)\psi(v,w)\int_{u>1}(e^u-1)\,\md\nu_0,\qquad
 B=D_0-\Phi(v,w)-\Phi(w,v).
\]
Since $|(e^u-1)\mathbf1_{\{u\le1\}}-u|\le Cu^2$ and $\psi>0$ requires $E\le2\langle v\rangle^2$,
\[
 |B|\le C\chi(2r)E,\qquad 0\le\Phi(v,w)\le C\chi(2r)\psi(v,w)e^{C\sqrt E}\le Ce^{C\langle v\rangle}.
\]
Consequently $|\Phi^\circ(v,w)|\le Ce^{C\langle v\rangle}$ by~\eqref{eq:centering} and the Gaussian upper bound.

\smallskip
\noindent\textbf{Choosing the tangent.}
\hypertarget{unmarked-test}{The active partner changes velocity on reversal.} Replace its summand by the preceding upper bound, with $C$ fixed throughout the test. For $Y=(v_2,\ldots,v_{m+1})$ put
\[
 Z_0(v)=\frac1m\sum_i\Phi^\circ(v,Y_i),\qquad
 Z_j(v)=\frac1m\left(Ce^{C\langle v\rangle}+\sum_{i\ne j}\Phi^\circ(v,Y_i)\right).
\]
Only $Z_0$ needs to be centered. For fixed spectators $Z_j$ is a function of $v$ alone and
\[
 0\le Z_j(v)-Z_0(v)\le 2Ce^{C\langle v\rangle}/m .
\]
Set $\zeta_j(v,w)=\psi(v,w)\mathbf1_{\{Z_j(v)>1\}}$. For the pair $(v,Y_j)$ take in~\eqref{eq:tangent}
\[
 \log\lambda=u\mathbf1_{\{u>1\}}\xi,\qquad
 \xi=\zeta_j(v,w)+\zeta_j(w,v)\in[0,1].
\]
For $u>1$, convexity gives $e^u/\lambda-1=e^{(1-\xi)u}-1\le(1-\xi)(e^u-1)$.
The cost on the reverse jump is $\log\lambda^\leftarrow=|u|\mathbf1_{\{u<-1\}}[\zeta_j(v',w')+\zeta_j(w',v')]$.
The change $(\omega,\sigma)\mapsto(-\omega,-\sigma)$ interchanges the two orders and fixes $q$, $f^{\otimes2}$ and the other $m-1$ candidates. Thus, with $w=Y_j$,
\[
\begin{aligned}
 \chi(2r)\int(\mathcal L_0q)\log(q/f^{\otimes 2})\,\md\omega
 &\le\int q[B+2\widetilde\Phi_j(v)]\,\md\omega,\\
 \widetilde\Phi_j(v)&=\Phi(v,Y_j)\mathbf1_{\{Z_j(v)\le1\}}+A_j(v),\\
 A_j(v)&=\chi(2r)\int_{u<-1}|u|\zeta_j(v',w')\,\md\nu_0 .
\end{aligned}
\]
As in \S\ref{sec:drift}, truncate only the generator, keeping $q$ fixed. On each sphere the corrections vanish near $\theta=0$ by~\eqref{eq:gradient-bound}, so the same limit applies.

\smallskip
\noindent\textbf{The cost of changing the tangent.}
The \hyperlink{preserve-projections}{centered average after replacement} is
\[
 Z=Z_0-\frac1m\sum_{j:Z_j(v)>1}\Phi(v,Y_j)+\frac1m\sum_j A_j .
\]
By~\eqref{eq:gradient-bound} and $|u|\le u^2$ on $u<-1$, $0\le A_j\le C\chi(2r)E$ with $E\le2\langle v'\rangle^2\le C\langle v\rangle^2$ wherever the integrand is positive. If $Z_0>1$ then every $Z_j>1$, so all the gains cancel. The two projections subtracted in~\eqref{eq:centering} are nonnegative. Thus
\[
 Z\le\max\left(1,\iint\Phi f^{\otimes 2}\right)+\frac1m\sum_j A_j\le C\langle v\rangle^2,\qquad
 (Z-Z_0)_+\le\frac1m\sum_j A_j .
\]
On $\{\zeta_j(v',w')>0\}$ one has $Z_j(v')>1$ and $E\le2\langle v'\rangle^2$. Thus~\eqref{eq:gradient-bound} gives
\[
 |u|\mathbf1_{\{u<-1\}}\zeta_j(v',w')
 \le C\langle v'\rangle^2\min(1,r^2\sin^2\theta) Z_j(v')^2 .
\]
Now fix all of $Y$, including $w=Y_j$, and integrate in $v$. Use $|v'-v|\le2$ to bound $e^{-\delta\langle v\rangle^2}$ by $Ce^{-\delta\langle v'\rangle^2/2}$ before enlarging $\nu_0$ to the full folded kernel, retaining $r>1/2$.
At fixed $\theta$, averaging over $\omega$ and the azimuth makes $v'-w=r(\omega+\sigma)/2$ uniform in direction.
Its length $\rho=r\cos(\theta/2)$ gives the volume factor $\cos^{-3}(\theta/2)\le2^{3/2}$ as in~\eqref{eq:b-half}.
Now $\rho\le r\le\sqrt2\,\rho$ and $\rho\ge1/(2\sqrt2)$. At fixed $\rho$,~\eqref{eq:angular-moment} gives
\[
 \int r^\gamma\min(1,r^2\sin^2\theta)\,\md\hat\lambda_s
 \le 2\rho^\gamma\int\min(1,\rho^2\sin^2\theta)\,\md\hat\lambda_s
 \le C\rho^{\gamma+2s}\le C .
\]
Thus
\[
 \int A_j(v)e^{-\delta\langle v\rangle^2}\,\md v
 \le C\int\langle v'\rangle^2 e^{-\delta\langle v'\rangle^2/2} Z_j(v')^2\,\md v'
 \le C\|Z_j\|_{\delta/4}^2.
\]
Since $\|Z_j-Z_0\|_{\delta/4}\le C/m$,~\eqref{eq:weighted-square} for $g(w)=\Phi^\circ(\cdot,w)$ bounds the expectation by $C_T(\mathcal H(t)+1)/N$. This verifies~\eqref{eq:selection}.

\smallskip
\noindent\textbf{Returning to the incoming density.}
For $\chi(2r)>0$ the bounds above give $-CE\le(B+2\widetilde\Phi_j)/\chi(2r)\le Ce^{C\sqrt E}$.
Apply~\eqref{eq:entropy-transfer} once to this sum and use $1-\alpha^2\le Ch$ to obtain
\[
 \chi(2r)\alpha^2\int\bar{\mathcal L}_0^{h\alpha}F\log U\,\md\omega
 \le\int F[B(v,Y_j)+2\widetilde\Phi_j(v)+\varepsilon_h]\,\md\omega,\qquad
 \varepsilon_h=C\min(E,h e^{C\sqrt E}).
\]
Indeed, $\int\bar{\mathcal L}_0^{h\alpha}F\log F\le0$ and~\eqref{eq:log-bound} bound the left side by $CE\int F$ for $r>1/2$, so the lower bound on the sum allows the error to be capped at $CE$.
For small fixed $\lambda>0$, $\log\iint f^{\otimes 2} e^{\lambda\varepsilon_h}\le\lambda\iint f^{\otimes 2}\varepsilon_h e^{\lambda\varepsilon_h}\le Ch$ using the bound by $CE$ in the exponential and $Ch e^{C\sqrt E}$ outside.
Thus~\eqref{eq:conditional-entropy} with two labels and no conditioning gives $\mathbb E_F\varepsilon_h\le C_T(\mathcal H(t)/N+h)$.

Integrate over spheres and average over $j$ by exchangeability. By~\eqref{eq:centered-bound} for the symmetric $B$ and~\eqref{eq:selection} for $\Phi$,
\[
 \frac12\mathbb E_F B(v_1,v_2)+\frac1m\sum_j\mathbb E_F\widetilde\Phi_j(v_1)
 \le\langle D_0\rangle-\frac12\iint D_0 f^{\otimes 2}+\frac{C_T}N(\mathcal H(t)+1).
\]
Here both projections recombine since $D_0=B+\Phi(v,w)+\Phi(w,v)$, and $\iint D_0 f^{\otimes 2}=0$ by conservation on each sphere. This proves~\eqref{eq:unmarked-bound} and hence Lemma~\ref{lem:unmarked} by~\eqref{eq:boltzmann-terms}. \hfill$\square$

\section{Comparison with the Landau solution}\label{sec:landau}

The proof of~\eqref{eq:renyi-limit} uses the same comparison of collision operators twice. With a bounded smooth test it transfers the Boltzmann estimates to the Landau equation for $-3\le\beta\le-2$ (\S\ref{sec:uniform-landau}). With a power of the density ratio it controls the R\'enyi divergence for all $-3\le\beta\le-1$ (\S\ref{sec:diffusion}).

\subsection{The error in the grazing approximation}\label{sec:arcs}

Only the Boltzmann bounds from Section~\ref{sec:app-b} enter the next estimate. The weight $p$ on the gradient of the test function will allow the use of Landau dissipation.

\begin{lemma}\label{lem:grazing-test}
Under the hypotheses of Lemma~\ref{lem:renyi}, let $p=f_t^{\gamma,s}$, $0<t\le T$. There is a uniform $a_*>0$ such that for $-3\le\beta\le-1$ and $\varphi\in C^1(\mathbb R^3)$ with $|\varphi(v)|\le M e^{a_*|v|^2}$ and finite right-hand side,
\begin{equation}\label{eq:diffusion-error}
\begin{aligned}
 \left|\int \varphi\big[\mathcal Q_{\rm B}(p,p)-\mathcal Q_{\rm L}^{\beta}(p,p)\big]\,\md v\right|
 &\le C_T M(1-s+|\gamma-\beta|)\\
 &\quad+C_T(1-s)\int p\langle v\rangle^4|\nabla\varphi|\,\md v .
\end{aligned}
\end{equation}
\end{lemma}

\begin{proof}
Use the collision spheres and $E$ of Section~\ref{sec:collision}. Fold the kernel on the even density $p^{\otimes2}$ before testing against $\varphi(v)$, which need not be even in $\omega$. The two binary operators are
\[
 r^\gamma\int_0^{\pi/2}(\mathcal C_\theta-\mathrm{Id})\,\md\hat\lambda_s,\qquad
 r^\beta\Delta_{\mathbb S^2}
\]
by \S\S\ref{sec:resolvent}--\ref{sec:drift}. Write $\Delta=\Delta_{\mathbb S^2}$. For a $C^2$ function $P$ on the sphere, the \hypertarget{polar-identity}{polar formula} for $\Delta$ gives
$\partial_a(\sin a\,\partial_a\mathcal C_a P)=\sin a\,\mathcal C_a\Delta P$.
Integrating twice from zero gives
\[
 (\mathcal C_\theta-\mathrm{Id})P
 =-2\log\cos(\theta/2)\,\Delta P+
 \int_0^\theta\frac{\md a}{\sin a}\int_0^a
   \sin b\,(\mathcal C_b-\mathrm{Id})\Delta P\,\md b .
\]
Take $P=p^{\otimes2}$ and $\Phi(\omega)=\varphi(v)$. The great-circle calculation proving~\eqref{eq:angular-cancellation} gives
\[
 |\Delta P|\le CEr^2P,\qquad |\nabla_\omega P|\le Cr\sqrt E\,P,\qquad P\le Ce^{-cE}.
\]
Choose $a_*\le c/2$.

Put $m_s=\int_0^{\pi/2}[-2\log\cos(\theta/2)]\,\md\hat\lambda_s$. Since $-2\log\cos(\theta/2)=\tfrac14\sin^2\theta+O(\theta^4)$, normalization and $\int\theta^3\,\md\hat\lambda_s\le C(1-s)$ give $|m_s-1|\le C(1-s)$. By the mean value theorem,
\[
 r^2|m_s r^\gamma-r^\beta|
 \le C(1-s+|\gamma-\beta|)(r^{-1}+r)(1+|\log r|).
\]
Multiplication by $|\Phi\Delta P|/r^2\le CMEe^{-cE/2}$ and integration give the first term in~\eqref{eq:diffusion-error}.

In the remainder, self-adjointness moves $\mathcal C_b-\mathrm{Id}$ from $\Delta P$ to $\Phi$, saving a third derivative of $p$. The weight $P$ must now follow $\Phi$ along the arc. With subscripts denoting distance along a unit-speed great circle, differentiate $P_a(\Phi_a-\Phi_b)$ to get
\[
 P_0(\Phi_b-\Phi_0)=\int_0^b\big[P_a\dot\Phi_a+(\Phi_a-\Phi_b)\dot P_a\big]\,\md a .
\]
In the first term $|\dot\Phi_a|\le(r/2)|\nabla\varphi(v_a)|$. In the second, $E$ is constant along the arc, so $|\Phi_a-\Phi_b|\le2Me^{a_*E}$. Averaging over the initial direction and azimuth preserves surface measure at each $a$ by rotational invariance. Thus
\[
 \int |\Delta P|\,|(\mathcal C_b-\mathrm{Id})\Phi|\,\md\omega
 \le CbEr^3\left(\int P|\nabla\varphi(v)|\,\md\omega+M\sqrt E\,e^{-cE/2}\right).
\]
Since $\int_0^\theta(\sin a)^{-1}\int_0^a b\sin b\,\md b\,\md a\le C\theta^3$, integration in $\theta$ gives a factor $C(1-s)$. Now $Er^{\gamma+3}\le CE^2$ and $\int E^2p(w)\,\md w\le C_T\langle v\rangle^4$ give~\eqref{eq:diffusion-error} and justify removal of the angular cutoff.
\end{proof}

\subsection[Proof of Lemma~\ref*{lem:renyi}]{Proof of Lemma~\ref{lem:renyi}}\label{sec:diffusion}

Fix $-3\le\beta\le-1$ and put $p=f_t^{\gamma,s}$, $u=f_t^{\mathrm L,\beta}$ and $x=p/u$. The Gaussian bounds of Proposition~\ref{prop:reference}, proved independently in Section~\ref{sec:app-b} and \S\S\ref{sec:uniform-landau}--\ref{sec:change-exponent}, give $|\log x|\le C_T\langle v\rangle^2$. Fix $\lambda>0$ small enough that
\[
 x^\lambda\le C_T e^{a_*|v|^2},\qquad p x^\lambda\le C_T e^{-c_T|v|^2}
\]
uniformly in the parameters, with $a_*$ from Lemma~\ref{lem:grazing-test}.

\smallskip
\noindent\textbf{The difference of the two fluxes.}
Write $\mathcal Q_{\rm L}^{\beta}(g,g)=\nabla\cdot(gJ[g])$, where $\kappa=\beta+2$ and
\[
 a_\kappa(z)=\tfrac14|z|^\kappa(\mathrm{Id}-\hat z\otimes\hat z),\quad
 A[g]=a_\kappa*g,\quad B[g]=(\nabla\cdot a_\kappa)*g,\quad
 J[g]=A[g]\nabla\log g-B[g].
\]
Here $\hat z=z/|z|$ and $\nabla\cdot a_\kappa=-\tfrac12|z|^{\kappa-2}z$ is locally integrable even at $\kappa=-1$. In the integration by parts in $w$, $a_\kappa(z)z=0$ eliminates the inner boundary and Gaussian decay eliminates the cutoff term at infinity.
Proposition~\ref{prop:reference} bounds $\nabla\log p$ throughout the range. To put this gradient in the error term, set $d=p-u$, $\xi=\nabla\log x$ and write
\[
 J[p]-J[u]=A[u]\xi+K,\qquad K=A[d]\nabla\log p-B[d].
\]
For every unit vector $e$, the lower bound on $u$ in the unit ball gives
\[
 e^\top A[u]e\ge c\langle v\rangle^{-3}
  \int_{|w|\le1}|e\times(v-w)|^2\,\md w\ge c'\langle v\rangle^{-3}.
\]
The error is controlled by the moment $Y(t)=\int p x^\lambda\,\md v-1$. Indeed,
\[
\begin{aligned}
 \int p x^\lambda\langle v\rangle^3|K|^2\,\md v
 &\le C_T\big(\|d\|_2^2+\|\langle v\rangle d\|_1^2\big)\\
 &\le C_T\int(\sqrt p-\sqrt u)^2\,\md v
 \le C_T D_{\mathrm{KL}}(p\,\|\,u)\le C_T\lambda^{-1}\log(1+Y).
\end{aligned}
\]
On $|z|\le1$ both convolution kernels are bounded by $C|z|^{-2}$, so Young's inequality applies in $L^2$. Elsewhere they grow at most linearly. The Gaussian weight absorbs the resulting factor $\langle v\rangle$ and the growth of $\nabla\log p$. The second line follows by factoring $d=(\sqrt p-\sqrt u)(\sqrt p+\sqrt u)$ and using $-\log z\ge1-z$ at $z=\sqrt{u/p}$.

\smallskip
\noindent\textbf{Absorbing the grazing error.}
Localize with $\eta=\eta_R(v)$, a smooth cutoff equal to one on $|v|\le R$, zero for $|v|\ge2R$, with $0\le\eta\le1$, $|\nabla\eta|\le C/R$ and $R\ge1$. For $t>0$ differentiate on this compact set, add and subtract $\mathcal Q_{\rm L}^\beta(p,p)$, and integrate both Landau fluxes by parts. Since $u x^{1+\lambda}=p x^\lambda$,
\begin{equation}\label{eq:renyi-derivative}
\begin{aligned}
 \frac{\md}{\md t}\int\eta^2 p x^\lambda\,\md v
 &=(1+\lambda)\int\eta^2 x^\lambda
       \big[\mathcal Q_{\rm B}(p,p)-\mathcal Q_{\rm L}^{\beta}(p,p)\big]\,\md v\\
 &\quad-\lambda(1+\lambda)\int\eta^2 p x^\lambda\,\xi\cdot(A[u]\xi+K)\,\md v\\
 &\quad-2\int\eta p x^\lambda\,\nabla\eta\cdot\big[J[p]+\lambda(A[u]\xi+K)\big]\,\md v .
\end{aligned}
\end{equation}
The middle line is at most $-c_T\mathcal D_R+C_TY$ by ellipticity and Young's inequality, where
\[
 \mathcal D_R=\int\eta^2 p x^\lambda\langle v\rangle^{-3}|\xi|^2\,\md v .
\]
For the first line use~\eqref{eq:diffusion-error} with $\varphi=\eta^2 x^\lambda$. Cauchy--Schwarz gives
\[
 \int p\langle v\rangle^4|\nabla\varphi|\,\md v
 \le C_T+\lambda\mathcal D_R^{1/2}
 \left(\int p x^\lambda\langle v\rangle^{11}\,\md v\right)^{1/2}
 \le C_T(1+\mathcal D_R^{1/2}).
\]
The last line of~\eqref{eq:renyi-derivative} costs at most $C_T e^{-c_T R^2}(1+\mathcal D_R^{1/2})$ by the same inequality, since $|J[p]|+|K|\le C_T\langle v\rangle^2$ and $|A[u]|\le C_T\langle v\rangle$.
Absorbing the two square roots gives
\[
 \frac{\md}{\md t}\int\eta^2 p x^\lambda\,\md v+c_T\mathcal D_R
 \le C_T\big(Y(t)+1-s+|\gamma-\beta|+e^{-c_T R^2}\big).
\]
The right side contains the full moment $Y$. Integrate from $\tau>0$ to $t$, then let $\tau\downarrow0$ and $R\to\infty$. Both densities converge locally uniformly to $f_0$ at zero. Gaussian domination and Fatou's lemma give
\[
 Y(t)+c_T\int_0^t\!\int p x^\lambda\langle v\rangle^{-3}|\nabla\log x|^2\,\md v\,\md\tau
 \le C_T\left(1-s+|\gamma-\beta|+\int_0^t Y(\tau)\,\md\tau\right).
\]
Gr\"onwall's inequality and $D_{1+\lambda}(p\,\|\,u)=\lambda^{-1}\log(1+Y)$ prove~\eqref{eq:renyi-limit}. \hfill$\square$

\subsection{Uniform Landau estimates up to the Coulomb potential}\label{sec:uniform-landau}

Bounded smooth tests in Lemma~\ref{lem:grazing-test} identify the Landau limit using only the Boltzmann estimates. This supplies the Gaussian bounds needed in \S\ref{sec:diffusion} for $\beta\le-2$ and gives uniform estimates on both logarithmic derivatives.

\begin{lemma}\label{lem:landau-regularity}
For the one-particle datum of Theorem~\ref{thm:main}, the conservative classical solutions $f_t^{\mathrm L,\beta}$ of~\eqref{eq:landau} satisfy both the Gaussian and the logarithmic derivative bounds in~\eqref{eq:reference-bounds} uniformly for $-3\le\beta\le-2$ and $0\le t\le T$.
\end{lemma}

For each fixed exponent in $[-3,-1]$, Guillen--Silvestre~\cite[Theorems~1.2 and~2.1]{GS} give a global classical solution, bounded on $[0,T]$ and continuous up to $t=0$, since $f_0$ is continuous with a Gaussian upper bound.
Time $t$ in~\eqref{eq:landau} corresponds to $t/4$ in~\cite{GS} and $t/2$ in~\cite{FG,FournierCoulomb}.

\begin{proof}
For fixed $\beta$ take Boltzmann solutions $p_n$ with datum $f_0$ and the parameters of~\eqref{eq:diffusion-sequence}. Lemma~\ref{lem:a-physical} and \S\ref{sec:b-limit} give~\eqref{eq:reference-bounds} and the \hyperlink{absolute-increment}{time derivative bound} uniformly in $n,\beta$. A subsequence converges locally uniformly on $[0,T]\times\mathbb R^3$ to a density $f$ with the same Gaussian bounds and conserved moments.

For $\varphi\in C_b^2(\mathbb R^3)$, Lemma~\ref{lem:grazing-test} replaces the Boltzmann operator on $p_n$ by $\mathcal Q_{\rm L}^\beta(p_n,p_n)$ in the weak equation at cost $O_{\varphi,T}(1-s_n)$, since $|\gamma_n-\beta|=2(1-s_n)$.
Transfer the spherical Laplacian to the test function,
\[
 r^\beta\Delta_{\mathbb S^2}\varphi(v)
 =\tfrac14r^{\beta+2}(\mathrm{Id}-\omega\otimes\omega):D^2\varphi(v)
   -r^\beta(v-w)\cdot\nabla\varphi(v).
\]
The bound $C_\varphi(r^{-2}+1)$ is integrable against the common Gaussian majorant. Thus
\[
 \int\varphi(f_t-f_0)\,\md v=\int_0^t\iint f_\tau^{\otimes2}\,r^\beta\Delta_{\mathbb S^2}\varphi(v)\,\md v\,\md w\,\md\tau .
\]
Both $f$ and the classical solution are bounded probability densities with bounded second moments on $[0,T]$.
For $\beta>-3$ either density $q$ satisfies
$\sup_v\int |v-w|^\beta q_t(w)\,\md w\le1+4\pi\|q_t\|_\infty/(3+\beta)$.
Thus weak uniqueness identifies $f=f^{\mathrm L,\beta}$ by Fournier--Gu\'erin~\cite[Theorem~1.3]{FG} for $\beta>-3$ and Fournier~\cite[Theorem~2(i)]{FournierCoulomb} at $\beta=-3$.
Only uniqueness at fixed $\beta$ is needed. The lower bound gives $\log p_n\to\log f$ locally uniformly. Both derivative bounds pass in distributions, hence pointwise by classical regularity at $t>0$ and the hypotheses at zero.
\end{proof}

\subsection{Gaussian bounds for Landau exponents above \texorpdfstring{$-2$}{-2}}\label{sec:change-exponent}

Above $-2$ the strip in Theorem~\ref{thm:main} precludes a grazing limit at fixed exponent. Gaussian barriers give the bounds needed in \S\ref{sec:diffusion}.

\begin{lemma}\label{lem:landau-change}
For the one-particle datum of Theorem~\ref{thm:main}, $u=f_t^{\mathrm L,\beta}$ satisfies the two Gaussian bounds in~\eqref{eq:reference-bounds} uniformly for $-2<\beta\le-1$ and $0\le t\le T$.
\end{lemma}

\begin{proof}
Put $\kappa=\beta+2$ and use $A=A[u]$ from \S\ref{sec:diffusion}. Since $\nabla\cdot a_\kappa=-\tfrac12|z|^{\kappa-2}z$ has vanishing flux at zero, the nondivergence form reads
\[
 \mathcal P u=0,\qquad \mathcal P=\partial_t-A:D^2-(c_\kappa*u),\qquad
 c_\kappa(z)=-\nabla^2:a_\kappa(z)=\tfrac{1+\kappa}{2}|z|^{\kappa-2}.
\]
Uniformly in $\kappa$,
\[
 \operatorname{tr}A\le C\langle v\rangle,\qquad
 v^\top A v\le C\langle v\rangle^2,\qquad 0\le c_\kappa*u\le C .
\]
The first two bounds follow from mass and energy conservation, using $r^\kappa\le1$ for $r<1$ and $r^{\kappa-2}|v\times w|^2\le |v|^2|w|^2$ otherwise.
For the last, use $r^{\kappa-2}\le1+r^{-2}$ and Hardy's inequality together with Guillen--Silvestre~\cite[Theorem~1.2]{GS},
\[
 \int r^{-2}u(w)\,\md w\le I(u)\le I(f_0)=\int f_0|\nabla\log f_0|^2\,\md v<\infty .
\]
In fact, the case of matching Gaussian exponents in~\cite[Appendix~B]{GS} suffices. Take initial data $(1-\varepsilon)f_0+\varepsilon G$ with a Gaussian probability density $G$ decaying more slowly than the upper bound on $f_0$. For the resulting solution $u^\varepsilon$, monotonicity and convexity give $I(u_t^\varepsilon)\le(1-\varepsilon)I(f_0)+\varepsilon I(G)$. Hardy's inequality thus bounds $\sup_v\int r^\beta u_t^\varepsilon(w)\,\md w$ uniformly. For $u$ use boundedness at fixed $\beta$. Since the data converge in $W_2$, so do the solutions by Fournier--Gu\'erin~\cite[Theorem~1.3]{FG}. Lower semicontinuity gives the bound at $\varepsilon=0$.

\smallskip
\noindent\textbf{Gaussian comparison.}
For $b=b(t)>0$,
\[
 \frac{\mathcal P(e^{-b\langle v\rangle^2})}{e^{-b\langle v\rangle^2}}
 =-b'\langle v\rangle^2+2b\,\operatorname{tr} A-4b^2v^\top Av-c_\kappa*u .
\]
For $b=ae^{-Kt}$, $0<a\le1$, or $b=Be^{Kt}$, take $K$ large so $Kb\langle v\rangle^2$ dominates $4b^2 v^\top Av$ or $2b\operatorname{tr} A$, respectively. Choosing the constants to bound $f_0$ at time zero gives a subsolution and a supersolution,
\[
 c e^{-Be^{Kt}\langle v\rangle^2}\le u(v)\le C\exp(Ct-a e^{-Kt}\langle v\rangle^2).
\]
Indeed $\mathcal P(e^{Lt}\langle v\rangle^2)>0$ for large $L$ by the coefficient bounds.
Subtract $\varepsilon e^{Lt}\langle v\rangle^2$ from either comparison difference. Boundedness of $u$ at fixed $\kappa$ confines any positive maximum to a bounded region.
Apply the maximum principle after multiplication by $e^{-Lt}$ and let $\varepsilon\downarrow0$.
\end{proof}

\section{A logarithmic lower bound on correlations}\label{sec:lower}

This section proves Proposition~\ref{prop:lower} for particles starting from $f_0^{\otimes N}$. Fix $0<\rho<1/2$ and assume
\[
 \delta=1-s\ge N^{-1/2+\rho},\qquad 0\le h\le1,\qquad
 h(\log N)^{\gamma/2}\log^2(e/\delta)\le1 .
\]
At fixed $s<1$ the last condition holds for every $h\in[0,1]$ once $N$ is large.

For an exchangeable law $F$ with first marginal $F_1$, the chain rule gives
\begin{equation}\label{eq:lower-chain}
 D_{\mathrm{KL}}\Big(F\,\Big\|\,\bigotimes_{i=1}^N\nu_i\Big)
 =D_{\mathrm{KL}}(F\,\|\,F_1^{\otimes N})+\sum_{i=1}^N D_{\mathrm{KL}}(F_1\,\|\,\nu_i).
\end{equation}
Let $F_t=F_t^{N,h,\gamma,s}$ have first marginal $P_t$ and, at the observation time $t$, $k$-particle marginal $F_k$. Counting particles in one ball gives the same expectation under $F_k$ and $P_t^{\otimes k}$. A single collision, however, can populate \emph{two} prescribed balls at once. Under the product law this requires two independent arrivals.

At speed $K\asymp\sqrt{\log N}$, varying one rescaled speed and two angles at resolution $K^{-2}$ gives $M\asymp K^6$ disjoint pairs of balls of radius $O(K^{-1})$. On the time scale~\eqref{eq:lower-time}, the expected number of occupied pairs in a suitable selection is at least $c\lambda M$ under $F_t$ and at most $C\lambda^2 M$ under $P_t^{\otimes N}$. Section~\ref{sec:lower-matching} counts the matches still visible among $k$ labels. The exponential moment in~\eqref{eq:lower-cost} gives the entropy bound. Truncating the count detects the same dependence in $L^1$.

\subsection{The gain and loss of pairs}\label{sec:lower-transition}

A uniform part of the scattering law supplies the gain in \S\ref{sec:lower-matching}.

\begin{lemma}[A uniform component of the collision law]\label{lem:lower-transition}
Let $0<h\le1$ and start the CBK system from $f_0^{\otimes N}$ with finite energy and Fisher information per particle.
If $\Phi$ is symmetric in labels $1,2$ with Hessian in $(v_1,v_2)$ bounded by $A$, then for $r=|v_1-v_2|>0$,
\begin{equation}\label{eq:lower-generator}
 |\mathcal L_{12}\Phi|+|\bar{\mathcal L}_{12}^{h}\Phi|\le C A r^{\gamma+2},
 \qquad \mathbb E_{F_t}r^{2(\gamma+2)}\le C .
\end{equation}
Let $\mathcal A$ denote spherical averaging. For some Markov generator $\mathcal L_0$ and $\beta=c\delta$ with uniform $c>0$, on even functions of the relative direction,
\begin{equation}\label{eq:lower-uniform}
\begin{aligned}
 \mathcal L&=\mathcal L_0+\beta r^\gamma(\mathcal A-\mathrm{Id}),\\
 \mathcal P_h
 &=\alpha(\mathrm{Id}-\alpha h\mathcal L_0)^{-1}+(1-\alpha)\mathcal A,
 \qquad \alpha=(1+h\beta r^\gamma)^{-1}.
\end{aligned}
\end{equation}
In particular, $(1-\alpha)/h\ge\beta r^\gamma/(1+\beta)$ for $r\ge1$.
\end{lemma}

For any event $E$ defined by the incoming velocities,~\eqref{eq:lower-generator} and Cauchy--Schwarz bound the net change on $E$,
\begin{equation}\label{eq:loss-event}
 \big|\mathbb E_{F_t}\mathbf1_E\,\bar{\mathcal L}_{12}^{h}\Phi\big|
 \le CA\sqrt{\mathbb P_{F_t}(E)} .
\end{equation}

\begin{proof}
Apply the \hyperlink{pair-taylor}{symmetric estimate} of Lemma~\ref{lem:binary-kernel} and~\eqref{eq:angular-moment} at $k=1$ to both generators.
The moment bound follows from $r^{2(\gamma+2)}\le r^{-2}+r^2$,~\eqref{eq:particle-fisher}, $I(f_0^{\otimes N})=NI(f_0)$ and energy conservation.

By~\eqref{eq:kernel}, the folded kernel contains the subkernel
$\beta r^\gamma\mathbf1_{\{\omega\cdot\sigma\ge0\}}\,\md\sigma/(2\pi)$ with $\beta=c\delta$.
Remove it to obtain $\mathcal L_0$, which has a Markov resolvent by \S\ref{sec:resolvent}.
On even functions the removed gain is $\beta r^\gamma\mathcal A$.
The first ring identity behind~\eqref{eq:decomposition} at fixed $r$ now gives~\eqref{eq:lower-uniform} since $\mathcal P^0_{\alpha h}\mathcal A\mathcal P_h=\mathcal A$.
The rate bound follows from $(1-\alpha)/h=\beta r^\gamma/(1+h\beta r^\gamma)$ and $r^\gamma\le1$ for $r\ge1$.
\end{proof}

\subsection{Two incident beams}\label{sec:lower-beams}

A single analytic density supplies incoming pairs at arbitrarily large speeds while leaving a prescribed region of outgoing velocities nearly empty.

\begin{lemma}\label{lem:incident-beams}
Fix a unit vector $n$ and $0<\theta_-<\theta_+<\pi/2$.
Write
\[
 \Sigma=\{\sigma\in\mathbb S^2:\theta_-\le\arccos(n\cdot\sigma)\le\theta_+\},
 \qquad X^\pm(u,\sigma)=\tfrac{u-1}2n\pm\tfrac{u+1}2\sigma .
\]
There are disjoint balls $U_0,U_+,U_-$ about $0,n,-n$ and bounded open sets $\Omega\Subset\Omega'$ with $U=U_0\cup U_+\cup U_-$ disjoint from $\Omega'$.
Among inputs in $U$, only pairs from opposite beams $U_+,U_-$ can reach $\Omega'$.
For some $I=[1-\varepsilon_0,1+\varepsilon_0]$ with $0<\varepsilon_0<1/2$, $un\in U_+$ and both outputs $X^\pm$ from $un,-n$ lie in $\Omega$ whenever $(u,\sigma)\in I\times\Sigma$.

Put $D=16/\rho$. There are analytic one-particle data $f_0$ satisfying the assumptions of Theorem~\ref{thm:main} arbitrarily close to the standard Maxwellian in the Schwartz topology and constants $L\ge4$ and $a>0$ such that for $K=L^j$, $j\ge j_0$, $p=e^{-aK^2}$ and $\ell=1/K$,
\begin{equation}\label{eq:lower-tails}
\begin{gathered}
 f_0((KU^\circ)^c)\le Cp^{L^2},\qquad f_0(KU_\pm)\asymp p,\qquad
 f_0(K\Omega')+f_0(\{|v|>4LK\})\le Cp^{2DL^2},\\
 f_0(B(Kun,\ell))\,f_0(B(-Kn,\ell))\ge cp^2/K^2\qquad(u\in I).
\end{gathered}
\end{equation}
Here $U^\circ$ uses one quarter of the radii. The upper bound on $f_0(KU_\pm)$ persists for slightly enlarged balls. One may take $L$ arbitrarily large and then $a$ arbitrarily small.
At each such $K$ one can choose $M\asymp K^6$ points $(u_i,\sigma_i)\in I\times\Sigma$ so that all $2M$ balls
\[
 B_i^\pm=B(KX^\pm(u_i,\sigma_i),7\ell)
\]
are disjoint and contained in $K\Omega$.
\end{lemma}

Each pair $B_i^+,B_i^-$ can be populated by a single collision. Disjointness lets the test in \S\ref{sec:lower-matching} count the pairs separately.

\begin{proof}
For the inputs $un,-n$, either output $x$ determines the speed $u$ and the direction $\sigma$. Indeed,
\begin{equation}\label{eq:lower-inverse}
 x=X^\pm(u,\sigma)\quad\Longrightarrow\quad
 1+u=\frac{|x+n|^2}{(x+n)\cdot n},\qquad
 \pm\sigma=\frac{2(x+n)}{1+u}-n .
\end{equation}
Here $x+n=(1+u)(n\pm\sigma)/2$, so $(x+n)\cdot n\ge(1-\cos\theta_-)/2>0$.
The sign follows from $n\cdot\sigma>0$. Thus $X^+$ and $X^-$ are bi-Lipschitz on $I\times\Sigma$ with disjoint images.

\smallskip
\noindent\textbf{Separating the outgoing region.}
At $u=1$ the outputs in $\Sigma\cup(-\Sigma)$ satisfy $|x|^2>|x\cdot n|$.
Among inputs from $\{0,n,-n\}$ only opposite beams can produce them. Coincident inputs are unchanged, and a stationary partner gives the sphere of diameter $[0,\pm n]$, where $|x|^2=|x\cdot n|$.
By compactness and continuity, this separation persists for small balls about the three inputs and a neighborhood $\Omega'$ of $\Sigma\cup(-\Sigma)$ whose closure misses $\overline U$ and the axis $\mathbb R n$.
Take $\Sigma\cup(-\Sigma)\subset\Omega\Subset\Omega'$.
Choose $\varepsilon_0$ smaller than one eighth of the radius of $U_+$ and small enough that both images in~\eqref{eq:lower-inverse} lie in $\Omega$.

\smallskip
\noindent\textbf{Packing pairs of balls.}
Choose a maximal $A/K^2$-separated set $(u_i,\sigma_i)_{i=1}^M$ in $I\times\Sigma$ for a large fixed $A$.
Disjoint balls of half this radius and a covering by balls of the full radius give $M\asymp K^6$, since small balls in the parameter set have measure comparable to the cube of their radius.
By~\eqref{eq:lower-inverse}, taking $A$ large and then $K$ large makes the balls $B_i^\pm$ disjoint and contained in $K\Omega$.

\smallskip
\noindent\textbf{One density for all particle numbers.}
To concentrate at scale $\ell$ while keeping the logarithmic gradient of order at most $K$ near the center, take
\[
 m_K(x)=K^3e^{-|x|^2/2}(1+K^2|x|^2)^{-3}.
\]
Scaling by $K$ gives $\int m_K\asymp m_K(B(0,\ell))\asymp1$, and $m_K(x)\le Ce^{-|x|^2/2}$ for $|x|\ge1$.
Use the layers $K=L^j$ with $j\ge j_0$ and weights $p_K=e^{-aK^2}$, taking $L$ large and $a$ small.
For a centered Maxwellian probability density $M_*$ put
\begin{equation}\label{eq:lower-data}
 g(v)=\sum_K p_K
 \left[m_K(v+Kn)+\frac1{|I|}\int_I m_K(v-Kun)\,\md u\right],
 \qquad f_0=\frac{M_*+g}{1+\int g}.
\end{equation}
The two beams balance in momentum since the mean of $u$ on $I$ is one.
For every packet center $w$ one has $K/2\le|w|\le2K$. Differentiation gives, for integers $m,q\ge0$,
\[
 |\nabla^q m_K(x)|\le C_q(1+|x|+K)^q m_K(x),\qquad
 \sup_v\langle v\rangle^m|\nabla^q m_K(v-w)|\le C_{m,q}K^{m+q+3}.
\]
Thus $g\to0$ in the Schwartz topology as $j_0\to\infty$.
Choose $M_*$ with covariance $\Theta\,\mathrm{Id}$, where $3\Theta=3+\int(3-|v|^2)g(v)\,\md v\to3$. Then $f_0$ has mean zero and second moment three and converges to the standard Maxwellian in the Schwartz topology. Yet at every retained layer the ratio to that Maxwellian at $-Kn$ is at least $cK^3e^{(1/2-a)K^2}$.

\smallskip
\noindent\textbf{Regularity.}
The density is strictly positive. The Gaussian upper bound follows by summing the packet bounds using
\[
 aK^2+\tfrac12|v-w|^2\ge\tfrac a2K^2+c_a|v|^2 .
\]
For $K\le8\langle v\rangle$ the packet estimate gives $|\nabla^q m_K(v-w)|\le C_q\langle v\rangle^q m_K(v-w)$.
For $K>8\langle v\rangle$, $|v-w|\ge3K/8$ and $|v|<K/8$, so
$m_K(v-w)\le C K^3 e^{-cK^2}M_*(v)$ for large $j_0$.
Summing after differentiation gives $|\nabla^q f_0|\le C_q\langle v\rangle^q f_0$, which for $q=1,2$ yields the required logarithmic derivative bounds.

The series is real analytic. On a bounded complex neighborhood of a real compact set, $\operatorname{Re}\sum_i(v_i-w_i)^2\ge K^2/16$ for large $K$, giving normal convergence. Shrink the neighborhood to avoid the poles of the finitely many remaining layers uniformly in $u\in I$.

\smallskip
\noindent\textbf{Separation of the beams.}
At each layer the centers of the two beams lie at distance at least $cK$ from the boundaries of $KU_+$ and $KU_-$.
Thus $f_0(KU_\pm)\ge cp$ by the mass of $m_K$ in $B(0,\ell)$.
For the last line of~\eqref{eq:lower-tails}, restrict the integral in~\eqref{eq:lower-data} to speeds within $1/(2K^2)$ of $u$, an interval of length at least $1/(2K^2)$, and use $m_K(B(0,\ell/2))\ge c$.
Choose $L\ge4$ so large that every lower center lies within half the radius of the central ball in $KU^\circ$.
By the choice of $\varepsilon_0$, the current centers also lie at distance at least $cK$ from the complement of $KU^\circ$.
The Gaussian tails and the total mass of the higher layers thus give
\[
 f_0((KU^\circ)^c)\le C e^{-cK^2}+C\sum_{i\ge1}e^{-aL^{2i}K^2}
 \le C e^{-cK^2}+C e^{-a L^2K^2}.
\]
Omitting the current layer of mass $O(p)$ gives the same upper bound for slightly enlarged $KU_\pm$, hence $f_0(KU_\pm)\le Cp$ even with this enlargement.
The region $K\Omega'$ stays at distance at least $cK$ from the axis of the beams, and all centers through layer $LK$ have norm at most $2LK$. The sum of the two tail masses in~\eqref{eq:lower-tails} is thus at most $Ce^{-cK^2}+Cp^{L^4}$, with $c$ independent of $a$. Take $L^2>2D$, then $2aDL^2<c$ and $j_0$ large.
\end{proof}

\subsection{Mass in the outgoing region}\label{sec:lower-mass}

The following bounds control the particle marginals in Proposition~\ref{prop:lower} and the marked gain in~\eqref{eq:gain-sharpness}.

\begin{lemma}\label{lem:beam-mass}
Take the layer $K$ of Lemma~\ref{lem:incident-beams} with $p^{-D}\le N<p^{-DL^2}$, choosing $a$ sufficiently small. Put $z=\delta p^2K^\gamma$ and $T_*=N^{-1/2-\rho/2}$.
Let $P_\tau,Q_\tau$ be the first two marginals of the CBK law for $h>0$ in the range of Section~\ref{sec:lower}, or take $P_\tau=f_\tau$, $Q_\tau=f_\tau^{\otimes2}$ for the Boltzmann solution.
Uniformly in this range, $u\in I$ and $0\le\tau\le T_*$,
\begin{align}
 P_\tau(K\Omega)&\le C(N^{-2}+\tau z),\label{eq:lower-mass}\\
 Q_\tau\big(B(Kun,2\ell)\times B(-Kn,2\ell)\big)&\ge cp^2/K^2 .\label{eq:lower-incoming}
\end{align}
For Boltzmann the marked gain also satisfies $(\pi_1\mathcal T f_\tau^{\otimes2})(K\Omega)\le Cz$.
For fixed $0<\lambda\le1$ and all sufficiently large $N$,
\begin{equation}\label{eq:lower-time}
 Nt_N z=\lambda K^6\quad\Longrightarrow\quad
 t_N\le T_*,\qquad P_\tau(K\Omega)\le Ct_Nz\quad(0\le\tau\le t_N),
\end{equation}
with $C$ independent of $\lambda$.
\end{lemma}

The uniform component in~\eqref{eq:lower-uniform} scatters opposite beams at rate at least $c\delta K^\gamma$. For a prescribed pair of balls, restricting the incoming speed costs $K^{-2}$ and the outgoing direction $K^{-4}$, giving the scale $Nt_Nz/K^6=\lambda$ in~\eqref{eq:lower-gain}.

\begin{proof}
For a Borel set $B\subset\mathbb R^6$ and its open $d$-neighborhood $B_d$,
\begin{equation}\label{eq:lower-cutoffs}
 Q_\tau(B)\le Q_0(B_d)+C\tau/d^2,\qquad
 Q_\tau(B_d)\ge Q_0(B)-C\tau/d^2 .
\end{equation}
Convolving $\mathbf1_{B_{d/2}}$ with a smooth probability density supported in a ball of radius $d/4$ gives $\mathbf1_B\le\phi\le\mathbf1_{B_d}$ with Hessian bounded by $C/d^2$.
For CBK only $2N-3$ pairs act on $\phi(v_1,v_2)$. For the Boltzmann product, differentiating each factor in turn gives
\[
 \frac{\md}{\md\tau}\int\phi\,\md Q_\tau
 =\int f_\tau^{\otimes3}(\mathcal L_{13}+\mathcal L_{23})\phi(v_1,v_2)\,\md v_1\,\md v_2\,\md v_3 .
\]
By exchangeability, symmetrize in the colliding labels without increasing the Hessian bound. Now~\eqref{eq:lower-generator} bounds both derivatives by $C/d^2$ since $(2N-3)/(N-1)\le2$ and~\eqref{eq:reference-bounds} gives the same moment bound under $f_\tau^{\otimes2}$. Integrate using the $L^1$ trace at zero.

The intervals $[p_K^{-D},p_{LK}^{-D})$ partition the large particle numbers. Thus
\[
 \frac{\log N}{aDL^2}< K^2\le\frac{\log N}{aD},\qquad
 p\ge N^{-\rho/16},\qquad z\ge N^{-1/2+7\rho/8}K^\gamma .
\]
For~\eqref{eq:lower-incoming}, enlarging the radii in~\eqref{eq:lower-tails} by $d=\ell$ costs $CT_*K^2=o(p^2/K^2)$. With $d$ a small multiple of $K$,~\eqref{eq:lower-cutoffs} gives
\[
 P_\tau((KU)^c)\le C(p^{L^2}+T_*/K^2)=o(p^2K^{-3}),\qquad
 Q_\tau(KU_+\times KU_-)\le Cp^2 .
\]
This already proves the marked gain bound. In $(KU)^2$ only opposite beams can reach $K\Omega$, at angles bounded away from both poles and rate at most $C\delta K^\gamma$. Elsewhere use $\mathcal T1\le C\delta$ from~\eqref{eq:marked-kernel}.

\smallskip
\noindent\textbf{Deflections through a fixed angle.}
At fixed $s$ the angular moment~\eqref{eq:angular-moment} suffices. Uniformity as $s\uparrow1$ requires retaining the factor $\delta$ for the cumulative collision.
With the geometry and $L$ fixed, choose $\varepsilon>0$ small as below, then $a$. For $\varepsilon K\le r\le16LK$, folded angles above $\varepsilon/(8L)$ have rate $O(\delta K^\gamma)$ by~\eqref{eq:kernel}. For $\mathcal P_h/h$ take a smooth even cutoff $\chi$, zero near $\pm\omega$ and one beyond this angle. On smaller caps $|\mathcal L\chi|\le C\delta K^\gamma$, and everywhere $|\mathcal L\chi|\le CK^\gamma$ by azimuthal averaging.

Since $\mathcal P_h\chi(\omega)/h=\mathcal P_h\mathcal L\chi(\omega)$, it suffices to bound the probability of ending outside the smaller caps by $C\delta$. Choose a smooth even $0\le b\le1$ vanishing at $\pm\omega$ and equal to one off these caps. For $W=\delta^{1-b}$ and $q=\log(e/\delta)$,
\[
 |\nabla\log W|\le Cq,\quad |\nabla^2 W|\le Cq^2 W,\quad
 \mathcal L W\le C_0 K^\gamma q^2 W+C\delta K^\gamma q^{2s}.
\]
On arcs of length at most $1/q$ the weight varies by a bounded factor. Taylor's formula uses only the normalized second moment, so $C_0$ depends only on the geometry. Longer arcs have rate at most $C\delta K^\gamma q^{2s}$. Since $K^2>(\log N)/(aDL^2)$, the restriction on $h$ gives
\[
 C_0hK^\gamma q^2\le C_0(aDL^2)^{-\gamma/2}\le C_0\sqrt{aDL^2}\le\tfrac12
\]
for small $a$, uniformly in $\gamma$. Also $|\mathcal L\chi|\le CK^\gamma W$ since $W\ge\delta$ and $W=1$ off the smaller caps. Applying $\mathcal P_h$ gives
\[
 \tfrac12\mathcal P_hW(\omega)\le\delta+Ch\delta K^\gamma q^{2s}\le C'\delta,\qquad
 h^{-1}\mathcal P_h\chi(\omega)=\mathcal P_h\mathcal L\chi(\omega)\le C\delta K^\gamma .
\]

\smallskip
\noindent\textbf{Mass entering the outgoing region.}
Take a smooth $0\le b\le1$ on velocity space, zero on $\Omega$ and on $|v|\ge8L$, and one on $\{|v|\le4L\}\setminus\Omega'$. Set
\[
 \phi(v)=N^{-3b(v/K)},\qquad m(\tau)=\int\phi\,\md P_\tau,\qquad
 \Psi=\phi(v)+\phi(w).
\]
Then $P_\tau(K\Omega)\le m(\tau)$ and $m(0)\le CN^{-2}$ by~\eqref{eq:lower-tails}. For both dynamics $m'$ is half the average of the binary generator applied to $\Psi$ under $Q_\tau$. Inputs with $r>16LK$ cost at most $CK^2\sqrt m$ by~\eqref{eq:loss-event}, since one weight is one and $\|\nabla^2\phi\|_\infty\le CK^2$.

For $r\le16LK$ split at folded displacement $r\sin(\theta/2)=\varepsilon K$. Above it $r\asymp K$ and the angle is bounded below. In $(KU)^2$ a positive increment requires opposite beams, since all other outputs have weight $N^{-3}$. The two probability bounds above and the fixed-angle rate thus give a contribution at most $Cz$.

Below the split the spherical Hessian along the arc is bounded by $CK^2r^2N^{\rho/8}\Psi$ with $\Psi$ evaluated at the inputs. Indeed $|\nabla^j\phi|\le CK^j\phi$ for $j=1,2$, and within $3\varepsilon K$ the weight grows by at most $N^{9\varepsilon\|\nabla b\|_\infty}\le N^{\rho/8}$ for small $\varepsilon$. For $r\le\varepsilon K$ bound the gradient difference along the segment between the velocities as in~\eqref{eq:lower-generator}. For larger $r$ the acceleration term $O(Kr)$ is already $O(K^2r^2)$. Azimuthal averaging,~\eqref{eq:angular-moment} and Cauchy--Schwarz using~\eqref{eq:lower-generator} give
\[
 m'\le Cz+CK^2N^{\rho/8}\sqrt m,\qquad
 \sup_{u\le\tau}m(u)\le C(N^{-2}+\tau z+K^4N^{\rho/4}\tau^2).
\]
The second bound follows by integrating and absorbing half the supremum. Since $K^4N^{\rho/4}T_*=o(z)$, this proves~\eqref{eq:lower-mass}.

Finally, the lower bound on $z$ gives, for $Nt_Nz=\lambda K^6$,
\begin{equation}\label{eq:lower-errors}
 t_N/T_*=o(1),\qquad K^2\sqrt{t_Nz}\le K^5/\sqrt N=o(z/K^6).
\end{equation}
As $N^{-2}=o(t_Nz)$ for fixed $\lambda$,~\eqref{eq:lower-mass} implies~\eqref{eq:lower-time}.
\end{proof}

\subsection[Joint occupation of two balls. Proof of Proposition~\ref*{prop:lower}]{Joint occupation of two balls. Proof of Proposition~\ref{prop:lower}}\label{sec:lower-matching}

Take $t_N/2\le t\le t_N$ as in~\eqref{eq:lower-time}, initially with $h>0$. To detect correlations in $L^1$, count each pair of balls only once. Take smooth cutoffs $0\le\phi_i^\pm\le1$ supported in $B_i^\pm$, equal to one on the concentric balls of radius $5\ell$, with derivatives of order $j\le2$ bounded by $CK^j$. Put
\[
 Z_i=\prod_{\pm}\left(1-\prod_{j=1}^N(1-\phi_i^\pm(v_j))\right),\qquad y_i(\tau)=\mathbb E_{F_\tau}Z_i .
\]
Then $0\le Z_i\le1$, its Hessian in two labels is bounded by $CK^2$, and $Z_i=0$ if either ball is empty.

\smallskip
\noindent\textbf{Filling a pair of balls.}
For inputs in~\eqref{eq:lower-incoming} with $u=u_i$ and $|\sigma-\sigma_i|<1/(2K^2)$, the outputs $v'_+=v'$, $v'_-=w'$ satisfy
\begin{equation}\label{eq:lower-good}
 \max_\pm |v'_\pm-KX^\pm(u_i,\sigma_i)|
 \le |v-Ku_i n|+|w+Kn|+\tfrac12 K(1+u_i)|\sigma-\sigma_i|<5\ell .
\end{equation}
Thus the collision sets $Z_i$ to one. The gain $1-Z_i$ may be correlated with the incoming velocities. To separate them, take smooth cutoffs $\psi_\pm$ of the incoming balls, equal to one at half radius, with the same bounds as above. Write $\bar\psi_\pm=N^{-1}\sum_j\psi_\pm(v_j)$ and $m_\pm=\int\psi_\pm f_0$. Testing as in~\eqref{eq:lower-cutoffs} with $\psi_\pm$ and $\psi_\pm^{\otimes2}$ gives
\[
 \mathbb E_{F_\tau}(\bar\psi_\pm-m_\pm)^2\le C(N^{-1}+T_*K^2)=o(p^4/K^4).
\]
Here independence at zero leaves only the diagonal terms of order $1/N$, and $p\ge N^{-\rho/16}$. Thus $\bar\psi_+\bar\psi_-=m_+m_-+o(p^2/K^2)$ in $L^1$. By disjoint supports, exchangeability and~\eqref{eq:lower-tails},
\[
 \mathbb E_{F_\tau}[(1-Z_i)\psi_+(v_1)\psi_-(v_2)]
 =\tfrac N{N-1}\mathbb E_{F_\tau}[(1-Z_i)\bar\psi_+\bar\psi_-]
 \ge c(p^2/K^2)(1-y_i(\tau)-o(1)).
\]
Let $E=\{v_1\in K\Omega\text{ or }v_2\in K\Omega\}$. On $E$ apply~\eqref{eq:loss-event} to the full pair generator, using $\mathbb P_{F_\tau}(E)\le 2P_\tau(K\Omega)$ and~\eqref{eq:lower-time}. On $E^c$ the update cannot decrease $Z_i$. For inputs in~\eqref{eq:lower-incoming}, the uniform component in~\eqref{eq:lower-uniform} hits the cap at rate at least $c\delta K^{\gamma-4}$. Thus for $\tau\le t_N$,
\[
 \frac2N y_i'=\mathbb E_{F_\tau}\bar{\mathcal L}_{12}^h Z_i
 \ge c\delta K^{\gamma-4}(p^2/K^2)(1-y_i-o(1))-CK^2\sqrt{t_Nz}
 \ge czK^{-6}(1-y_i-o(1))
\]
by~\eqref{eq:lower-errors}. Integrating with $Nt_N z=\lambda K^6$ and using~\eqref{eq:lower-time} gives, for $0<\lambda\le1$ and $N\ge N_0(\lambda)$,
\begin{equation}\label{eq:lower-gain}
 y_i(t)\ge(1-o(1))(1-e^{-c\lambda/2})\ge c'\lambda,\qquad P_t(K\Omega)\le Ct_Nz .
\end{equation}
Both pass to $h=0$ by~\eqref{eq:fixed-n} since the tests are bounded.

\smallskip
\noindent\textbf{Counting matches.}
\hypertarget{paired-balls}{For any probability law $\nu$}, select
\[
 J=\{i:\nu(B_i^-)\le 2\nu(K\Omega)/M\},\qquad
 A=\bigcup_{i\in J}B_i^+\times B_i^- .
\]
Disjointness gives $|J|\ge M/2$ and $(\mu\otimes\nu)(A)\le2\mu(K\Omega)\nu(K\Omega)/M$ for every finite positive measure $\mu$. For $\nu=P_t$ let $R$ count the rectangles in $A$ with both balls occupied. Then~\eqref{eq:lower-gain} gives
\[
 \mathbb E_{F_t}R\ge\sum_{i\in J}y_i(t)\ge c\lambda M,\qquad
 N^2 P_t^{\otimes2}(A)\le C\lambda^2 M .
\]

\noindent\hypertarget{restricted-matching}{\textbf{Observing $k$ labels.}}
Split the first $k$ labels into groups of sizes $m=\lfloor k/2\rfloor$ and $k-m$. Let $Z$ count $i\in J$ for which the first group hits $B_i^+$ and the second hits $B_i^-$. Choose one pair of labels per occupied rectangle among all $N$, then uniformly permute the labels. Conditionally on the velocities, the number $X\le Z$ of chosen pairs hitting the prescribed groups satisfies
\[
 \mathbb EX=bR,\qquad \mathbb EX^2\le B bR,\qquad
 b=\frac{m(k-m)}{N(N-1)}\asymp\frac{k^2}{N^2},\quad B=1+6bM .
\]
Indeed, given one success, each other chosen pair succeeds with probability $(m-1)(k-m-1)/[(N-2)(N-3)]\le6b$ by disjointness. By exchangeability and $x\wedge B\ge x-x^2/(4B)$,
\[
 \mathbb E_{F_k}(Z\wedge B)\ge\tfrac34 b\mathbb E_{F_t}R\ge c_1\lambda bM .
\]
Under $G=F_m\otimes F_{k-m}$ the groups are independent, so $\mathbb E_G Z\le m(k-m)P_t^{\otimes2}(A)\le C\lambda^2 bM$. Under $P_t^{\otimes k}$ each set of $j$ disjoint cross pairs lands in $A$ with probability $[P_t^{\otimes2}(A)]^j$. There are at most $[m(k-m)]^j/j!$ such sets, at least $\binom Zj$ of which succeed. Expanding $(1+(e-1))^Z$ gives
\begin{equation}\label{eq:lower-cost}
 \log\mathbb E_{P_t^{\otimes k}}e^Z\le(e-1)m(k-m) P_t^{\otimes2}(A)\le C_1\lambda^2 bM .
\end{equation}
Fix $\lambda$ sufficiently small and then take $N$ large. Entropy duality with $Z$ and testing with $(Z\wedge B)/B$ give
\[
 D_{\mathrm{KL}}(F_k\,\|\,P_t^{\otimes k})\ge c bM,\qquad
 \|F_k-G\|_1\ge c bM/B .
\]
For any product law $\Pi$ on $k$ labels,~\eqref{eq:lower-chain} gives the entropy bound. Each group marginal differs from that of $\Pi$ by at most $\|F_k-\Pi\|_1$, so $\|F_k-G\|_1\le3\|F_k-\Pi\|_1$. Now $M\asymp(\log N)^3$. \hfill$\square$

\subsection{The fourth logarithm in the marked gain}\label{sec:gain-sharpness}

For the same beams, integrating a lower bound of order $M/(Nt)$ in~\eqref{eq:candidate-ratio} produces a fourth logarithm.

\begin{lemma}\label{lem:gain-sharpness}
Fix $0<\rho<1/2$ and take the analytic datum~\eqref{eq:lower-data} with parameters as in Lemma~\ref{lem:beam-mass}. Consider kernels of Theorem~\ref{thm:main} with common constants in~\eqref{eq:kernel} and $1-s\ge N^{-1/2+\rho}$.
For $f_t=f_t^{\gamma,s}$ set $D_t=\mathcal T f_t^{\otimes2}$ with $\mathcal T$ from~\eqref{eq:marked-kernel}, $d_t=\pi_1 D_t$ and $S=D_t/(d_t\otimes f_t)$. For each $T>0$, uniformly over these kernels as $N\to\infty$,
\begin{equation}\label{eq:gain-sharpness}
 \int_0^T\!\!\iint D_t\min\{S/N,\sqrt{S/N}\}\,\md v\,\md w\,\md t
 \asymp\frac{(\log N)^4}N .
\end{equation}
\end{lemma}

\begin{proof}
The upper bound follows from the energy split after~\eqref{eq:integrated-count}.
For $N^{-1/2-3\rho/4}\le t\le T_*$, Lemma~\ref{lem:beam-mass} gives $Ntz/M\ge N^{\rho/8}K^\gamma/M\to\infty$, hence $f_t(K\Omega)\le Ctz$ and $d_t(K\Omega)\le Cz$.

For inputs in~\eqref{eq:lower-incoming}, the cap in~\eqref{eq:lower-good} stays away from $0,\pi/2$. Thus $r\sin\theta\ge2$ and~\eqref{eq:marked-kernel} marks the cap at rate at least $c\delta K^{\gamma-4}$. By reversibility, $D_t(B_i^+\times B_i^-)\ge c(p^2/K^2)\delta K^{\gamma-4}\ge cz/M$. The \hyperlink{paired-balls}{rectangle bound} with $\nu=f_t$ retains at least $M/2$ rectangles and gives
\[
 cz\le D_t(A)\le d_t(K\Omega)\le Cz,\quad
 (d_t\otimes f_t)(A)\le Ctz^2/M,\quad f_t^{\otimes2}(A)\le C(tz)^2/M.
\]
Since $\min(x,\sqrt x)\ge x/(1+x)$, Cauchy--Schwarz gives
\[
 \iint D_t\min\{S/N,\sqrt{S/N}\}
 \ge \iint_A\frac{D_t^2}{D_t+N d_t\otimes f_t}
 \ge \frac{D_t(A)^2}{D_t(A)+N(d_t\otimes f_t)(A)}
 \ge \frac{cM}{Nt}.
\]
Integrating $\md t/t$ gives $(\rho/4)\log N$ in addition to $M\asymp(\log N)^3$.
\end{proof}

\noindent\hypertarget{square-obstruction}{\textbf{Failure of a weighted $L^2$ bound.}}
For the same datum and a fixed Boltzmann kernel of Theorem~\ref{thm:main} with $s<1$, center $\Phi_t=\mathcal L f_t^{\otimes2}/f_t^{\otimes2}$ as in~\eqref{eq:centering}. For all sufficiently small $t>0$, allowing infinite norms,
\[
 \|\Phi_t\|_{L^2(f_t^{\otimes2})}\ge\|\Phi_t^\circ\|_{L^2(f_t^{\otimes2})}
 \ge c\,t^{-1}(\log(1/t))^{3/2}.
\]
Take $N=\lfloor t^{-2/(1+\rho)}\rfloor$, so $t$ lies in the preceding interval. Use the same $A$.
The \hyperlink{before-projection}{estimate before projection} in \S\ref{sec:drift} and~\eqref{eq:log-bound} give $\mathcal L f_t^{\otimes2}\ge D_t-CE(1+1/r)f_t^{\otimes2}$. By Cauchy--Schwarz and Gaussian decay, the error on $A$ is at most $C\sqrt{f_t^{\otimes2}(A)}\le Ctz/\sqrt M$. The mean of $\Phi_t$ vanishes. By~\eqref{eq:projection} and the \hyperlink{absolute-increment}{time derivative bound}, the projections cost at most $2\|\partial_t f_t\|_1 f_t(K\Omega)\le Ctz$. Thus $\int_A\Phi_t^\circ f_t^{\otimes2}\ge cz/2$. Cauchy--Schwarz gives $c\sqrt M/t$ and $M\asymp(\log(1/t))^3$. Centering is an orthogonal projection whenever $\Phi_t$ is square integrable.

\section{Gaussian and logarithmic derivative bounds for the Boltzmann equation}\label{sec:app-b}

For Proposition~\ref{prop:reference}, \S\S\ref{sec:b-comparison}--\ref{sec:b-gaussians} transfer CBK dissipation to the Boltzmann equation and deduce Gaussian bounds. The two exponents may differ, so \S\S\ref{sec:b-matrix}--\ref{sec:b-limit} compare $\nabla^2 f$ with $f$ at the same velocity.

Throughout, $1/2\le s<1$ and $-1\le\gamma+2s\le0$. The resolvent bound in Lemma~\ref{lem:b-stability} also includes $s=1$. Write $I(f)=4\int|\nabla\sqrt f|^2$ and
\[
 \md\lambda=2\pi\hat b_s(\cos\theta)\sin\theta\,\md\theta,\quad
 0<\theta\le\pi/2,\qquad \delta=1-s,\qquad 2\delta\le\alpha=3+\gamma\le1+2\delta .
\]

\subsection{Uniform stability and transfer of dissipation}\label{sec:b-comparison}

Write $\mathcal Q$ for the folded Boltzmann operator and $\mathcal Q^{[m]}$ for its restriction to $\theta\ge1/m$.
For $h>0$ fold $\mathcal P_h/h$ onto the forward hemisphere to obtain $\nu_{h,r}$ and set
\[
\mathcal Q_h(d,p)(v)=\int\!\int [d(w')p(v')-d(w)p(v)]\,\md\nu_{h,r}\,\md w .
\]
Folding preserves $\mathcal Q_h(g,g)=\pi_1\bar{\mathcal L}^h(g^{\otimes2})$ by symmetry and specifies the extension to unequal arguments.
\begin{lemma}[Stability and dissipation]\label{lem:b-stability}
Suppose $|\nabla^j p(v)|\le B\langle v\rangle^{-10}$ for $0\le j\le2$. For $d\in L^1$, uniformly in $m,h$ and the admissible parameters (omit $\mathcal Q^{[m]}$ at $s=1$),
\begin{equation}\label{eq:b-bilinear}
\|\mathcal Q^{[m]}(d,p)\|_1+\|\mathcal Q_h(d,p)\|_1\le C_B\|d\|_1 .
\end{equation}
Let $u,p$ be nonnegative solutions of~\eqref{eq:boltzmann} in $L^\infty([t_0,T],L^1\cap L^2)$, with the stated bounds on $p$ throughout. If $\mathcal Q^{[m]}(u,u)\to\partial_t u$ in $L^1_{t,v}$, their absolutely continuous $L^1$ representatives satisfy
\begin{equation}\label{eq:b-stability}
\|u_t-p_t\|_1\le e^{C_B(t-t_0)}\|u_{t_0}-p_{t_0}\|_1,\qquad t_0\le t\le T .
\end{equation}
If a Boltzmann solution $f$ satisfies the same derivative bounds on $[0,T]$ and converges in $L^1$ at zero to a probability density $f_0$ with $I(f_0)<\infty$, then with $\mathcal S$ from~\eqref{eq:a-S},
\begin{equation}\label{eq:b-dissipation}
I(f_t)+c\int_0^t\mathcal S(f_u^{\otimes 2})\,\md u\le I(f_0).
\end{equation}
Here $c$ is the constant of Lemma~\ref{lem:a-flow}, independent of $B,\gamma,s$.
\end{lemma}

For $d=u-p$ the sign test controls $\mathcal Q^{[m]}(u,d)$ and~\eqref{eq:b-bilinear} bounds $\mathcal Q^{[m]}(d,p)$ using derivatives of $p$ alone (\S\ref{sec:b-limit}). The same argument for $\mathcal Q_h$ transfers dissipation as $h\downarrow0$.

\begin{proof}
At fixed $v,\theta$ change $w$ to $w'$ in the gain. The vectors $v-w'=\tfrac r2(\omega+\sigma)$ and $v'-v=\tfrac r2(\sigma-\omega)$ are orthogonal and their frame is uniform by rotation invariance. Their lengths are $rc_\theta$ and $r\sin(\theta/2)$ with $c_\theta=\cos(\theta/2)$.
Rename $w'$ as $w$ and reset $r=|v-w|$. Then $v'=v+\eta$ with $\eta=r\tan(\theta/2)\tau$. The bar averages over unit $\tau\perp(v-w)$. The original speed $r/c_\theta$ contributes $c_\theta^{-3}$ from volume and $c_\theta^{-\gamma}$ from the rate, giving
\begin{equation}\label{eq:b-half}
\mathcal Q^{[m]}(d,p)(v)=\int d(w)r^\gamma\int_{\theta\ge1/m}
[c_\theta^{-\alpha}\overline{p(v+\eta)}-p(v)]\,\md \lambda\,\md w .
\end{equation}

Let $\rho_u$ be the folded polar law at time $u$ for unit speed. The exponential clock of mean $hr^\gamma$ gives $\nu_{h,r}$ the polar marginal
\[
 \md\lambda_{h,r}(\theta)=\int_0^\infty e^{-x}
 \frac{\md\rho_u(\theta)\,\md u}{h^2r^\gamma},\qquad x=\frac u{hr^\gamma}.
\]
The same substitution at fixed $u,\theta$ replaces $e^{-x}$ in the gain by $c_\theta^{\gamma-3}e^{-c_\theta^\gamma x}$.
Hence the transformed gain measure is dominated by $C\,\md\lambda_{h,r}$ since $\gamma\le0$ and $c_\theta\ge1/\sqrt2$.

\smallskip
\noindent\textbf{The increment of $p$.}
Subtract $p(v)$ inside the transformed gain, keeping its full coefficient for the next step. For $|\eta|\le1$ the averaged increment is bounded by $CB\langle v\rangle^{-10}r^2\sin^2\theta$ since $\overline\eta=0$. Together with the unshifted term for $|\eta|>1$,~\eqref{eq:angular-moment} bounds this part after angular integration by
\[
 CB\langle v\rangle^{-10}r^\gamma\min(r^2,r^{2s}).
\]
This is integrable in $v$ uniformly in $w$. For the shifted term on $|\eta|>1$ reverse the collision in the original variables. The event $r\sin(\theta/2)>1$ is invariant and has bounded rate by~\eqref{eq:angular-moment}, giving at most $C\|d\|_1\|p\|_1$. For $s=1$ the same moment bound follows from the degree-two multiplier in \S\ref{sec:resolvent}.

\smallskip
\noindent\textbf{The coefficient of $p(v)$.}
In~\eqref{eq:b-half} the coefficient is at most $C\alpha r^\gamma$ since $c_\theta^{-\alpha}-1\le C\alpha\sin^2\theta$. For $\mathcal Q_h$ put $b=hr^\gamma$. The signed coefficient is
\[
 A_h(r)=\frac1h\int_0^\infty e^{-x}\!\int
 \big[c_\theta^{\gamma-3}e^{-(c_\theta^\gamma-1)x}-1\big]\,\md\rho_{bx}(\theta)\,\md x .
\]
This is $O(1/h)$. For $b\le1$ the factor $\alpha$ comes from cancellation. The bracket equals $\tfrac18(3-\gamma+\gamma x)\sin^2\theta+O((1+x^2)\sin^4\theta)$, with moments
\[
 \int\sin^2\theta\,\md\rho_u=\tfrac23(1-e^{-6u})=4u+O(u^2),\qquad
 \int\sin^4\theta\,\md\rho_u=O(\delta u+u^2).
\]
Indeed $\sin^4\theta$ has only degrees $0,2,4$ with uniformly bounded generator multipliers. Its mean has derivative $O(\delta)$ at zero by~\eqref{eq:kernel}, zero for the heat flow. Thus for $b\le1$,
\[
 hA_h(r)=\tfrac b2\int_0^\infty(3-\gamma+\gamma x)x e^{-x}\,\md x+O(\delta b+b^2)
 =\tfrac12\alpha b+O(\delta b+b^2).
\]
Since $2\delta\le\alpha$, this gives $|A_h(r)|\le Cr^\gamma[\alpha+\min(b,b^{-1})]$. For $r<1$ the radial integrals are uniformly bounded by
\[
 C\int_0^1\alpha r^{\alpha-1}\,\md r+C\int_0^\infty\min(b,b^{-1})\,\frac{\md b}b ,
\]
since $r^\alpha\le1$ and $\md b/b=\gamma\,\md r/r$. The first integral vanishes at $\alpha=0$. For $r\ge1$ use $p\in L^1$. This proves~\eqref{eq:b-bilinear}.

\smallskip
\noindent\textbf{Stability.}
For $u,d\in L^1$, $u\ge0$ and $\xi(z)=\operatorname{sign}z$ or $\mathbf1_{\{z>0\}}$, reversibility gives
\[
\int\xi(d)\,\mathcal Q_h(u,d)\,\md v
=\iint u(w)d(v)\int[\xi(d(v'))-\xi(d(v))]\,\md\nu_{h,r}\,\md v\,\md w\le0 .
\]
The same holds for $\mathcal Q^{[m]}$ if $u,d\in L^1\cap L^2$, by Young's inequality with $r^\gamma\mathbf1_{\{r<1\}}\in L^1$.

The velocity Hessian of $p^{\otimes2}$ is bounded by $C_B(1+|v|^2+|w|^2)^{-5}$ on each sphere. The \hyperlink{pair-taylor}{symmetric estimate} in Lemma~\ref{lem:binary-kernel} gives
\[
 r^\gamma\int |(\mathcal C_\theta-\mathrm{Id})p^{\otimes2}|\,\md\lambda
 \le C_B r^{\gamma+2}(1+|v|^2+|w|^2)^{-5}.
\]
Thus the cutoff operators converge on $p^{\otimes2}$ to $\mathcal L p^{\otimes2}$ in $L^1_{t,v,w}$ by domination.
For $d=u-p$, testing $\mathcal Q^{[m]}(u,d)+\mathcal Q^{[m]}(d,p)$ against $\operatorname{sign}d$ gives at most $C_B\|d\|_1$ by~\eqref{eq:b-bilinear}.
Remove the cutoff and apply the chain rule at almost every velocity, then Gr\"onwall's inequality, to get~\eqref{eq:b-stability}.

\smallskip
\noindent\textbf{Transfer of dissipation.}
Let $g^h$ solve~\eqref{eq:cbk-flow} from $f_0$ as in Lemma~\ref{lem:a-flow}. Since $\bar{\mathcal L}^h=\mathcal P_h\mathcal L$ on each sphere, $d=g^h-f$ satisfies
\[
\partial_t d=\mathcal Q_h(g^h,d)+\mathcal Q_h(d,f)+\pi_1(\mathcal P_h-\mathrm{Id})\mathcal L f^{\otimes 2}.
\]
The error involves only $f$, with $\mathcal L f^{\otimes2}\in L^1_{t,v,w}$ by the symmetric estimate above. At fixed $f,\gamma,s$, the sign test,~\eqref{eq:b-bilinear} and strong continuity in \S\ref{sec:resolvent} give
\[
\sup_{t\le T}\|g_t^h-f_t\|_1
\le e^{C_BT}\|(\mathcal P_h-\mathrm{Id})\mathcal L f^{\otimes 2}\|_{L^1_{t,v,w}}
\longrightarrow0 .
\]
By contractivity and strong continuity, $\mathcal P_h((g^h)^{\otimes2})\to f^{\otimes2}$ in $L^1_{t,v,w}$. Lower semicontinuity as in~\eqref{eq:a-step} now gives~\eqref{eq:b-dissipation} from~\eqref{eq:a-flow} with the same $c$.
\end{proof}

\subsection{The reference solution and its smooth approximations}\label{sec:b-data}

Only the smooth approximations need higher derivative bounds at time zero, for \S\ref{sec:b-limit}.

\begin{lemma}\label{lem:b-data}
For fixed $(\gamma,s)$ there is a conservative solution, classical for $t>0$, with the trace and positive-time bounds of \S\ref{sec:reference-solutions}.
There are smooth probability data $f_0^n\to f_0$ in $L^1$ satisfying the one-particle hypotheses of Theorem~\ref{thm:main} with common constants.
Their solutions $f^n$ satisfy~\eqref{eq:b-dissipation} and
\[
 \sup_{0\le t\le T}|\nabla^j f_t^n(v)|\le C_{n,\gamma,s,T}\langle v\rangle^{-10},\qquad 0\le j\le8 .
\]
\end{lemma}

\begin{proof}
At fixed $s$ the different angular conventions in the local and continuation results are reconciled by
\[
 b(\cos\theta)=\hat b_s(\cos\theta)\frac{k(\theta)}{k(\theta)+k(\pi-\theta)}
 \asymp k(\theta).
\]
For~\cite[Eq.~(1.4)]{HSTrough} take $k(\theta)=\theta^{-1-2s}/\sin\theta$. For~\cite[Eq.~(1.4)]{HST} and~\cite[Eq.~(1.5)]{HSTc} take $k(\theta)=\theta^{-2-2s}$. Both give the same fold $\hat b_s$, hence the same quadratic operator.

\smallskip
\noindent\textbf{Local existence and homogeneity.}
Since $f_0$ is Lipschitz, bounded below on a ball and in every $L^\infty_q$, Henderson--Snelson--Tarfulea~\cite[Theorems~1.1 and~1.4]{HSTrough} give local existence for large $q>5$ and uniqueness on a possibly shorter interval. The weight and pointwise trace~\cite[Proposition~4.8 and the paragraph following it]{HSTrough} give convergence in $L^1(\langle v\rangle^2\,\md v)$ at zero.
All spatial translates lie in $L^1_tL^\infty_q$ and share the same datum, so uniqueness gives homogeneity. While it holds, smoothness and rapid decay for positive times~\cite[Eq.~(1.6)]{HSTrough} justify testing against collision invariants. Homogeneity persists by restarting local uniqueness at any proposed endpoint, where continuity and mass conservation still give homogeneous data positive on a ball.

\smallskip
\noindent\textbf{Continuation.}
Fix $\tau>0$ in the existence interval. On every compact $[\tau,t]$ the derivative bounds in~\eqref{eq:b-dissipation} may depend on $t$, but $I(f_t)\le I(f_\tau)<\infty$ by that estimate and~\cite[Lemma~2.3]{ISV}. Sobolev's inequality controls $\|f_t\|_3$.
Apply~\cite[Theorems~1.2--1.3]{HSTc} on $[\tau,t]$ with the smooth datum $f_\tau$, bounded below on a ball. Take $p_1=2>3/(3+\gamma+2s)$. Since $\gamma+s\le-1/2$, only one bound beyond mass and energy is required. With $k_1=1-3(\gamma+2s)/(2s)\le4$,
\[
 \int\langle v\rangle^{k_1} f^2\,\md v
 \le \left(\int\langle v\rangle^8 f\,\md v\right)^{1/2}\|f\|_3^{3/2}.
\]
The eighth moment propagates from $\tau$ by~\cite[Theorem~10.1]{ISV} with the even representative $\hat b_s/2$ and a constant time rescaling. Thus $\|f_t\|_{L^\infty_q}$ stays bounded up to any finite endpoint. At fixed kernel this bound and $q$ determine a common local lifespan. Restart at $t_*$ just before the endpoint and use~\eqref{eq:b-stability} on $[t_*+\varepsilon,t]$ in the overlap. Only the old solution $p$ enters the constant, so the common $L^1$ trace identifies the two solutions as $\varepsilon\downarrow0$.

\smallskip
\noindent\textbf{Approximation at time zero.}
To control derivatives down to $t=0$ for~\eqref{eq:b-dissipation}, take a smooth radial probability density $\varphi$ supported in the unit ball and set
\[
 h_n=(n^3\varphi(n\,\cdot))*f_0,\qquad
 a_n^2=\tfrac13\int |v|^2h_n(v)\,\md v,\qquad
 f_0^n(v)=a_n^3 h_n(a_n v).
\]
Thus $a_n\to1$ and $f_0^n\to f_0$ in $L^1$ with mass, mean and second moment unchanged.
Bounded shifts and these dilations preserve the Gaussian bounds and $|\nabla^j f_0^n|\le C\langle v\rangle^j f_0^n$ for $j=1,2$ uniformly. For fixed $n$ all derivatives have Gaussian decay.

Apply~\cite[Theorem~1.1]{HST} on the spatial torus with twelve derivatives, Sobolev weight ten and sufficiently large pointwise weight, since $\gamma>\max\{-3,-3/2-2s\}$ and $10>3/2+(\gamma+2s)_+$.
Uniqueness makes the local solution $p$ homogeneous. Weighted $H^{12}$ continuity gives $C^2_{\rm loc}$ continuity and bounds $C_{n,\gamma,s}\langle v\rangle^{-10}$ through order eight. As above,~\eqref{eq:b-stability} with this $p$ identifies it with $u=f^n$ by letting the starting time decrease to zero. Now~\eqref{eq:b-dissipation} applies on $[0,T]$.
\end{proof}

\subsection{From angular dissipation to velocity regularity}\label{sec:b-velocity}

Angular derivatives miss the direction $v-w$. A signed average in $w$ recovers the full velocity Laplacian.
Until \S\ref{sec:b-limit} write $f=f^n$ for the approximations of Lemma~\ref{lem:b-data}, with constants uniform in $n,\gamma,s$ unless specified.

\begin{lemma}\label{lem:b-velocity}
Take common constants such that $c_*e^{-a_0|v|^2}\le f_0^n(v)\le C_0e^{-b_0|v|^2}$ and $I(f_0^n)\le I_0$ for all $n$.
Then $f_t(v)\ge c_*e^{-a_0|v|^2-Ct}$ on $[0,T]$ and
\begin{equation}\label{eq:b-sobolev}
 \int_0^T \|\langle v\rangle^{-\ell}\sqrt{f_t}\|_{H^{1+s}(\mathbb R^3)}^2\,\md t\le C_T ,
 \qquad \ell=2-\tfrac12(\gamma+2s)\in[2,5/2].
\end{equation}
\end{lemma}

Imbert--Mouhot--Silvestre~\cite{IMS} and Henderson--Snelson--Tarfulea~\cite{HSTlower} obtain Gaussian lower bounds at positive times under different hypotheses.
Here propagating the initial lower bound suffices. Estimate~\eqref{eq:b-sobolev} supplies the local mass bound for the upper comparison in Lemma~\ref{lem:b-upper}.

\begin{proof}
For the lower bound,~\eqref{eq:b-dissipation} and Hardy's inequality give
\begin{equation}\label{eq:b-hardy}
 I(f_t)\le I_0,\qquad \sup_x\int |v-x|^{-2}f_t(v)\,\md v\le I_0 .
\end{equation}
For both Gaussian bounds it suffices to compare with the same barrier at every angular cutoff. If $\partial_t W_t\le\mathcal Q^{[m]}(f_t,W_t)$, the positive-part estimate in \S\ref{sec:b-comparison} gives
\[
 \int_{\{W_t>f_t\}}\big[\partial_t W_t-\mathcal Q^{[m]}(f_t,f_t)\big]\,\md v
 \le \int_{\{W_t>f_t\}}\mathcal Q^{[m]}(f_t,W_t-f_t)\,\md v\le0 .
\]
Integrate in time and remove the cutoff at fixed $n,\gamma,s$ by strong $L^1_{t,v}$ convergence. The chain rule gives $\|(W_t-f_t)_+\|_1\le\|(W_0-f_0^n)_+\|_1$, and likewise for supersolutions with the difference reversed.

For $W_t=c_*e^{-a_0|v|^2-Ct}$, Jensen's inequality in~\eqref{eq:b-half} gives
\[
 c_\theta^{-\alpha}\overline{W_t(v+\eta)}/W_t(v)
 \ge e^{-a_0r^2\tan^2(\theta/2)} .
\]
By~\eqref{eq:angular-moment} and $\gamma+2s\le0$,
\[
 m_s(k):=\int\min(1,k^2\theta^2)\,\md\lambda\le C\min(k^2,k^{2s}),
 \qquad r^\gamma m_s(r)\le C(1+r^{-1}).
\]
Thus $1-e^{-x}\le\min(1,x)$ for $x\ge0$ and~\eqref{eq:b-hardy} give $\mathcal Q^{[m]}(f_t,W_t)\ge-CW_t=\partial_t W_t$ for large $C$, proving $f_t\ge W_t$.

\smallskip
\noindent\textbf{Recovering velocity derivatives.}
Fix $t$ with $\mathcal S(f_t^{\otimes 2})<\infty$, as holds almost everywhere by~\eqref{eq:b-dissipation}. For $g=\sqrt{f_t}$,~\eqref{eq:a-S} controls $\Lambda^{1+s}(g\otimes g)$ with weight $r^{\gamma-2}$ in the squared norm, where $\Lambda=\sqrt{-\Delta_{\mathbb S^2}}$ acts on the direction of $z=v-w$.
At fixed center of mass, with $\mathcal D=\nabla_v-\nabla_w$,
\[
 4\Delta_{\mathbb S^2}=A(z):\mathcal D^2-4z\cdot\mathcal D,\qquad
 A(z)=|z|^2\mathrm{Id}-z\otimes z .
\]
The identity $\Delta_w A(v-w)=4\mathrm{Id}$ suggests testing in $w$ against a Laplacian. To cancel the second factor of $g\otimes g$, take $\varphi\in C_c^\infty(\mathbb R^3)$ of integral one and set
\[
 \psi(w)=\frac{\Delta\varphi(w)}{4g(w)},\qquad
 \int\psi(w)g(w)A(v-w)\,\md w=\mathrm{Id}.
\]
The lower bound on $\operatorname{supp}\varphi$ and~\eqref{eq:b-hardy} give $\|\psi\|_{H^1}\le C_T$.
Expanding the two derivatives gives
\[
 \int\psi(w)\,4\Delta_{\mathbb S^2}(g\otimes g)\,\md w
 =\Delta_v g+B(v)\cdot\nabla g+C(v)g .
\]
Only the term with two $v$ derivatives contributes to $\Delta_v g$. The coefficients of the polynomials $B,C$ of degree at most two are bounded by $C\|\psi\|_{H^1}\|g\|_{H^1}\le C_T$ after integrating the $\nabla_w^2 g$ term by parts once.

To estimate the left side in $H^{s-1}$ with weight $\langle v\rangle^{-\ell}$, test against $F(v,w)=\langle v\rangle^{-\ell}u(v)\psi(w)$ with $u\in C_c^\infty(\mathbb R^3)$.
Split the two angular derivatives as $(1+s)+(1-s)$. Cauchy--Schwarz in~\eqref{eq:a-S} gives
\[
 |\langle 4\Delta_{\mathbb S^2}(g\otimes g),F\rangle|
 \le C\mathcal S(f_t^{\otimes 2})^{1/2}\|r^{1-\gamma/2}\Lambda^{1-s}F\|_2 .
\]
The weight in~\eqref{eq:b-sobolev} is chosen so that $\ell-(1-s)=1-\gamma/2$. Thus the last norm is at most $C_T\|u\|_{H^{1-s}}$ by the case $a=1-s$ of
\[
 \|\langle r\rangle^{\ell-a}(1+\Lambda^2)^{a/2}F\|_2
 \le C_T\|u\|_{H^a},\qquad 0\le a\le1 .
\]
At $a=0,1$ use $\langle r\rangle\le C\langle v\rangle$ on the support of $\psi$ and $|\nabla_\omega F|\le Cr|\nabla_{v,w}F|$. The product rule separates the $L^2$ norms in $v,w$, so $\|\psi\|_{H^1}$ suffices. Interpolate $u\mapsto F$ at fixed $\psi,\ell$ in Fourier and spherical harmonic coordinates. On degree $j$ the squared norm has weight $\langle r\rangle^{2(\ell-a)}(1+j(j+1))^a$.

Since $\ell\ge2$, the weighted lower-order terms and $[\Delta_v,\langle v\rangle^{-\ell}]g$ are bounded in $L^2$ by~\eqref{eq:b-hardy}. Duality and Plancherel's identity therefore give
\[
 \|\langle v\rangle^{-\ell}g\|_{H^{1+s}}
 \le C\big(\|g\|_2+\|\Delta_v(\langle v\rangle^{-\ell}g)\|_{H^{s-1}}\big)
 \le C_T\big(1+\mathcal S(f_t^{\otimes 2})^{1/2}\big).
\]
Squaring and integrating proves~\eqref{eq:b-sobolev} by~\eqref{eq:b-dissipation}.
\end{proof}

\subsection{Local mass and the Gaussian upper bound}\label{sec:b-gaussians}

The Gaussian upper barrier requires an integrable bound on the mass near $v=w$. For $\gamma<-2$ Fisher information alone does not provide it.

\begin{lemma}\label{lem:b-upper}
For the approximations in Lemma~\ref{lem:b-data},
\begin{equation}\label{eq:b-local}
J(t):=\sup_v\alpha\int_{|v-w|<1}|v-w|^\gamma f_t(w)\,\md w,\qquad
 \int_0^T J(t)\,\md t\le C_T .
\end{equation}
Moreover $f_t(v)\le C_Te^{-b_T|v|^2}$ for $0\le t\le T$, with $b_T>0$ independent of $n,\gamma,s$.
\end{lemma}

Golding--Henderson--Silvestre~\cite[Theorem~1.1]{GHS} propagate polynomial decay under an integrability condition on a weighted supremum.
Here a Gaussian moment absorbs the velocity weight in~\eqref{eq:b-sobolev}. Since $\alpha=3+\gamma$, the kernel in~\eqref{eq:b-local} has mass $4\pi$ even as $\gamma\downarrow-3$.

\begin{proof}
\noindent\textbf{Gaussian moment.} To retain both convexity and logarithmic concavity, continue the exponential by its tangent at $K\ge1$. Put
\[
 \Phi(x)=e^{a\min(x,K)}(1+a(x-K)_+),\quad 0<a\le1/4,\qquad
 A=A_K(t,a)=\int f_t(v)\Phi(X)\,\md v ,
\]
where $X=1+|v|^2$, $Y=1+|w|^2$. Since $\log\Phi$ is concave, $\Phi(0)=1$ and $X'+Y'=X+Y$,
\begin{equation}\label{eq:b-concave}
 0\le(\log\Phi)'\le a,\qquad
 \Phi(X')\le\Phi(X+Y)\le\Phi(X)\Phi(Y).
\end{equation}
For $\tau$ uniform on the unit circle perpendicular to $v-w$,
\begin{equation}\label{eq:b-energy}
 \Delta:=X'-X=Y-Y'=(Y-X)\sin^2(\theta/2)+r(v\cdot\tau)\sin\theta .
\end{equation}
Subtract the affine tail in $X$, which contributes zero by conservation, and test $\mathcal Q^{[m]}(f_t,f_t)$ against the remaining compactly supported $C^{1,1}$ function. The \hyperlink{pair-taylor}{symmetric estimate} gives an average increment $O_{K,a}(r^2\theta^2)$. Reversibility, the $L^1$ cutoff limit of \S\ref{sec:b-comparison} and domination by $C_{K,a}(r^{-1}+r)$ after angular integration give, by~\eqref{eq:b-hardy} and energy conservation,
\[
 \partial_t A=\frac12\iint f_t(v)f_t(w)r^\gamma
 \int\overline{\Phi(X')+\Phi(Y')-\Phi(X)-\Phi(Y)}\,\md\lambda\,\md v\,\md w .
\]
The averaged linear term is nonpositive by convexity,
\[
 (\Phi'(X)-\Phi'(Y))(Y-X)\sin^2(\theta/2)\le0 .
\]

For $r<1$ the rate is singular. To use Hardy's inequality below, keep only a half power of the partner weight in the Taylor remainder. Put $R=\sqrt a\,r$. For $R\theta\le1$,
\begin{equation}\label{eq:b-second}
 \Phi(X')-\Phi(X)-\Phi'(X)\Delta
 \le C R^2\theta^2\Phi(X)\Phi(Y)^{1/2}.
\end{equation}
Indeed, put $q=(\log\Phi)'(X)$ and $Z=\min(X,Y)$. Concavity gives $\Phi(X')\le\Phi(X)e^{q\Delta}$ and $qZ\le\log\Phi(Z)\le\log\Phi(Y)$.
Since $|X-Y|\le r(r+2\sqrt Z)$ and $|v\cdot\tau|=|w\cdot\tau|\le\sqrt Z$,~\eqref{eq:b-energy} gives
\[
 |q\Delta|\le C R\theta(R\theta+\sqrt{qZ})\le C R\theta(1+\sqrt{\log\Phi(Y)}).
\]
Now use $e^z-1-z\le z^2 e^{|z|}$ and $(1+y)e^{C\sqrt y}\le C'e^{y/2}$ for $y=\log\Phi(Y)$.

For $r\ge1$ combine~\eqref{eq:b-second} for both velocities with~\eqref{eq:b-concave} on $R\theta>1$.
The angular integral including $r^\gamma$ is bounded above by
\[
 C r^\gamma m_s(R)\Phi(X)\Phi(Y)
 \le Ca^s r^{\gamma+2s}\Phi(X)\Phi(Y)
 \le C\sqrt a\,\Phi(X)\Phi(Y)
\]
since $\gamma+2s\le0$ and $s\ge1/2$.
For $r<1$, $R\theta\le\pi/4$. Keep the half power in~\eqref{eq:b-second} and use $r^{\gamma+2}\le r^{-1}$ and~\eqref{eq:b-hardy},
\[
 \sup_v\int_{r<1}r^{-1}f_t(w)\Phi(Y)^{1/2}\,\md w\le\sqrt{I_0 A}.
\]
As $A\ge1$, the two regions give
\begin{equation}\label{eq:b-propagation}
 \partial_t A\le C(aA^{3/2}+\sqrt a\,A^2)\le C'\sqrt a\,A^2 .
\end{equation}
By the initial Gaussian bound choose $0<a_*\le\min(1/4,b_0/2)$ so that $A_K(0,a_*)\le3/2$ uniformly and $C'T\sqrt{a_*}\le1/6$.
Then $1/A\ge2/3-1/6=1/2$ on $[0,T]$. Monotone convergence gives
\begin{equation}\label{eq:b-moment}
 \sup_{t\le T}\int e^{a_*\langle v\rangle^2}f_t(v)\,\md v\le2 .
\end{equation}

\smallskip
\noindent\textbf{Local mass.}
As $\gamma\downarrow-3$ the normalized kernel in~\eqref{eq:b-local} concentrates at the origin. The strip condition $\alpha\ge2\delta$ leaves room for H\"older's inequality with $p=3/(3-\delta)$. Indeed,
\[
 \int_{|z|<1}(\alpha|z|^\gamma)^p\,\md z
 =\frac{4\pi\alpha^p}{p(\alpha-\delta)}\le C,\qquad
 \frac1p+\frac\delta3=1 .
\]
Hence $J(t)^{1/2}\le C\sup_x\|\chi_xg\|_{L^{6/\delta}}$, where $g=\sqrt{f_t}$ and $\chi_x$ is a translated smooth cutoff equal to one on $B(x,1)$ and supported in $B(x,2)$.

Complex interpolation between the fixed embeddings $H^{5/4}\hookrightarrow L^{12}$ and $H^{7/4}\hookrightarrow L^\infty$, with weights $2\delta,1-2\delta$, gives uniformly in $s$
\[
 \|\chi_xg\|_{L^{6/\delta}}\le C\|\chi_xg\|_{H^{s+3/4}}
 \le C\|\chi_xg\|_2^{1/8}\|\chi_xg\|_{H^{1+s}}^{7/8},
\]
since $s+3/4\le7(1+s)/8$. By~\eqref{eq:b-moment}, $\|\chi_xg\|_2\le Ce^{-c\langle x\rangle^2}$. Multiplication by $\chi_x\langle v\rangle^\ell$ costs $C\langle x\rangle^\ell$ on $H^{1+s}$ by interpolation between $L^2$ and $H^2$. The Gaussian absorbs this factor, giving
\[
 J(t)\le C_T\|\langle v\rangle^{-\ell}\sqrt{f_t}\|_{H^{1+s}}^{7/4}.
\]
Thus~\eqref{eq:b-sobolev} gives $\int_0^T J(t)^{8/7}\,\md t\le C_T$, proving~\eqref{eq:b-local}.

\smallskip
\noindent\textbf{The upper bound.}
For $U(v)=e^{-b|v|^2}$ with $2b=a_*$, the half-angle formula gives
\begin{equation}\label{eq:b-barrier}
 \mathcal Q^{[m]}(f_t,U)(v)\le C_T(1+J(t))\,U(v).
\end{equation}
Indeed, $(v-w)\cdot\eta=0$ in~\eqref{eq:b-half} gives $U(v+\eta)/U(v)=U(w+\eta)/U(w)$. Hence
\[
 c_\theta^{-\alpha}\frac{\overline{U(w+\eta)}}{U(w)}-1
 \le C\alpha\theta^2+C_T e^{b|w|^2}\min(1,r^2\theta^2).
\]
Use $c_\theta^{-\alpha}-1\le C\alpha\theta^2$ and $\overline\eta=0$ in Taylor's formula.
After integration the first term costs $C(1+J(t))$ by~\eqref{eq:b-local}.
For the second use $r^\gamma m_s(r)\le C(1+r^{-1})$ and Cauchy--Schwarz with~\eqref{eq:b-hardy} and~\eqref{eq:b-moment}.
Since $b\le b_0$, comparison with the supersolution from~\eqref{eq:b-barrier} gives
\[
 f_t(v)\le C_0\exp\left(C_T\int_0^t(1+J(u))\,\md u\right)U(v)
 \le C_T e^{-b_T|v|^2},\qquad b_T=b ,
\]
by~\eqref{eq:b-local}.
\end{proof}

\subsection{A matrix comparison for the logarithmic derivatives}\label{sec:b-matrix}

The upper bound on \hypertarget{matrix-start}{$\nabla^2u/u$} will itself control $|\nabla\log u|^2$, so one matrix comparison suffices. A slower Gaussian keeps first contact at finite velocity. Its growing coefficient absorbs the mixed terms in \S\ref{sec:b-limit}. For $0<a<\min(1/4,b_T/8)$ put
\[
 M(v)=e^{-a|v|^2},\qquad u=f+\varepsilon_t M,\qquad
 \varepsilon_t=\varepsilon e^{\beta(t-T)},\qquad 0<\varepsilon\le1,\quad\beta>0 .
\]
Write $V=\langle v\rangle$ and $X=A-\log u$. By Lemmas~\ref{lem:b-velocity} and~\ref{lem:b-upper}, one can fix $A$ so that
\[
 2+a|v|^2\le X\le CV^2
\]
independently of $\varepsilon,\beta,n,\gamma,s$. Set $P=\nabla\log u$ and $H=\nabla^2u/u$.

\begin{lemma}\label{lem:b-matrix}
Consider the inequalities
\begin{equation}\label{eq:b-matrix}
-DX\,\mathrm{Id}\le H\le DX\,\mathrm{Id},\qquad D=K(t)^2,\quad K(t)\ge2 .
\end{equation}
Whenever the upper inequality holds at all velocities, $|P|^2\le D Y$ with $Y=X+1/2$.
At a first contact with either bound, say $\varsigma H(v)[e,e]=DX(v)$ for $|e|=1$ and $\varsigma=\pm1$, define
\begin{equation}\label{eq:b-functional}
\mathcal J(B)=\frac{(\varsigma/D)\partial_{ee}B+(1-X)B}{u(v)} .
\end{equation}
Suppose the comparison is initially strict and at every first contact
\begin{equation}\label{eq:b-contact}
\mathcal J(\partial_t u)\le C V^2(1+\log K).
\end{equation}
Then $K'=C_* K(1+\log K)$ with $C_*$ sufficiently large rules out first contact at positive time.
\end{lemma}

The coefficient of $X$ in $|P|^2/D\le X+1/2$ matters. With a larger coefficient, completing the square after~\eqref{eq:b-ratio} could leave a positive term of order $V^2$ in the exponent.

\begin{proof}
For $P(v)\ne0$ take $e=-P(v)/|P(v)|$ and $y(\rho)=u(v+\rho e)/u(v)$.
While $y'<0$, multiplying $y''\le D(X(v)-\log y)y$ by $-2y'$ and integrating gives
\[
 |P(v)|^2-y'(\rho)^2\le 2D\int_{y(\rho)}^1 (X(v)-\log z)z\,\md z\le D Y(v).
\]
If $|P(v)|^2>DY(v)$, then $y'$ stays below a negative constant, contradicting positivity.
At first contact, the left time derivative at fixed $v,e,\varsigma$ satisfies
\[
 0\le\partial_t(\varsigma H[e,e]/D-X)
   =\mathcal J(\partial_t u)-2XK'/K .
\]
Since $X\ge cV^2$, the right side is negative for $2cC_*>C$ by~\eqref{eq:b-contact}.
The choice of $K$ is global since $1+\log K(t)=(1+\log K(0))e^{C_*t}$.
\end{proof}

\noindent\textbf{Decay for fixed approximations.}
On unit balls, interpolation between Lemma~\ref{lem:b-upper} and the eighth derivative bound of Lemma~\ref{lem:b-data} gives $C_{\gamma,s,n,T}e^{-b_T(|v|-1)_+^2/2}$ through order four.
Since $a<b_T/8$,
\begin{equation}\label{eq:b-high}
|\nabla^j f(v)|\le C_n M(v)^3,\qquad 0\le j\le4,\quad t\le T .
\end{equation}
Throughout this comparison $C_n$ may also depend on $\gamma,s,T$.
Interpolation also upgrades $L^1$ continuity to $C^4_{\rm loc}$ continuity.
At fixed $v-w$ both factors translate together. For $j\le2$ each component of $(\nabla_v+\nabla_w)^j f^{\otimes2}$ is symmetric and its velocity Hessian is bounded by $C_n e^{-c(|v|^2+|w|^2)}$ on the collision sphere by~\eqref{eq:b-high}.
The \hyperlink{pair-taylor}{symmetric estimate} of Lemma~\ref{lem:binary-kernel} bounds its \hypertarget{translated-increment}{mean increment} by $C_n r^2 e^{-c(|v|^2+|w|^2)}\sin^2\theta$. Dominated convergence gives $\mathcal Q(f,f)\in C([0,T],C^2_{\rm loc})$, justifying the time derivative at contact.

\smallskip
\noindent\textbf{Two thresholds.}
The angular threshold keeps $X\theta$ bounded. Near $r=0$ one must avoid differentiating $r^\gamma$, but differentiating the partner density instead costs a factor $K$ per derivative. At contact fix
\begin{equation}\label{eq:b-thresholds}
\theta_0=\kappa_0/V^2,\qquad r_0=\kappa_1 V/K,
\end{equation}
with $\kappa_0>0$ and $0<\kappa_1\le1/4$ small. Hold both fixed under differentiation.
Take a smooth $\chi=\chi(r/r_0)\in[0,1]$ equal to one on $r\le r_0$ and zero on $r\ge2r_0$.
In the $\chi$ integral fix $v-w$, so $r^\gamma$ is constant and $KVr\theta\le2\kappa_1\kappa_0$ for $\theta\le\theta_0$.
In the $\psi=1-\chi$ integral fix $w$, using $(V+r)/(Kr)\le C$.
Below $\theta_0$ split after the half-angle substitution in \S\ref{sec:b-small}.

Write $\mathcal Q_<,\mathcal Q_>$ for the restrictions below and above $\theta_0$. Since $\mathcal Q(M,M)=0$,
\[
 \partial_t u=\mathcal Q_>(u,u)+\mathcal Q_<(u,u)
 +\varepsilon_t\big[\beta M-\mathcal Q(M,f)-\mathcal Q(f,M)\big].
\]
In both regions the factor $1-X$ in~\eqref{eq:b-functional} leads to the \hypertarget{ratio-maximum}{same maximization over a density ratio},
\[
 \sup_{R>0}R(B+\ell-B\log R)=B e^{\ell/B},\qquad B>0,\quad \text{at }R=e^{\ell/B} .
\]
In Lemma~\ref{lem:b-large} $B=1$. In Lemma~\ref{lem:b-small} its linear variation averages to zero.

\subsection{Deflections above the threshold}\label{sec:b-large}

Above $\theta_0$, separate estimates of gain and loss give a bound independent of $K$.

\begin{lemma}\label{lem:b-large}
One can fix $\kappa_1$ in~\eqref{eq:b-thresholds} so that, for every fixed $0<\kappa_0\le1$, at first contact in Lemma~\ref{lem:b-matrix},
\[
 \mathcal J(\mathcal Q_>(u,u))\le C_{\kappa_0}V^2
\]
uniformly in $n,\varepsilon,\beta,\gamma,s$ and $K\ge2$.
\end{lemma}

The difficulty is to keep decay in the partner velocity $w$ after dividing by $u(v)$.

\begin{proof}
All integrand bounds are relative to $r^\gamma\,\md w\,\md\lambda$ and uniform azimuth.
Put $R=u(p)u(q)/u(v)$ for $p=v'$, $q=w'$. A dot denotes differentiation along $v+te$ at zero.
For $r\ge r_0$ fix $w$ and parallel transport $\tau$ along the incoming directions, preserving uniform azimuth.
With $d_\theta=\sin(\theta/2)$, $p=v-d_\theta^2(v-w)+c_\theta d_\theta r\tau$ and $q=v+w-p$, one has
\begin{equation}\label{eq:b-geometry}
|\dot p|\le c_\theta,\quad |\dot q|\le d_\theta,\qquad
|\ddot p|+|\ddot q|\le C\theta/r .
\end{equation}
Indeed, $\dot\tau=-(e\cdot\tau)\omega/r$, so $\partial_e(r\tau)=(e\cdot\omega)\tau-(e\cdot\tau)\omega$ is orthogonal to $e$ and has length at most one.
Another derivative costs $C/r$ since $|\dot\omega|+|\dot\tau|\le2/r$.

For $r\ge2r_0$, derivatives of $r^\gamma$ and the accelerations in~\eqref{eq:b-geometry} contribute at most
\[
 C[R+u(w)]\left(\frac{V+r}{Kr}+\frac1{K^2r^2}\right)\le C[R+u(w)] .
\]
The $O(u(w))$ error already has Gaussian decay. In~\eqref{eq:b-functional} the loss with both derivatives on $u(v)$ combines with the zeroth-order term to give $-[X+(1-X)]u(w)=-u(w)$.
For the gain, use~\eqref{eq:b-matrix} on pure derivatives and $|P|^2\le DY$ on the mixed derivative.
The definition of $X$ gives
\begin{equation}\label{eq:b-ratio}
X(p)+X(q)-X(v)=A-\log R .
\end{equation}
Including the $CR$ error thus gives
\[
\begin{aligned}
&R\big[C-X+c_\theta^2 X(p)+d_\theta^2 X(q)
 +2c_\theta d_\theta\sqrt{Y(p)Y(q)}\big]\\
&\qquad= R\big[C+A+\tfrac12-\log R-(d_\theta\sqrt{Y(p)}-c_\theta\sqrt{Y(q)})^2\big].
\end{aligned}
\]
For $|w|\le C_2 V$ one has $r+\langle p\rangle\le CV$ and $|q-w|\le d_\theta r$.
Hence $c_\theta\sqrt{Y(q)}-d_\theta\sqrt{Y(p)}\ge c|w|-C\theta V$ since $Y(y)\asymp\langle y\rangle^2$ and $c_\theta\ge1/\sqrt2$.
The \hyperlink{ratio-maximum}{maximum over $R$} with $B=1$ bounds the integrand from above by
\begin{equation}\label{eq:b-large}
 C\exp\big[-c(|w|-C\theta V)_+^2\big].
\end{equation}
For $|w|>C_2V$ with $C_2$ large, energy conservation and the Gaussian bounds give $R\le Ce^{-c|w|^2}$. Then $R(C-\log R)\le C'\sqrt R$ gives~\eqref{eq:b-large} as well.

\smallskip
\noindent\textbf{Nearby velocities.} The bound~\eqref{eq:b-large} also holds for $r\le2r_0$.
Here $\langle p\rangle\asymp\langle q\rangle\asymp\langle w\rangle\asymp V$.
Integrating $P$ from $v$ to $p$ gives $u(p)/u(v)\le e^{CKVr}$, so $R+u(w)\le Ce^{-cV^2}$ for $\kappa_1$ small since $KVr\le2\kappa_1V^2$.
At fixed $v-w$, both outgoing velocities translate with $v$.
Thus~\eqref{eq:b-matrix} bounds the $\chi$ integrand by $CV^2e^{-cV^2}$ in absolute value.
The same holds for $\psi$ by~\eqref{eq:b-geometry} since $|\partial_e^j(\psi r^\gamma)|\le Cr^{\gamma-j}$ for $j\le2$ and $Kr\ge\kappa_1V$ on its support.

\smallskip
\noindent\textbf{Integration.}
For $r\ge V/2$ the weighted $w$ integral of~\eqref{eq:b-large} is at most $CV^\gamma(1+\theta^3 V^3)$.
Since $\int_{\theta_0}^{\pi/2}\md\lambda\le C\delta V^{4s}$ and $\int\theta^3\,\md\lambda\le C\delta$, angular integration gives $C\delta(V^{\gamma+4s}+V^\alpha)\le CV^2$.
For $r<V/2$, $|w|\ge|v|-V/2$ gives Gaussian decay in $V$ below a fixed small angle. The remaining angles have mass $O(\delta)$.
The contribution is at most $C(\delta/\alpha)V^\alpha(e^{-cV^2}V^{4s}+1)$ since $\int_{r<V/2}r^\gamma\,\md w=4\pi(V/2)^\alpha/\alpha$.
Since $2\delta\le\alpha\le2$, both regions contribute at most $CV^2$.
\end{proof}

\subsection{Deflections below the threshold}\label{sec:b-small}

Below $\theta_0$ the angular mass is infinite. The estimate must preserve cancellation at $\theta=0$ through two differentiations.

\begin{lemma}\label{lem:b-small}
At contact in Lemma~\ref{lem:b-matrix}, fix $\kappa_1$ as in Lemma~\ref{lem:b-large} and $\kappa_0$ sufficiently small.
Then $\mathcal J(\mathcal Q_<(u,u))\le CV^2(1+\log K)$ uniformly in $n,\varepsilon,\beta,\gamma,s$ and $K\ge2$.
\end{lemma}

Estimating the mixed terms separately would leave a factor $\theta$ against an angular density of order $\theta^{-1-2s}$, which is not integrable even at $s=1/2$.
The proof brings all Hessians to the same shifted point. The mixed terms then change just one argument of the Hessian by a vector of zero azimuthal mean.

\begin{proof}
With $r=|v-w|$ and $\eta=r\tan(\theta/2)\tau$, the half-angle formula gives
\begin{equation}\label{eq:b-small}
\begin{aligned}
\mathcal Q_<(u,u)&=u(v)B_0(v)+
\int u(w)r^\gamma\int_0^{\theta_0}
c_\theta^{-\alpha}\overline{[u(v+\eta)-u(v)]}\,\md \lambda\,\md w,\\
B_0(v)&=\int_0^{\theta_0}(c_\theta^{-\alpha}-1)\md \lambda
\int r^\gamma u(w)\,\md w .
\end{aligned}
\end{equation}
The angular factor in $B_0$ is $O(\alpha)$, canceling the local radial factor $1/\alpha$.
At fixed $v-w$, derivatives fall on $u(w)$, with $|\nabla^j u(w)|\le CK^j\langle w\rangle^j M(w)$ for $j\le2$ by~\eqref{eq:b-matrix}.
Thus $|\nabla^j B_0|\le CK^j$ and cancellation of $\partial_{ee}u(v)$ gives
\[
\mathcal J(u B_0)
=B_0+\frac{\varsigma}{D}
 \big[2(P(v)\cdot e)\partial_e B_0+\partial_{ee}B_0\big]\le C(1+V).
\]

\smallskip
\noindent\textbf{Bringing the Hessians to the same point.}
Set $z=\tan(\theta/2)$, $z_0=\tan(\theta_0/2)$ and $k(z)\,\md z=c_\theta^{-\alpha}\md\lambda$.
Integrating along the displacement $\eta$ will give the weights
\begin{equation}\label{eq:b-rate}
 \ell_i(z)=\frac1{k(z)}\int_z^{z_0} t^i k(t)\,\md t,\quad i=0,1,\qquad
 \ell_0\le Cz,\quad z\ell_0\le\ell_1\le z_0\ell_0 .
\end{equation}
Indeed $k(z)\asymp\delta z^{-1-2s}$ gives $k(t)/k(z)\le C(z/t)^2$ for $t\ge z$. Tonelli gives $\int_0^{z_0} k\ell_1\,\md z=\int_0^{z_0}z^2 k\,\md z<\infty$.

In~\eqref{eq:b-small} split $W=r^\gamma u(w)$ into $m=\chi W,\psi W$ as in~\eqref{eq:b-thresholds}.
At fixed $z$ put
\begin{equation}\label{eq:b-shift}
 \xi=r\tau,\qquad x=v+z\xi,\qquad
 |\dot\xi|+r|\ddot\xi|\le C,\qquad
 \overline{\xi}=\overline{\dot\xi}=\overline{\ddot\xi}=0 .
\end{equation}
Dots denote derivatives along $e$. For $\chi W$ both derivatives of $\xi$ vanish since $v-w$ is fixed.
For $\psi W$ use the parallel transport in~\eqref{eq:b-geometry} at fixed $w$.
The product rule gives
\begin{equation}\label{eq:b-product}
\begin{aligned}
 \partial_{ee}\{m[u(x)-u(v)]\}
 &=m\{\nabla^2 u(x)[e+z\dot\xi,e+z\dot\xi]-\partial_{ee}u(v)\}\\
 &\quad+2\dot m[\partial_e u(x)-\partial_e u(v)]
       +\ddot m[u(x)-u(v)]\\
 &\quad+z(2\dot m\dot\xi+m\ddot\xi)\cdot\nabla u(x).
\end{aligned}
\end{equation}
For the smooth approximants, Taylor expansion after averaging bounds the integrand and its first two derivatives locally in $v$ by $C r^{\gamma+2}e^{-c|w|^2}z^2$.
Here $C$ may depend on $r_0$ and the first four derivative bounds in~\eqref{eq:b-high}, since only the fixed-$w$ derivatives cost inverse powers of $r$.

The first line of~\eqref{eq:b-product} already contains $\nabla^2u(x)$. For the other two put $\bm b=2\dot m\dot\xi+m\ddot\xi$. Average in azimuth first. Since $\overline\xi=\overline{\bm b}=0$, the constant terms in $\nabla^2u(x)[e,\xi]$ and $\bm b\cdot\nabla u(x)$ cancel, leaving $O(z)$ as $z\downarrow0$. Taylor's formula along $x=v+z\xi$ and Fubini now give, on $(0,z_0)$,
\[
\begin{aligned}
 \int k\,\overline{\partial_e u(x)-\partial_e u(v)}\,\md z
 &=\int k\ell_0\,\overline{\nabla^2u(x)[e,\xi]}\,\md z,\\
 \int k\,\overline{u(x)-u(v)}\,\md z
 &=\int k(\ell_1-z\ell_0)\,\overline{\nabla^2u(x)[\xi,\xi]}\,\md z,\\
 \int zk\,\overline{\bm b\cdot\nabla u(x)}\,\md z
 &=\int k\ell_1\,\overline{\nabla^2u(x)[\bm b,\xi]}\,\md z .
\end{aligned}
\]
After averaging, the first integrand on the right is $O(kz^2)$ by~\eqref{eq:b-rate}, and the other two are $O(k\ell_1)$.
Only now return both radial pieces to $w,\tau$ and add them. Undifferentiated weights sum to $W$. The dots still denote derivatives at fixed $v-w$ for $\chi W$ and at fixed $w$ for $\psi W$.
Write $Z=\varsigma H/D$ and $R=u(x)/u(v)$. At contact $Z(v)[e,e]=X$, so the unshifted terms in~\eqref{eq:b-functional} sum to $-X-(1-X)=-1$.
\begin{equation}\label{eq:b-quadratic}
\begin{aligned}
 &\mathcal J(\mathcal Q_<(u,u)-uB_0)\\
 &\quad=\int W\int_0^{z_0} k\,\overline{
 R\{1-X+Z(x)[e,e]+2Z(x)[e,\zeta]+E\}-1}\,\md z\,\md w ,
\end{aligned}
\end{equation}
where, summing over $m=\chi W,\psi W$,
\[
\begin{aligned}
 W\zeta &=\sum_m (zm\dot\xi+\ell_0\dot m\,\xi),\\
 WE&=\sum_m\big\{z^2 m Z(x)[\dot\xi,\dot\xi]
       +\ell_1 Z(x)[2\dot m\dot\xi+m\ddot\xi,\xi]
       +(\ell_1-z\ell_0)\ddot m\,Z(x)[\xi,\xi]\big\}.
\end{aligned}
\]

\smallskip
\noindent\textbf{One comparison for both radial regions.}
For $j=1,2$ one has $r^j|\partial_e^j(\psi W)|\le CW$ at fixed $w$ and $|\partial_e^j(\chi W)|\le C(KV)^jW$ at fixed $v-w$ by~\eqref{eq:b-matrix}.
Consequently, with $L=\mathbf1_{\{r\ge r_0\}}+KVr\,\mathbf1_{\{r\le2r_0\}}$,~\eqref{eq:b-rate} and~\eqref{eq:b-shift} give
\begin{equation}\label{eq:b-exp}
 \overline\zeta=0,\qquad |\zeta|\le CLz,\qquad
 |E|\le C X(x)L^2(z^2+\ell_1).
\end{equation}
In~\eqref{eq:b-quadratic} the Hessian terms combine into $Z(x)[e,e+2\zeta]$. To retain the sign of $e\cdot\zeta$ under averaging, use $2|e+2\zeta|\le 1+|e+2\zeta|^2$. Since $\|Z(x)\|\le X(x)$,
\begin{equation}\label{eq:b-deficit}
 Z(x)[e,e+2\zeta]+E\le B X(x),\qquad
 B=\frac{1+|e+2\zeta|^2}{2}+CL^2(z^2+\ell_1).
\end{equation}
Thus $B\ge1/2$ and $B-1=2e\cdot\zeta+O(L^2(z^2+\ell_1))$. Since $\ell_1\le C z_0z$ by~\eqref{eq:b-rate} and $Lz_0\le C\kappa_0(1+\kappa_1)$,~\eqref{eq:b-exp} gives $|B-1|\le CLz$.
Now $X(x)=X-\log R$, so the \hyperlink{ratio-maximum}{maximum over $R$} with $\ell=(X-1)(B-1)$ gives
\begin{equation}\label{eq:b-integrate}
 R[1-X+B(X-\log R)]-1
 \le B e^{(X-1)(1-1/B)}-1\le e^{X(B-1)}-1 .
\end{equation}
The last step uses $\log B\le B-1$, $1-1/B\le B-1$ and $X\ge1$.
In the linear term of the exponential, $2X e\cdot\zeta$ averages to zero. Thus~\eqref{eq:b-deficit}--\eqref{eq:b-integrate} bound the average in~\eqref{eq:b-quadratic} by
\begin{equation}\label{eq:b-coeff}
 X\overline{B-1}+CX^2\overline{(B-1)^2}e^{CXLz_0}
 \le CX^2 L^2(z^2+\ell_1)e^{CXLz_0}.
\end{equation}

\smallskip
\noindent\textbf{Integration.} The two angular weights have equal integrals by~\eqref{eq:b-rate}. Since $\delta=1-s$,
\begin{equation}\label{eq:b-segment}
 \int_0^{z_0} k(z)(z^2+\ell_1)\,\md z
 =2\int_0^{z_0} k(z)z^2\,\md z
 \le C\delta\int_0^{z_0}z^{1-2s}\,\md z\le C V^{-4(1-s)} .
\end{equation}
For $r\ge V/2$, $L=1$ and $Xz_0\le C$, so the integral of $WL^2e^{CXLz_0}$ in $w$ is at most $CV^\gamma$ there.
For $r<V/2$, $XLz_0\le C\kappa_0(1+\kappa_1 V^2)$, so the Gaussian bound gives $u(w)e^{CXLz_0}\le Ce^{-cV^2}$ for small $\kappa_0$.
Set $t=r/V$ and use $t^{\gamma+2}\le t^{-1}$ to obtain
\begin{equation}\label{eq:b-error}
\begin{aligned}
 \int_{r<V/2} WL^2e^{CXLz_0}\,\md w
 &\le Ce^{-cV^2}V^\alpha
 \left(\int_{\kappa_1/K}^{1/2}\frac{\md t}{t}
       +K^2V^4\int_0^{2\kappa_1/K}t\,\md t\right)\\
 &\le Ce^{-c'V^2}(1+\log K).
\end{aligned}
\end{equation}
The choice $r_0=\kappa_1 V/K$ cancels the factor $K^2$ in the second integral. Only $[r_0,V/2]$ costs a logarithm.
By~\eqref{eq:b-coeff} and~\eqref{eq:b-segment}, the radial bounds acquire a factor $X^2 V^{-4(1-s)}\le CV^{4s}$. Since $\gamma+4s\le2$, the outer region costs $CV^2$ and~\eqref{eq:b-error} costs $C(1+\log K)$. Adding the $B_0$ term proves the lemma.
\end{proof}

\subsection[Proof of Proposition~\ref*{prop:reference} for the Boltzmann equation]{Proof of Proposition~\ref{prop:reference} for the Boltzmann equation}\label{sec:b-limit}

It remains to verify~\eqref{eq:b-contact} for the perturbed equation and remove the two approximations. Only the growth rate $\beta$ of the Gaussian perturbation will depend on the higher derivatives of $f=f^n$.

\smallskip
\noindent\textbf{The mixed terms.}
Since $X\ge2+a|v|^2$, $D\ge4$ and $a<1/4$, the functional in~\eqref{eq:b-functional} satisfies
\begin{equation}\label{eq:b-weighted}
 \mathcal J(M)
 \le \frac{M}{u}\left(1-X+\frac{2a+4a^2|v|^2}{D}\right)
 \le -cV^2\frac{M}{u}.
\end{equation}
For $p=f/M$, conservation of $M(v)M(w)$ on each collision sphere gives
\begin{equation}\label{eq:b-mixed}
 B(v):=\frac{\mathcal Q(M,f)+\mathcal Q(f,M)}{M(v)}
 =\int M(w)\,\mathcal L[p(v)+p(w)]\,\md w .
\end{equation}
By~\eqref{eq:b-high}, $\|p\|_{C_b^4}\le C_n$. For $q=\nabla^j p$, $j\le2$, boundedness and Lemma~\ref{lem:binary-kernel} give
\[
 |(\mathcal C_\theta-\mathrm{Id})[q(v)+q(w)]|\le C_n\min(1,r^2\sin^2\theta).
\]
At fixed $v-w$, $|\nabla^j M(w)|\le Ce^{-c|w|^2}$ and~\eqref{eq:angular-moment} with $k=r$ justify differentiation in~\eqref{eq:b-mixed} and give
\[
 |\nabla^j B(v)|\le C_n\int e^{-c|w|^2}(1+r^{-1})\,\md w\le C_n,
 \qquad 0\le j\le2 .
\]
Hence $|\mathcal J(MB)|\le C_n V^2 M/u$. By~\eqref{eq:b-weighted}, choosing $\beta\ge C_n/c$ gives
\[
 \mathcal J\big(\varepsilon_t M(\beta-B)\big)
 \le \varepsilon_t(C_n-c\beta)V^2M/u\le0 .
\]
Lemmas~\ref{lem:b-large} and~\ref{lem:b-small} now give~\eqref{eq:b-contact} independently of $\beta$.

\smallskip
\noindent\textbf{Excluding first contact.}
Fix $a,A$ as in \S\ref{sec:b-matrix}, then $\kappa_1$ and $\kappa_0$ in that order in~\eqref{eq:b-thresholds}.
Initially $H$ is a convex combination of $\nabla^2 f_0^n/f_0^n$ and $\nabla^2 M/M$, both $O(V^2)$. Choose $K(0)$ large enough for strict comparison and $C_*$ as in Lemma~\ref{lem:b-matrix}, independently of $n,\gamma,s,\varepsilon,\beta$.
Choose $\beta$ as above. For fixed $n,\gamma,s,\varepsilon,\beta$, $\inf_{t\le T}\varepsilon_t>0$, so~\eqref{eq:b-high} gives, uniformly in time as $|v|\to\infty$,
\[
 X=a|v|^2+O(1),\qquad H=4a^2 v\otimes v+O(1),\qquad
 \|H\|/X\to4a<K(0)^2 .
\]
Continuity into $C^2_{\rm loc}$ and compactness of the unit sphere would therefore give a first contact at finite velocity and positive time, which Lemma~\ref{lem:b-matrix} excludes.
Let $\varepsilon\downarrow0$ in~\eqref{eq:b-matrix}. The gradient bound and $\nabla^2\log f^n=H-P\otimes P$ at $\varepsilon=0$ give~\eqref{eq:reference-bounds} for $f^n$.

\smallskip
\noindent\textbf{Return to the initial density.}
Take any solution $f$ in the class of \S\ref{sec:reference-solutions}. Lemma~\ref{lem:b-data} supplies one. On $[\tau,T]$ the polynomial bounds justify both cutoff limits in \S\ref{sec:b-comparison}. In~\eqref{eq:b-stability} take $u=f$ and $p=f^n$. Only $f^n$ enters the constant, with a common $B$ down to zero. Letting $\tau\downarrow0$ gives
\[
 \sup_{t\le T}\|f_t-f_t^n\|_1
 \le e^{C_T T}\|f_0-f_0^n\|_1\longrightarrow0 .
\]
This proves uniqueness. At each $t$, the Gaussian bounds and $|\nabla^j f_t^n|\le C_T\langle v\rangle^j f_t^n$ for $j=1,2$ pass to the limit in distributions, componentwise. Continuity and positivity give~\eqref{eq:reference-bounds} pointwise.

The uniform Lipschitz bound upgrades the $L^1$ trace to uniform convergence at zero. By~\eqref{eq:reference-bounds}, the \hyperlink{translated-increment}{mean increment estimate} in \S\ref{sec:b-matrix} at $j=0$ now holds for $f_t^{\otimes2}$ with constants independent of the kernel. Since $r^{\gamma+2}\le r^{-1}+r$, integration gives the \hypertarget{absolute-increment}{uniform time bound} $|\partial_t f_t(v)|\le C_Te^{-c_T|v|^2}$ for $t>0$. Writing $w=v-z$, dominated convergence in $(z,\theta)$ gives $\mathcal Q(f_t,f_t)\to\mathcal Q(f_0,f_0)$ locally uniformly, hence the right derivative at zero. This proves the Boltzmann part of Proposition~\ref{prop:reference}.\hfill$\square$

\bibliographystyle{amsalpha}
\bibliography{CBK}

\newcommand{\etalchar}[1]{$^{#1}$}
\providecommand{\bysame}{\leavevmode\hbox to3em{\hrulefill}\thinspace}
\providecommand{\MR}{\relax\ifhmode\unskip\space\fi MR }
\providecommand{\MRhref}[2]{%
  \href{http://www.ams.org/mathscinet-getitem?mr=#1}{#2}
}
\providecommand{\href}[2]{#2}
\begin{thebibliography}{DLXY25}

\bibitem[BN00]{BN}
A.~V. Bobylev and K.~Nanbu, \emph{Theory of collision algorithms for gases and
  plasmas based on the {Boltzmann} equation and the {Landau--Fokker--Planck}
  equation}, Physical Review E \textbf{61} (2000), no.~4, 4576--4586,
  \href{https://doi.org/10.1103/PhysRevE.61.4576}{doi:10.1103/PhysRevE.61.4576}.

\bibitem[Bol72]{Boltzmann1872}
Ludwig Boltzmann, \emph{{Weitere Studien {\"u}ber das W{\"a}rmegleichgewicht
  unter Gasmolek{\"u}len}}, Sitzungsberichte der Kaiserlichen Akademie der
  Wissenschaften in Wien, Mathematisch-Naturwissenschaftliche Classe
  \textbf{66} (1872), 275--370, Reprinted in
  \href{https://doi.org/10.1017/CBO9781139381420.023}{\emph{Wissenschaftliche
  Abhandlungen}}, vol.~I, pp.~316--402.

\bibitem[Car15]{Carrapatoso}
Kleber Carrapatoso, \emph{Quantitative and qualitative {Kac}'s chaos on the
  {Boltzmann}'s sphere}, Annales de l'Institut Henri Poincar{\'e},
  Probabilit{\'e}s et Statistiques \textbf{51} (2015), no.~3, 993--1039,
  \href{https://doi.org/10.1214/14-AIHP612}{doi:10.1214/14-AIHP612}.

\bibitem[CCL{\etalchar{+}}10]{CCLRV}
Eric~A. Carlen, Maria~C. Carvalho, Jonathan {Le Roux}, Michael Loss, and
  C{\'e}dric Villani, \emph{Entropy and chaos in the {Kac} model}, Kinetic and
  Related Models \textbf{3} (2010), 85--122,
  \href{https://doi.org/10.3934/krm.2010.3.85}{doi:10.3934/krm.2010.3.85}.

\bibitem[CF18]{CF}
Roberto Cortez and Joaqu{\'i}n Fontbona, \emph{Quantitative uniform propagation
  of chaos for {Maxwell} molecules}, Communications in Mathematical Physics
  \textbf{357} (2018), no.~3, 913--941,
  \href{https://doi.org/10.1007/s00220-018-3101-4}{doi:10.1007/s00220-018-3101-4}.

\bibitem[CG27]{CG}
Jos{\'e}~Antonio Carrillo and Shuchen Guo, \emph{From {Fisher} information
  decay for the {Kac} model to the {Landau--Coulomb} hierarchy}, Advances in
  Mathematics \textbf{510} (2027), 111462,
  \href{https://doi.org/10.1016/j.aim.2026.111462}{doi:10.1016/j.aim.2026.111462},
  \href{https://arxiv.org/abs/2502.18606}{arXiv:2502.18606}.

\bibitem[CHL26]{CHL}
Jos{\'e}~Antonio Carrillo, Ruizhi Huang, and Lei Li, \emph{Quantitative
  convergence of the spherical {Brownian} motion collisional particle system
  for the {Maxwellian} {Landau} equation}, 2026,
  \href{https://arxiv.org/abs/2611.28663}{arXiv:2611.28663}.

\bibitem[DCP10]{DCP}
Giacomo Dimarco, Russell Caflisch, and Lorenzo Pareschi, \emph{Direct
  simulation {Monte Carlo} schemes for {Coulomb} interactions in plasmas},
  Communications in Applied and Industrial Mathematics \textbf{1} (2010),
  no.~1, 72--91, doi:10.1685/2010CAIM498,
  \href{https://arxiv.org/abs/1010.0108}{arXiv:1010.0108}.

\bibitem[DHM24]{DHM}
Yu~Deng, Zaher Hani, and Xiao Ma, \emph{Long time derivation of the {Boltzmann}
  equation from hard sphere dynamics}, 2024,
  \href{https://arxiv.org/abs/2408.07818}{arXiv:2408.07818}, to appear in the
  \href{https://annals.math.princeton.edu/articles/22284}{\emph{Annals of
  Mathematics}}.

\bibitem[DJW26]{DJW}
Yu~Deng, Ning Jiang, and Yulong Wu, \emph{Long time derivation of the
  {Boltzmann} equation from dynamics of short-range potentials}, 2026,
  \href{https://arxiv.org/abs/2611.20208}{arXiv:2611.20208}.

\bibitem[DL24]{DL}
Kai Du and Lei Li, \emph{A collision-oriented interacting particle system for
  {Landau}-type equations and the molecular chaos}, 2024,
  \href{https://arxiv.org/abs/2408.16252v1}{arXiv:2408.16252v1}.

\bibitem[DLXY25]{DLXY}
Kai Du, Lei Li, Yongle Xie, and Yang Yu, \emph{A structure-preserving
  collisional particle method for the {Landau} kinetic equation}, Journal of
  Computational Physics \textbf{543} (2025), 114387,
  \href{https://doi.org/10.1016/j.jcp.2025.114387}{doi:10.1016/j.jcp.2025.114387}.

\bibitem[Du25]{DuMBC}
Kai Du, \emph{Propagation of chaos for the {Landau} equation via microcanonical
  binary collisions}, 2025,
  \href{https://arxiv.org/abs/2511.09035v4}{arXiv:2511.09035v4}.

\bibitem[Du26]{Du}
\bysame, \emph{Quantitative propagation of chaos for the {Landau} equation via
  microcanonical binary collisions}, 2026,
  \href{https://arxiv.org/abs/2612.19521}{arXiv:2612.19521}.

\bibitem[FG09]{FG}
Nicolas Fournier and H{\'e}l{\`e}ne Gu{\'e}rin, \emph{Well-posedness of the
  spatially homogeneous {Landau} equation for soft potentials}, Journal of
  Functional Analysis \textbf{256} (2009), 2542--2560,
  \href{https://doi.org/10.1016/j.jfa.2008.11.008}{doi:10.1016/j.jfa.2008.11.008},
  \href{https://arxiv.org/abs/0806.3379}{arXiv:0806.3379}.

\bibitem[FLW26]{FLW}
Xuanrui Feng, Chenguang Liu, and Zhenfu Wang, \emph{Uniform-in-time relative
  entropy estimates for {Kac}'s approximation of the {Landau} equation}, 2026,
  \href{https://arxiv.org/abs/2608.29815}{arXiv:2608.29815}.

\bibitem[FM25]{FM}
Nicolas Fournier and St{\'e}phane Mischler, \emph{Propagation of chaos for the
  homogeneous {Boltzmann} equation with moderately soft potentials}, 2025,
  \href{https://arxiv.org/abs/2512.24065}{arXiv:2512.24065}.

\bibitem[FOT10]{FOT}
Masatoshi Fukushima, Yoichi Oshima, and Masayoshi Takeda, \emph{{Dirichlet}
  forms and symmetric {Markov} processes}, second revised and extended ed., De
  Gruyter Studies in Mathematics, vol.~19, De Gruyter, Berlin, 2010,
  \href{https://doi.org/10.1515/9783110218091}{doi:10.1515/9783110218091}.

\bibitem[Fou10]{FournierCoulomb}
Nicolas Fournier, \emph{Uniqueness of bounded solutions for the homogeneous
  {Landau} equation with a {Coulomb} potential}, Communications in Mathematical
  Physics \textbf{299} (2010), 765--782,
  \href{https://doi.org/10.1007/s00220-010-1113-9}{doi:10.1007/s00220-010-1113-9},
  \href{https://arxiv.org/abs/0909.0647}{arXiv:0909.0647}.

\bibitem[FW26a]{FWKac}
Xuanrui Feng and Zhenfu Wang, \emph{{Kac}'s program for the {Landau} equation},
  Archive for Rational Mechanics and Analysis \textbf{250} (2026), 72,
  \href{https://doi.org/10.1007/s00205-026-02230-3}{doi:10.1007/s00205-026-02230-3}.

\bibitem[FW26b]{FW}
\bysame, \emph{Quantitative {Kac}'s particle approximation for the {Landau}
  equation with {Coulomb} interactions}, 2026,
  \href{https://arxiv.org/abs/2612.05077}{arXiv:2612.05077}.

\bibitem[GHS26]{GHS}
William Golding, Christopher Henderson, and Luis Silvestre, \emph{Pointwise
  bounds and obstructions to blowup for the {Landau} and {Boltzmann}
  equations}, 2026, \href{https://arxiv.org/abs/2605.20426}{arXiv:2605.20426}.

\bibitem[God13]{Godinho}
David Godinho, \emph{Asymptotic of grazing collisions for the spatially
  homogeneous {Boltzmann} equation for soft and {Coulomb} potentials},
  Stochastic Processes and their Applications \textbf{123} (2013), 3987--4039,
  \href{https://doi.org/10.1016/j.spa.2013.06.005}{doi:10.1016/j.spa.2013.06.005}.

\bibitem[GS25]{GS}
Nestor Guillen and Luis Silvestre, \emph{The {Landau} equation does not blow
  up}, Acta Mathematica \textbf{234} (2025), no.~2, 315--375,
  \href{https://doi.org/10.4310/ACTA.2025.v234.n2.a2}{doi:10.4310/ACTA.2025.v234.n2.a2},
  \href{https://arxiv.org/abs/2311.09420v2}{arXiv:2311.09420v2}.

\bibitem[Hey22]{Heydecker}
Daniel Heydecker, \emph{{Kac}'s process with hard potentials and a moderate
  angular singularity}, Archive for Rational Mechanics and Analysis
  \textbf{244} (2022), 699--759,
  \href{https://doi.org/10.1007/s00205-022-01767-3}{doi:10.1007/s00205-022-01767-3}.

\bibitem[HST20a]{HST}
Christopher Henderson, Stanley Snelson, and Andrei Tarfulea, \emph{Local
  well-posedness of the {Boltzmann} equation with polynomially decaying initial
  data}, Kinetic and Related Models \textbf{13} (2020), no.~4, 837--867,
  \href{https://doi.org/10.3934/krm.2020029}{doi:10.3934/krm.2020029},
  \href{https://arxiv.org/abs/1910.07138v3}{arXiv:1910.07138v3}.

\bibitem[HST20b]{HSTlower}
\bysame, \emph{Self-generating lower bounds and continuation for the
  {Boltzmann} equation}, Calculus of Variations and Partial Differential
  Equations \textbf{59} (2020), no.~6, Article 191,
  \href{https://doi.org/10.1007/s00526-020-01856-9}{doi:10.1007/s00526-020-01856-9}.

\bibitem[HST25a]{HSTrough}
\bysame, \emph{Classical solutions of the {Boltzmann} equation with irregular
  initial data}, Ann. Sci. {\'E}c. Norm. Sup{\'e}r. (4) \textbf{58} (2025),
  no.~1, 107--201,
  \href{https://doi.org/10.24033/asens.2603}{doi:10.24033/asens.2603},
  \href{https://arxiv.org/abs/2207.03497v2}{arXiv:2207.03497v2}.

\bibitem[HST25b]{HSTc}
\bysame, \emph{Decay estimates and continuation for the non-cutoff {Boltzmann}
  equation}, Mathematische Annalen \textbf{392} (2025), no.~4, 4739--4771,
  \href{https://doi.org/10.1007/s00208-025-03207-5}{doi:10.1007/s00208-025-03207-5},
  \href{https://arxiv.org/abs/2311.02235v1}{arXiv:2311.02235v1}.

\bibitem[IMS20]{IMS}
Cyril Imbert, Cl{\'e}ment Mouhot, and Luis Silvestre, \emph{Gaussian lower
  bounds for the {Boltzmann} equation without cutoff}, SIAM Journal on
  Mathematical Analysis \textbf{52} (2020), no.~3, 2930--2944,
  \href{https://doi.org/10.1137/19M1252375}{doi:10.1137/19M1252375}.

\bibitem[ISV26]{ISV}
Cyril Imbert, Luis Silvestre, and C{\'e}dric Villani, \emph{On the monotonicity
  of the {Fisher} information for the {Boltzmann} equation}, Inventiones
  Mathematicae \textbf{243} (2026), 127--179,
  \href{https://doi.org/10.1007/s00222-025-01376-3}{doi:10.1007/s00222-025-01376-3},
  \href{https://arxiv.org/abs/2409.01183v1}{arXiv:2409.01183v1}.

\bibitem[Ji26]{Ji}
Sehyun Ji, \emph{Bounds for the optimal constant of the {Bakry--{\'E}mery}
  {$\Gamma_2$} criterion inequality on {$\mathbb{R}P^{d-1}$}}, Indiana
  University Mathematics Journal \textbf{75} (2026), no.~6, 1883--1905,
  \href{https://doi.org/10.1512/iumj.2026.75.250224}{doi:10.1512/iumj.2026.75.250224},
  \href{https://arxiv.org/abs/2408.13954v1}{arXiv:2408.13954v1}.

\bibitem[JKNV23]{JKNV}
Jin~Woo Jang, Bernhard Kepka, Alessia Nota, and Juan J.~L. Vel{\'a}zquez,
  \emph{Vanishing angular singularity limit to the hard-sphere {Boltzmann}
  equation}, J. Stat. Phys. \textbf{190} (2023), 77,
  \href{https://doi.org/10.1007/s10955-023-03089-4}{doi:10.1007/s10955-023-03089-4},
  \href{https://arxiv.org/abs/2209.14075v1}{arXiv:2209.14075v1}.

\bibitem[JW18]{JW}
Pierre-Emmanuel Jabin and Zhenfu Wang, \emph{Quantitative estimates of
  propagation of chaos for stochastic systems with {$W^{-1,\infty}$} kernels},
  Inventiones Mathematicae \textbf{214} (2018), 523--591,
  \href{https://doi.org/10.1007/s00222-018-0808-y}{doi:10.1007/s00222-018-0808-y}.

\bibitem[Kac56]{Kac1956}
Mark Kac, \emph{Foundations of kinetic theory}, Proceedings of the Third
  Berkeley Symposium on Mathematical Statistics and Probability, 1954--1955
  (Jerzy Neyman, ed.), vol. III, University of California Press, Berkeley and
  Los Angeles, 1956,
  \href{https://digicoll.lib.berkeley.edu/record/112857}{Berkeley Library},
  pp.~171--197.

\bibitem[Lan75]{Lanford1975}
Oscar~E. Lanford, III, \emph{Time evolution of large classical systems},
  Dynamical Systems, Theory and Applications (J{\"u}rgen Moser, ed.), Lecture
  Notes in Physics, vol.~38, Springer, Berlin, 1975,
  \href{https://doi.org/10.1007/3-540-07171-7_1}{doi:10.1007/3-540-07171-7\_1},
  pp.~1--111.

\bibitem[LB26]{LeBihan}
Corentin Le~Bihan, \emph{Long-time validity of the linearized {Boltzmann}
  uncut-off and the linearized {Landau} equations from the {Newton} law},
  Communications on Pure and Applied Mathematics \textbf{79} (2026), no.~7,
  1673--1745, \href{https://doi.org/10.1002/cpa.70035}{doi:10.1002/cpa.70035}.

\bibitem[LXZ24]{LXZhard}
Chenguang Liu, Liping Xu, and An~Zhang, \emph{Rate of convergence of the {Kac}
  particle system for the {Boltzmann} equation with hard potentials}, 2024,
  \href{https://arxiv.org/abs/2409.04031}{arXiv:2409.04031}.

\bibitem[LXZ26]{LXZ}
\bysame, \emph{Quantitative propagation of chaos for the {Boltzmann} equation
  with moderately soft potentials}, 2026,
  \href{https://arxiv.org/abs/2607.13825}{arXiv:2607.13825}.

\bibitem[MM13]{MM}
St{\'e}phane Mischler and Cl{\'e}ment Mouhot, \emph{{Kac}'s program in kinetic
  theory}, Inventiones Mathematicae \textbf{193} (2013), no.~1, 1--147,
  \href{https://arxiv.org/abs/1107.3251v2}{arXiv:1107.3251v2}.

\bibitem[MMU20]{MMU}
Aleksandar Mijatovi{\'c}, Veno Mramor, and Ger{\'o}nimo {Uribe Bravo}, \emph{A
  note on the exact simulation of spherical {Brownian} motion}, Statistics \&
  Probability Letters \textbf{165} (2020), 108836,
  \href{https://doi.org/10.1016/j.spl.2020.108836}{doi:10.1016/j.spl.2020.108836},
  \href{https://arxiv.org/abs/1811.12107}{arXiv:1811.12107}.

\bibitem[Mos94]{Mosco}
Umberto Mosco, \emph{Composite media and asymptotic {Dirichlet} forms}, Journal
  of Functional Analysis \textbf{123} (1994), no.~2, 368--421,
  \href{https://doi.org/10.1006/jfan.1994.1093}{doi:10.1006/jfan.1994.1093}.

\bibitem[Nan97]{Nanbu}
K.~Nanbu, \emph{Theory of cumulative small-angle collisions in plasmas},
  Physical Review E \textbf{55} (1997), no.~4, 4642--4652,
  \href{https://doi.org/10.1103/PhysRevE.55.4642}{doi:10.1103/PhysRevE.55.4642}.

\bibitem[Ngu26]{Nguyen}
Toan~T. Nguyen, \emph{Tensorization defect in meanfield regimes}, 2026,
  \href{https://arxiv.org/abs/2612.18937}{arXiv:2612.18937}.

\bibitem[PPS19]{PPS}
Thierry Paul, Mario Pulvirenti, and Sergio Simonella, \emph{On the size of
  chaos in the mean field dynamics}, Archive for Rational Mechanics and
  Analysis \textbf{231} (2019), no.~1, 285--317,
  \href{https://doi.org/10.1007/s00205-018-1280-y}{doi:10.1007/s00205-018-1280-y}.

\bibitem[Sal20]{Salem}
Samir Salem, \emph{Derivation of the {Boltzmann} equation with moderately soft
  potentials from a perturbed {Nanbu} particles system}, 2020,
  \href{https://arxiv.org/abs/1910.01883v2}{arXiv:1910.01883v2}.

\bibitem[Tab25]{TabaryL}
C{\^o}me Tabary, \emph{Propagation of chaos for the {Landau} equation with very
  soft and {Coulomb} potentials}, 2025,
  \href{https://arxiv.org/abs/2506.15795v3}{arXiv:2506.15795v3}.

\bibitem[Tab26]{Tabary}
\bysame, \emph{Propagation of chaos for the {Boltzmann} equation with very soft
  potentials}, 2026,
  \href{https://arxiv.org/abs/2604.13855v1}{arXiv:2604.13855v1}.

\bibitem[Xu18]{Xu}
Liping Xu, \emph{Uniqueness and propagation of chaos for the {Boltzmann}
  equation with moderately soft potentials}, The Annals of Applied Probability
  \textbf{28} (2018), 1136--1189,
  \href{https://doi.org/10.1214/17-AAP1327}{doi:10.1214/17-AAP1327}.

\bibitem[YZ25]{YZ}
Tong Yang and Yu-Long Zhou, \emph{On the {Boltzmann} equation with strong
  kinetic singularity and its grazing limit from a new perspective},
  Mathematische Annalen \textbf{391} (2025), 4911--4995,
  \href{https://doi.org/10.1007/s00208-024-03046-w}{doi:10.1007/s00208-024-03046-w}.

\end{thebibliography}

\appendix

\section{Physical scattering and Fisher dissipation}\label{sec:app-a}

This appendix verifies~\eqref{eq:kernel} for inverse power laws and proves Fisher dissipation for the CBK equation.
Both use the spherical inequality defining $\Lambda_b$ in \S\ref{sec:kernel}.
For $\mathcal R=x\times\nabla_{\mathbb S^2}$, $\Delta u=u(y)-u(x)$ and $\md\pi=b(x\cdot y)\,\md x\,\md y$ with surface measure, it reads for smooth positive even $p$
\begin{equation}\label{eq:a-isv}
 \underbrace{\iint p(x)|\Delta\mathcal R\log p|^2\,\md\pi}_{\mathcal D_b(p)}
 \ \ge\ 2\Lambda_b
 \underbrace{\iint\frac{|\Delta p|^2}{p(x)+p(y)}\,\md\pi}_{\mathcal J_b(p)} .
\end{equation}

\subsection{The scattering integral and the Fisher gap}\label{sec:a-scattering}

The potential fixes $\gamma=1-4s$. The grazing limit in \S\ref{sec:uniform-landau} retains its angular law but varies $\gamma$ independently, so it needs a Fisher gap on the full strip.
\begin{lemma}[Inverse power laws]\label{lem:a-physical}
Let $b_s$ be the angular density of $U(x)=\kappa|x|^{-1/s}$, $\kappa>0$, normalized as in Remark~\ref{rem:angular}.
For $1/2\le s<1$, $r^\gamma b_s$ satisfies~\eqref{eq:kernel} with $\eta=7/5$ throughout $-1\le\gamma+2s\le0$. Uniformly in $s$,
\begin{equation}\label{eq:a-physical}
 \Lambda_{b_s}\ge1+\tfrac{13}{32}(2s)^{1+2s},\qquad
 c\le\frac{\theta^{2+2s} b_s(\cos\theta)}{1-s},
 \qquad
 \left\|\frac{\theta^{2+2s}b_s(\cos\theta)}{1-s}\right\|_{C^2([0,\pi])}\le C .
\end{equation}
\end{lemma}

For the physical law,~\eqref{eq:a-comparison} allows $a/A=(2s)^{1+2s}/8$ in Remark~\ref{rem:angular}. This can be as small as $1/8$, so the proof keeps the dependence on $s$ and uses $|\gamma|\le1+2s$.

\begin{proof}
To check the factor two in~\eqref{eq:a-isv}, take $u=\log p$ and $\mathcal K_b u(x)=\int\Delta u\,b(x\cdot y)\,\md y$ with the cutoff convention of \S\ref{sec:resolvent}.
Rotation invariance gives $[\mathcal R,\mathcal K_b]=0$, so the iterated carr\'e du champ in~\cite[Eqs.~(1.4), (4.4) and Lemma~B.2]{ISV} is
\[
 \tfrac12\mathcal K_b|\mathcal R u|^2-\mathcal R u\cdot\mathcal R\mathcal K_b u
 =\tfrac12\int|\Delta\mathcal R u|^2 b(x\cdot y)\,\md y .
\]
Pass from the cutoff identity by convergence of the squared differences.
Since $\mathcal R$ preserves evenness, folding leaves both sides of~\eqref{eq:a-isv} unchanged.
Imbert--Silvestre--Villani~\cite[Appendix~A]{ISV} used a numerical comparison with mixtures of heat kernels for inverse power laws. Here the comparison with $k_s(\cos\theta)=\sin^{-2-2s}(\theta/2)$ is analytic. Its heat kernel representation gives $\Lambda_{k_s}\ge17/4$.

\smallskip
\noindent\textbf{The cross section.}
In the units of Remark~\ref{rem:angular}, let $R_*$ be the distance of closest approach at impact parameter $\beta$. Conservation of energy and angular momentum gives
\[
 1=\frac{\beta^2}{R_*^2}+R_*^{-1/s},\qquad
 \frac{\pi-\theta}{2}
 =\int_{R_*}^{\infty}
 \frac{\beta\,\md R}{R^2\sqrt{1-\beta^2/R^2-R^{-1/s}}}.
\]
Mapping an incident annulus to a spherical zone gives the cross section $\beta|\md\beta/\md\theta|/\sin\theta$~\cite[Appendix~A.1]{ISV}.
Following Jang--Kepka--Nota--Vel\'azquez~\cite[\S2.1]{JKNV} (their $s-1$ is $1/s$ here), put $z=\beta/R_*$ and $u=R_*/R$. Then
\begin{equation}\label{eq:a-scattering}
\begin{gathered}
 \beta=z(1-z^2)^{-s},\qquad
 L_s=z^2(1-u^2)+(1-z^2)(1-u^{1/s}),\\
 A_s(z):=\frac{\pi-\theta}{2}=z\int_0^1 L_s^{-1/2}\,\md u,\qquad
 A_s'(z)=\int_0^1(1-u^{1/s})L_s^{-3/2}\,\md u .
\end{gathered}
\end{equation}
For $0\le z,u\le1$, both $1-u^2$ and $1-u^{1/s}$ lie between $1-u$ and $2(1-u)$.
Thus $L_s\asymp1-u$, with both $z$ derivatives $O(1-u)$. The integrand for $A_s'$ and its first two derivatives are bounded by $C(1-u)^{-1/2}$, giving
\[
 A_s(0)=0,\quad A_s(1)=\pi/2,\qquad c\le A_s'\le C,\quad \|A_s'\|_{C^2([0,1])}\le C .
\]
The inverse $z(\theta)$ is uniformly bounded in $C^3$ with $\md z/\md\theta=-1/(2A_s')$.
Substitution gives
\[
 \theta^{2+2s}\frac{\beta}{\sin\theta}
       \left|\frac{\md\beta}{\md\theta}\right|
 =\frac{z\theta}{\sin\theta}
    \left(\frac{\theta}{1-z^2}\right)^{1+2s}
    \frac{1+(2s-1)z^2}{2A_s'(z)} .
\]
All factors are uniformly positive and $C^2$ since $z\asymp\pi-\theta$, $1-z^2\asymp\theta$ and division by the distance to a zero at an endpoint averages the first derivative up to sign. The second angular moment is comparable to
\[
 \int_0^\pi(\sin\theta)^3\theta^{-2-2s}\,\md\theta
 \asymp\int_0^1\theta^{1-2s}\,\md\theta=\frac1{2(1-s)} .
\]
This proves the last two bounds in~\eqref{eq:a-physical} after normalization.
In particular the backward rate is finite. Adding the densities at $\theta$ and $\pi-\theta$ gives the size and derivative estimates of~\eqref{eq:kernel}.

\smallskip
\noindent\textbf{Comparison with Rutherford scattering.}
At $s=1$ the unnormalized formula~\eqref{eq:a-scattering} gives
\[
 L_1=(1-u)(1+z^2u),\qquad
 A_1(z)=2\arctan z,\qquad \beta=\tfrac12\cot(\theta/2).
\]
Thus $16\beta|\md\beta/\md\theta|/\sin\theta=k_1(\cos\theta)$. The second moment diverges at $s=1$, so compare the unnormalized laws for $1/2\le s<1$,
\begin{equation}\label{eq:a-comparison}
 k_s(\cos\theta)\le
 \frac{16\beta}{\sin\theta}\left|\frac{\md\beta}{\md\theta}\right|
 \le \frac8{(2s)^{1+2s}}\,k_s(\cos\theta).
\end{equation}
To prove this, compare the scattering laws at the same $0<z<1$. For $0\le u<1$,
\[
 1\le \frac{L_s}{L_1}\le\frac{1-u^{1/s}}{1-u}\le\frac1s .
\]
For $A_s'$ the ratio of integrands is $(1-u^{1/s})(L_1/L_s)^{3/2}/(1-u)$, between $(L_1/L_s)^{1/2}$ and $1/s$. Hence
\[
 \sqrt s\le A_s/A_1\le1,\qquad
 \sqrt s\le A_s'/A_1'\le 1/s .
\]
Integrating the derivative bound from $z$ to $1$ gives
$\pi/2-A_s\le(\pi/2-A_1)/s$.
Since $\sin t/t$ decreases on $(0,\pi/2]$, applying these bounds to the angles and their complements gives
\[
 1\le\frac{\sin A_1}{\sin A_s}\le s^{-1/2},\qquad
 1\le\frac{\cos A_s}{\cos A_1}\le s^{-1}.
\]
Writing $\alpha=2s-1$ and $t=z^2$, use $\sin A_1=2z/(1+t)$ and $\cos A_1=(1-t)/(1+t)$.
The ratio of the middle expression in~\eqref{eq:a-comparison} to $k_s$ equals
\[
 \frac{\sin A_1}{\sin A_s}\frac{A_1'}{A_s'}
 \left(\frac{\cos A_s}{\cos A_1}\right)^{1+2s}
 \frac{1+\alpha t}{(1+t)^\alpha}.
\]
The last factor has derivative $\alpha(1-\alpha)t/(1+t)^{1+\alpha}\ge0$, so it lies in $[1,(1+\alpha)/2^\alpha]$. The upper bound follows from
\[
 s^{-1/2}s^{-1/2}s^{-1-2s}\frac{1+\alpha}{2^\alpha}
 =\frac8{(2s)^{1+2s}} .
\]

For the lower bound, compare the angle and its derivative together.
Put $D=u-u^{1/s}\ge0$ and $J=\int_0^1 D L_s^{-3/2}\,\md u$.
Since $L_s-L_1=(1-t)D$, convexity of $x^{-1/2}$ gives $A_1-A_s\ge z(1-t)J/2$.
By~\eqref{eq:a-scattering} and $(L_s/L_1)^{3/2}-1\ge (L_s-L_1)/L_1$,
\[
 A_s'-A_1'
 =\int_0^1\!\left[D-(1-u)\big((L_s/L_1)^{3/2}-1\big)\right]L_s^{-3/2}\,\md u
 \le\left(1-\frac{1-t}{1+t}\right)J .
\]
Use $A_1'=2/(1+t)$ and $-(\cot x)'\ge1$ to get
\[
 \frac{A_s'}{A_1'}\le 1+tJ
 \le 1+\tan A_1(A_1-A_s)\le\frac{\tan A_1}{\tan A_s}.
\]
Thus one power of $\cos A_s/\cos A_1$ together with $\sin A_1/\sin A_s$ absorbs the derivative ratio, proving~\eqref{eq:a-comparison}.

\smallskip
\noindent\textbf{A positive mixture of heat kernels.}
Let $B$ be Brownian motion from $x\in\mathbb S^2$ with generator $\Delta_{\mathbb R^3}$. By the skew-product representation~\cite[\S1]{MMU}, $B_t=R_t Z_{\tau_t}$ with $R_t=|B_t|$ and $\tau_t=\int_0^t R_u^{-2}\,\md u$. Here $Z$ is spherical Brownian motion from $x$, independent of $R$, with generator $\Delta_{\mathbb S^2}$ and heat kernel $\mathcal H_t$. In dimension three $R$ stays positive, so $\tau_1<\infty$ almost surely.
Use $|Ry-x|^2=(R-1)^2+2R(1-x\cdot y)$ to cancel the radial exponential. Conditioning on $R$ and integrating in polar coordinates give, for measurable $\psi\ge0$,
\begin{equation}\label{eq:a-mixture}
\begin{aligned}
 \mathbb E\!\left[R_1^{s-2}e^{(R_1-1)^2/4}
       (\mathcal H_{\tau_1}\psi)(x)\right]
 &=\frac{1}{(4\pi)^{3/2}}\int_{\mathbb S^2}\psi(y)
         \int_0^\infty R^s e^{-R(1-x\cdot y)/2}\,\md R\,\md y\\
 &=\frac{\Gamma(1+s)}{(4\pi)^{3/2}}
       \int_{\mathbb S^2}\psi(y)k_s(x\cdot y)\,\md y .
\end{aligned}
\end{equation}
The radial law is independent of $x$, so $k_s=\int\mathcal H_t\,\md\rho(t)$ for a positive measure $\rho$. With $\Phi(q)=\int(1-e^{-qt})\,\md\rho(t)$, testing~\eqref{eq:a-mixture} against $1-\mathsf P_j(x\cdot y)\ge0$ gives the multiplier $\Phi(j(j+1))$ of $-\mathcal K_{k_s}$ by Tonelli. It is finite by \hyperlink{legendre-estimate}{quadratic cancellation}.

Combining Imbert--Silvestre--Villani~\cite[Proposition~9.3]{ISV} with Ji's bound $11/2$~\cite[Theorem~1.1]{Ji} gives $\Lambda_{k_s}\ge3\Phi(11)/\Phi(6)$. Since $\Phi(6)<\infty$, $\rho$ is finite on $[1/m,m]$. Approximate this restriction weakly by nonnegative densities on the same interval. Continuity of the heat kernel gives uniform convergence of the mixtures. Now apply monotone convergence in~\eqref{eq:a-isv} and $\Phi$ as $m\to\infty$.

To bracket $11$ by degrees two and three use the full kernel, since folding changes the odd multiplier. With $z=(1-\mu)/2$,
\[
 \frac{\Phi(12)}{\Phi(6)}
 =\frac{\int_0^1(12z-30z^2+20z^3)z^{-1-s}\,\md z}
        {\int_0^1 6z(1-z)z^{-1-s}\,\md z}
 =\frac{11+s^2}{3(3-s)}\ge\frac32 .
\]
Concavity now gives
\[
 \Lambda_{k_s}\ge3\,\frac{\Phi(11)}{\Phi(6)}
 \ge\frac12+\frac52\,\frac{\Phi(12)}{\Phi(6)}\ge\frac{17}4 .
\]

\smallskip
\noindent\hypertarget{angular-remainder}{\textbf{The contribution of the remainder.}}
At $s=1/2$ direct comparison gives $17/32$, short of the bound above one needed at $\gamma=-2$.
If $a\widehat k_s\le\hat b\le A\widehat k_s$, apply $\mathcal D\ge2\mathcal J$ from~\cite[Proposition~7.11]{ISV} to the nonnegative forward kernel $\mathbf1_{\{\mu\ge0\}}(\hat b-a\widehat k_s)$. By linearity,
\[
 \mathcal D_b-2\mathcal J_b
 \ge a(\mathcal D_{k_s}-2\mathcal J_{k_s})
 \ge\tfrac{13}2a\mathcal J_{k_s}\ge\tfrac{13a}{2A}\mathcal J_b .
\]
This proves the test in Remark~\ref{rem:angular}. Normalization preserves $a/A$, so~\eqref{eq:a-comparison} gives~\eqref{eq:a-physical}. Since $2s\ge1$ and $|\gamma|\le1+2s$,
\[
 4\Lambda_{b_s}-\gamma^2\ge4+\tfrac{13}8(2s)^2-(1+2s)^2
 =\tfrac75+\tfrac52(s-\tfrac45)^2 .\qedhere
\]
\end{proof}

\subsection{Dissipation for the one-particle equation}\label{sec:a-dissipation}

One update $\mathcal G_h g=\pi_1\mathcal P_h(g^{\otimes 2})$ determines the Fisher dissipation. In the coordinates $y,r,\omega$ of Section~\ref{sec:collision}, with $\Lambda=\sqrt{-\Delta_{\mathbb S^2}}$ acting on $\omega$, put
\begin{equation}\label{eq:a-S}
 \mathcal S(P)=\int_{\mathbb R^3}\!\int_0^\infty r^{\gamma-2}
 \big\|\Lambda^{1+s}\sqrt{P(y,r,\cdot)}\big\|_{L^2(\md\omega)}^2
 \,r^2\,\md r\,\md y .
\end{equation}

\begin{lemma}[Dissipation at finite collision rate]\label{lem:a-flow}
For $h>0$, any kernel of Theorem~\ref{thm:main} (including $s=1$) and any probability density $f_0$, the \hyperlink{limits-diagram}{one-particle CBK equation} has a unique probability solution $g^h\in C^1([0,\infty),L^1)$ given by
\begin{equation}\label{eq:cbk-flow}
 g_t^h=e^{-t/h}f_0+\int_0^t e^{-(t-a)/h}\mathcal G_h g_a^h\,\frac{\md a}{h}.
\end{equation}
It conserves momentum and energy for data of finite energy.
If $s<1$ and $I(f_0)<\infty$, then for every $t\ge0$,
\begin{equation}\label{eq:a-flow}
 I(g_t^h)+c\int_0^t
 \mathcal S\big(\mathcal P_h(g_u^h\otimes g_u^h)\big)\,\md u\le I(f_0)
\end{equation}
with $c>0$ depending only on the constants in~\eqref{eq:kernel}.
\end{lemma}

Lemma~\ref{lem:a-root} supplies the uniform constant. Section~\ref{sec:b-comparison} transfers~\eqref{eq:a-flow} to Boltzmann solutions.

\begin{proof}
\noindent\textbf{Construction.}
On continuous paths of probability densities on $[0,T]$, the right side of~\eqref{eq:cbk-flow} is a contraction in the norm $\sup_{t\le T}e^{-2t/h}\|g_t\|_1$. Indeed $\|\mathcal G_h g-\mathcal G_h p\|_1\le2\|g-p\|_1$, so the contraction factor is at most $2\int_0^\infty e^{-3u/h}\,\md u/h=2/3$. Iteration from the constant path $f_0$ gives the unique solution, which is $C^1$ by differentiation.

For finite energy, symmetry and conservation give $\int\phi\,\mathcal G_h g=\int\phi\,g$ for $\phi=v,|v|^2$. Lower semicontinuity bounds the energy of the limit by its initial value. Testing~\eqref{eq:cbk-flow} now gives the scalar equation $h\,\partial_t\int\phi\,g_t^h=0$ for both moments.

\smallskip
\noindent\textbf{Dissipation.}
Assume $s<1$. For smooth positive symmetric $P$ put $q=\mathcal P_hP$. Since $P-q=-h\mathcal L q$, convexity gives $J(P)-J(q)\ge-hJ'(q)[\mathcal L q]$ on each sphere. Use~\eqref{eq:fisher-balance} and~\eqref{eq:a-root} and integrate against $r^2\,\md r\,\md y$ to obtain
\begin{equation}\label{eq:a-step}
 I(\mathcal P_hP)+2ch\,\mathcal S(\mathcal P_hP)\le I(P).
\end{equation}
This extends to all symmetric densities by the approximation in \S\ref{sec:fisher}. Indeed $L^1$ convergence gives $L^2$ convergence of square roots, and truncating~\eqref{eq:a-S} to compact radial intervals in $(0,\infty)$ and finite harmonic sums gives lower semicontinuity.

By symmetry and Cauchy--Schwarz, $2I(\mathcal G_h g)\le I(\mathcal P_h(g^{\otimes2}))$. Since $I(g^{\otimes2})=2I(g)$,~\eqref{eq:a-step} gives
\[
 I(\mathcal G_h g)+ch\,\mathcal S\big(\mathcal P_h(g^{\otimes2})\big)\le I(g).
\]
Convexity and lower semicontinuity bound the Fisher information of every iterate and its limit by $I(f_0)$. Let $Z$ be the absolutely continuous solution of $hZ'+Z=I(\mathcal G_h g_t^h)$ with $Z(0)=I(f_0)$. Its integral formula uses the same weights as~\eqref{eq:cbk-flow}, so convexity gives $I(g_t^h)\le Z(t)$. Thus almost everywhere
\[
 hZ'(t)=I(\mathcal G_h g_t^h)-Z(t)
 \le I(\mathcal G_h g_t^h)-I(g_t^h)
 \le -ch\,\mathcal S\big(\mathcal P_h(g_t^h\otimes g_t^h)\big).
\]
Integration gives~\eqref{eq:a-flow}.
\end{proof}

\subsection{From logarithmic derivatives to the square root}\label{sec:a-root}

A bound at each scattering angle gives the $1+s$ derivatives required in~\eqref{eq:a-step} with a constant uniform as $s\uparrow1$.

\begin{lemma}\label{lem:a-root}
Let $p$ be smooth and positive on $\mathbb S^2$ and put $u=\sqrt p$.
For the rotation invariant probability average $\mathbb E_\theta$ over pairs $(x,y)$ at angle $0<\theta\le\pi/2$,
\begin{equation}\label{eq:a-angle}
 \mathbb E_\theta|\Delta\mathcal R u|^2
 \le C\mathcal D_\theta,\qquad
 \mathcal D_\theta=\mathbb E_\theta p_x|\Delta\mathcal R\log p|^2 .
\end{equation}
If $p$ is even and $\hat b_s(\cos\theta)\ge c(1-s)(\sin\theta)^{-2-2s}$, then uniformly for $0<s<1$,
\begin{equation}\label{eq:a-root}
 \big\|\Lambda^{1+s}\sqrt p\big\|_2^2\le C\mathcal D_{b_s}(p).
\end{equation}
The same bound holds without parity if $b_s$ itself satisfies the forward lower bound.
\end{lemma}

Tabary~\cite[Theorem~1.7]{Tabary} proved a square-root estimate for fractional heat flow on the sphere with a constant depending on $s$.
Here only the summation over angles uses the lower bound on the kernel.

\begin{proof}
Set $\ell=\sin\theta$ and $Z=\ell\mathcal R\log p$. On $u_x\le u_y$,
\[
 2\ell\,\Delta\mathcal R u=u_x\Delta Z+(u_y-u_x)Z_y .
\]
The first term costs at most $\ell^2\mathcal D_\theta$ in mean square. The square of the second is $p_y d^2|Z_y|^2$, where $d=1-u_x/u_y\in[0,1]$.
For small gradients Young's inequality leads to fourth powers of $d$ and $|Z_y|$. For large gradients $d\le1$ leaves only a second power of $|Z_y|$.

\smallskip
\noindent\textbf{An identity on the circle.}
Fix $y$ and rotate $x$ about $y$ at unit angular speed. With $\tau=(y\times x)/\ell$ and $\nu=x\times\tau=(y-\cos\theta\,x)/\ell$,
\[
 x'=\ell\tau,\qquad \nu'=-\cos\theta\,\tau,\qquad p_x'=p_x(Z_x\cdot\nu).
\]
For continuous $J\colon\mathbb R^3\to\mathbb R^3$, the derivative of $p_x\,\nu\cdot J(Z_y)$ has zero mean. Conditional on $x$, both $\nu$ and $\tau$ are uniform on the unit tangent circle, so $\mathbb E_\theta[(Z_x\cdot\nu)\nu-\cos\theta\,\tau\mid x]=Z_x/2$. Subtract the zero mean to obtain
\begin{equation}\label{eq:a-difference}
 \tfrac12\mathbb E_\theta p_x Z_x\cdot J(Z_x)
 =\mathbb E_\theta p_x\big[(Z_x\cdot\nu)\nu-\cos\theta\,\tau\big]
      \cdot\big[J(Z_x)-J(Z_y)\big].
\end{equation}

To capture both powers take $J(z)=z|z|^2/(1+|z|^2)$ in~\eqref{eq:a-difference}. This gives
\begin{equation}\label{eq:a-gradient}
 B:=\mathbb E_\theta p_x\Psi(|Z_x|)
 \le C\ell^2\mathcal D_\theta,\qquad \Psi(q)=\frac{q^4}{1+q^2}.
\end{equation}
Indeed, $\|J'(z)\|\le C\min(1,|z|^2)$ gives
\[
 (1+|a|)|J(a)-J(b)|
 \le C|a-b|\big(\sqrt{\Psi(|a|)}+|a-b|\big).
\]
For $|a|\ge1$ use the global Lipschitz bound. Otherwise use $\min(1,|z|^2)\le2|a|^2+2|a-b|$ along the segment.
Thus~\eqref{eq:a-difference} and Cauchy--Schwarz give
$B/2\le C\ell\sqrt{\mathcal D_\theta B}+C\ell^2\mathcal D_\theta$, proving~\eqref{eq:a-gradient}.

\smallskip
\noindent\textbf{The increment along the arc.}
On $u_x\le u_y$ follow the short arc $z_t$ from $x$ to $y$ at speed $\theta$. Truncating $u(z_t)/u_y$ at one preserves the endpoint difference $d$ and bounds the absolute derivative almost everywhere by
\[
 c_t|Z(z_t)|,\qquad c_t=\mathbf1_{\{u(z_t)\le u_y\}}\frac{\theta u(z_t)}{2\ell u_y}\le1 .
\]
Here $\theta\le2\ell$. Since $h\mapsto h^2/(1+h)$ is increasing and convex on $[0,\infty)$, so is $\Psi$, with $\Psi(cq)\le c^2\Psi(q)$ for $0\le c\le1$.
Jensen's inequality gives
\[
 \tfrac12 p_y d^4\le p_y\Psi(d)\le\int_0^1 p(z_t)\Psi(|Z(z_t)|)\,\md t .
\]
For $0\le d\le1$, $d^2q^2\le C(d^4+\Psi(q))$ by Young's inequality for $q\le1$ and $\Psi(q)\ge q^2/2$ otherwise.
Dropping the ordering restriction on the nonnegative right side and using uniformity of $z_t$ under $\mathbb E_\theta$ yields
\[
 \mathbb E_\theta\mathbf1_{\{u_x\le u_y\}}(u_y-u_x)^2|Z_y|^2
 \le CB\le C\ell^2\mathcal D_\theta .
\]
Symmetry proves~\eqref{eq:a-angle}.

\smallskip
\noindent\textbf{Summing over angles.}
On degree $j$ write $\lambda_j^2=j(j+1)$. Rotations preserve degree, $\|\mathcal R u_j\|_2^2=\lambda_j^2\|u_j\|_2^2$ and the circular average has multiplier $\mathsf P_j(\cos\theta)$ by \S\ref{sec:resolvent}. Thus
\[
 4\pi\,\mathbb E_\theta|\Delta\mathcal R u|^2
 =2\langle\mathcal R u,(\mathrm{Id}-\mathcal C_\theta)\mathcal R u\rangle
 =2\sum_{j\ge1}\lambda_j^2(1-\mathsf P_j(\cos\theta))\|u_j\|_2^2 .
\]
Let $\lambda$ be the polar measure of the folded kernel for even $p$, and of the forward restriction otherwise. For $P(\theta)=\mathsf P_j(\cos\theta)$, the \hyperlink{legendre-estimate}{Legendre estimate in \S\ref*{sec:resolvent}} gives $1-P\ge\lambda_j^2\theta^2/8$ for $\theta\le1/\lambda_j$. Thus
\[
 \int_0^{\pi/2}(1-P)\,\md\lambda
 \ge c(1-s)\lambda_j^2\int_0^{1/\lambda_j}\theta^{1-2s}\,\md\theta
 =\tfrac c2\lambda_j^{2s}.
\]
Integrating~\eqref{eq:a-angle} gives~\eqref{eq:a-root}, since
\[
 \|\Lambda^{1+s}u\|_2^2=\sum_{j\ge1}\lambda_j^{2+2s}\|u_j\|_2^2
 \le 4\pi C\int_0^{\pi/2}\mathcal D_\theta\,\md\lambda\le C\mathcal D_{b_s}(p).\qedhere
\]
\end{proof}

\section{The limits of the particle systems}\label{sec:app-c}

Section~\ref{sec:c-fixed} justifies the limits in \S\ref{sec:endpoints}. Sections~\ref{sec:c-flow}--\ref{sec:c-diagram} give the mean-field limit uniformly in $h$.

\subsection{Regularization and grazing limits at fixed particle number}\label{sec:c-fixed}

Both limits at fixed $N$ follow from Mosco convergence of the summed pair forms~\cite{Mosco}.

\begin{lemma}\label{lem:fixed-n}
Fix $N\ge2$, $T<\infty$ and an initial density on $\mathbb R^{3N}$. For each kernel of Theorem~\ref{thm:main},
\begin{equation}\label{eq:fixed-n}
 \lim_{h\downarrow0}\sup_{t\le T}
 \|F_t^{N,h,\gamma,s}-F_t^{N,0,\gamma,s}\|_1=0 .
\end{equation}
For exchangeable data, let $s_n\uparrow1$, $\gamma_n\to\beta\in[-3,-2]$ in the admissible strip, with~\eqref{eq:kernel} uniform. Then
\begin{equation}\label{eq:fixed-n-grazing}
 \lim_{n\to\infty}\sup_{0\le h\le1}\sup_{t\le T}
 \|F_t^{N,h,\gamma_n,s_n}-F_t^{N,h,\beta,1}\|_1=0 .
\end{equation}
This includes~\eqref{eq:diffusion-sequence}. No ordering of $\gamma_n$ and $\beta$ or uniform bound on the backward rate is needed.
\end{lemma}

\hypertarget{odd-mode}{\textbf{Why exchangeability matters.}}
Take $N=2$, $h=0$ and $\gamma=\beta=-2$. For any admissible $\hat b_s$ set $b_s(\mu)=(1+\mu)\hat b_s(\mu)/2$. This preserves~\eqref{eq:kernel}, including the gap for even densities, and gives $2\pi\int_{-1}^0 b_s\,\md\mu\le2$. Since $(1-\mu)b_s(\mu)=(1-\mu^2)\hat b_s(\mu)/2$, the degree-one mode decays at rate $4r^{-2}$ for every $s<1$ and $2r^{-2}$ at $s=1$. Thus~\eqref{eq:fixed-n-grazing} fails for the initial density proportional to $\mathbf1_{\{|y|<1,\,1<r<2\}}(1+\omega\cdot e/2)$, where $y=(v_1+v_2)/2$ and $e$ is any unit vector.

\begin{proof}
On the invariant ball $|\bm v|\le R$ write $v_i-v_j=r_{ij}\omega_{ij}$ and let $U_{ij,\ell}$ be the degree-$\ell$ projection of $U\in L^2$ in $\omega_{ij}$. With $a_\ell$ from \S\ref{sec:resolvent}, or $a_\ell(r)=r^\gamma\ell(\ell+1)$ at $s=1$, the form is
\begin{equation}\label{eq:particle-form}
 \mathcal E_h(U)=\frac1{N-1}\sum_{i<j}\sum_{\ell\ge0}
 \int_{|\bm v|\le R}
 \frac{a_\ell(r_{ij})}{1+h a_\ell(r_{ij})}
 |U_{ij,\ell}|^2\,\md\bm v .
\end{equation}
Use the original kernel at fixed $s$ and the fold in the grazing limit. The folded multipliers satisfy $a_\ell(r)\le Cr^\gamma\ell(\ell+1)$ by \S\ref{sec:resolvent}. Folding changes them by at most $4\pi r^\gamma\int_{-1}^0 b_s(\mu)\,\md\mu$ and preserves $a_0=0$.

Each pair form is closed by diagonalization, hence so is their sum on the common domain. It represents $-\mathcal L_{N,h}$ for $h>0$ and defines the BK semigroup at $h=0$.

\smallskip
\noindent\textbf{Convergence of the forms.}
Let $h_n\to h_*\in[0,1]$ with the kernel fixed or varying as in~\eqref{eq:fixed-n-grazing}. Denote the forms by $\mathcal E_n,\mathcal E_*$. In the grazing case,
\[
 \sin^2\theta\,\md\hat\lambda_{s_n}\rightharpoonup4\delta_0,
 \qquad
 \lim_{\theta\to0}\frac{1-\mathsf P_\ell(\cos\theta)}{\sin^2\theta}
 =\frac{\ell(\ell+1)}4
\]
by~\eqref{eq:kernel}, which gives mass $O(1-s_n)$ away from zero, and $\mathsf P_\ell'(1)=\ell(\ell+1)/2$.
On $\ell\le J$, $r_{ij}\ge\varepsilon$ the multipliers in~\eqref{eq:particle-form} converge uniformly on the ball. For $U_n\rightharpoonup U$ in $L^2$, weak lower semicontinuity followed by $J\uparrow\infty$, $\varepsilon\downarrow0$ gives $\mathcal E_*(U)\le\liminf_n\mathcal E_n(U_n)$~\cite[Definition~2.1.1]{Mosco}.

For recovery, all multipliers are bounded by $C_R r^{-3}\ell(\ell+1)$. For smooth $V$ on the closed ball, Parseval on each sphere reduces this majorant to $C_R r_{ij}^{-3}|\nabla_{\omega_{ij}}V|^2=O(r_{ij}^{-1})$ after angular integration. Thus the forms are densely defined and $\mathcal E_n(V)\to\mathcal E_*(V)$ by domination, even when $\gamma_n<\beta$. Using the core below, take $V_j\to U$ in the limit form norm and let $j(n)\uparrow\infty$ so slowly that $|(\mathcal E_n-\mathcal E_*)(V_{j(n)})|\le1/j(n)$.

\smallskip
\noindent\textbf{A common core.}
Only $h=0$ needs proof. Extend $U$ by zero outside the ball. Convolution with a smooth radial mollifier $\varphi_\varepsilon$ supported in $B_\varepsilon\subset\mathbb R^{3N}$ commutes with rotations of $v_i-v_j$ at fixed $v_i+v_j$, hence with each degree projection. Since $a_\ell(r)=r^\gamma a_\ell(1)$ and $a_0=0$, it suffices to prove convergence in $L^2(r^\gamma\,\md\bm v)$ for $F=U_{ij,\ell}$, $\ell\ge1$, with a bound independent of $\ell$. Here $r=r_{ij}$.

At the nonintegrable endpoint $r^{-3}$ use the zero angular mean of $F$. The convolution vanishes on $r=0$. For $r<\varepsilon$ comparison with the nearest point of this diagonal and Cauchy--Schwarz give
\[
 |(\varphi_\varepsilon*F)(\bm v)|^2\le
 C\frac{r^2}{\varepsilon^2}\,\varepsilon^{-3N}
 \int_{B_{2\varepsilon}(\bm v)}|F|^2\,\md\bm w .
\]
On $r\ge\varepsilon$ Jensen's inequality gives the same bound without $r^2/\varepsilon^2$.
Integrate against $r^\gamma$ and interchange the integrals. On $r<\varepsilon$ the inner integral of the weight with the extra factor is $O(\varepsilon^{3N+\gamma})$ and $r_{ij}(\bm w)\le4\varepsilon$. On $r\ge\varepsilon$ one has $r_{ij}(\bm w)\le4r$. Both regions therefore cost at most $C\int r^\gamma |F|^2\,\md\bm v$.
For $\mathbf1_{\{r>a\}}F$, mollifications vanish on $r<a/2$ for $\varepsilon<a/4$, so ordinary $L^2$ convergence suffices. The cutoff preserves zero angular mean. Use the uniform bound as $a\downarrow0$, then sum by domination.

Since collisions conserve energy, truncation to growing balls gives $C_c^\infty(\mathbb R^{3N})$ as a core for the full Dirichlet form of the BK process~\cite{FOT}.

\smallskip
\noindent\textbf{From forms to densities.}
Mosco~\cite[Corollary~2.6.1]{Mosco} gives strong $L^2$ convergence of semigroups, hence $L^1$ convergence on the ball, uniformly on $[0,T]$. \hypertarget{bk-semigroup}{At fixed kernel the limit $h\downarrow0$} preserves positivity, constants, mass and consistency on nested balls. $L^1$ contraction extends convergence by density.

For the original generator at fixed kernel, azimuthal cancellation on the forward hemisphere and the finite backward rate give $|\mathcal L_{ij}\Phi|\le C_{\Phi,B} r_{ij}^{\gamma+1}$ on a ball containing the support of $\Phi\in C_c^\infty(\mathbb R^{3N})$, and zero outside. The same integrable bound holds at $s=1$, even for $\gamma=-3$. Commutation on each sphere and Lemma~\ref{lem:binary-kernel} (heat flow at $s=1$) give
\[
 \mathcal L_{N,h}\Phi
 =\frac1{N-1}\sum_{i<j}\mathcal P_{ij,h}\mathcal L_{ij}\Phi
 \longrightarrow\mathcal L_N\Phi\quad\text{in }L^1 .
\]
Letting $h\downarrow0$ in $e^{t\mathcal L_{N,h}}\Phi-\Phi=\int_0^t e^{a\mathcal L_{N,h}}\mathcal L_{N,h}\Phi\,\md a$ identifies the $L^1$ generator~\eqref{eq:bk} on these tests.

For exchangeable data folding preserves the law by \S\ref{sec:resolvent} and~\eqref{eq:fixed-n}. Along every $h_n\to h_*$ both laws in~\eqref{eq:fixed-n-grazing} therefore converge to $F_t^{N,h_*,\beta,1}$ uniformly in time. Compactness gives uniformity in $h$.
\end{proof}

\subsection{The mean-field limit at fixed \texorpdfstring{$h$}{h}}\label{sec:c-flow}

The marginal equations separate the initial discrepancy from the error of order $1/N$ at fixed $h,k,t$.

\begin{lemma}\label{lem:c-flow}
For $h>0$ let $g^h$ be as in Lemma~\ref{lem:a-flow}. Start CBK from an exchangeable density $F_0^N$ with $\mathcal H_0^N<\infty$. For $t\ge0$, $1\le k\le N$, the $k$-particle marginal satisfies
\begin{equation}\label{eq:fixed-h}
\|F_k-(g_t^h)^{\otimes k}\|_1
 \le\min\left\{2,\sqrt{\frac{2k\mathcal H_0^N}N}\,e^{t/(2h)}+\frac{k(k+1)}{N-1}(e^{2t/h}-1)\right\}.
\end{equation}
\end{lemma}

\begin{proof}
Let $\mathcal K_i$ update labels $i,k+1$ and integrate out the last velocity. Then $G_k=(g_t^h)^{\otimes k}$ satisfies $(h\partial_t+k)G_k=\sum_{i=1}^k\mathcal K_iG_{k+1}$. In~\eqref{eq:cbk} each label has $N-k$ external partners. Each internal pair counts once in the generator and twice in $kF_k$. Thus
\[
 (h\partial_t+k)F_k
 =\frac{N-k}{N-1}\sum_{i=1}^k \mathcal K_i F_{k+1}
  +\frac1{N-1}\sum_{1\le i<j\le k}(\mathcal P_{ij,h}+\mathrm{Id})F_k .
\]
Subtract. The internal term and the missing fraction of the product gain each have mass $k(k-1)/(N-1)$. By contractivity of $\mathcal K_i$, $d_k=\|F_k-G_k\|_1$ satisfies almost everywhere
\[
 (h\partial_t+k)d_k\le\frac{k(N-k)}{N-1}d_{k+1}+\frac{2k(k-1)}{N-1},
 \qquad d_k(0)\le\sqrt{2k\mathcal H_0^N/N} ,
\]
omitting the external term at $k=N$. The initial bound follows from Remark~\ref{rem:chaos}. The two summands $a_k,b_k$ in~\eqref{eq:fixed-h}, in that order, satisfy
\[
 (h\partial_t+k)a_k=(k+\tfrac12)a_k\ge k a_{k+1},\qquad
 (h\partial_t+k)b_k=kb_{k+1}+\frac{2k(k+1)}{N-1}.
\]
Downward induction with integrating factor $e^{kt/h}$ gives $d_k\le a_k+b_k$, proving~\eqref{eq:fixed-h}.
\end{proof}

\subsection{Convergence uniform in the mean duration}\label{sec:c-diagram}

For small $h$, the diagonal and the lower arrow in the \hyperlink{limits-diagram}{diagram} control the left vertical limit.

\begin{lemma}\label{lem:c-uniform}
Under Theorem~\ref{thm:main} set $g_t^{0,\gamma,s}=f_t^{\gamma,s}$ and $R=N/(1+\mathcal H_0^N)$. Uniformly in $(\gamma,s)$ and $1\le k\le N$,
\begin{equation}\label{eq:uniform-marginals}
\sup_{0\le h\le1}\sup_{t\le T}
 \big\|(F_t^{N,h,\gamma,s})_k-(g_t^{h,\gamma,s})^{\otimes k}\big\|_1
 \le C_T\sqrt{\frac{k}{\log(e+R)}} .
\end{equation}
For every sequence in~\eqref{eq:fixed-n-grazing},
\begin{equation}\label{eq:uniform-flow}
\lim_{n\to\infty}\sup_{0\le h\le1}\sup_{t\le T}
 \|g_t^{h,\gamma_n,s_n}-g_t^{h,\beta,1}\|_1=0 .
\end{equation}
\end{lemma}

\begin{proof}[Proof of Lemma~\ref{lem:c-uniform} and Corollary~\ref{cor:one-particle}]
\hypertarget{one-particle-proof}{For the one-particle bounds}, take $F_0^N=f_0^{\otimes N}$. At fixed $h>0$,~\eqref{eq:fixed-h} gives $F_1\to g_t^h$ in $L^1$. By Remark~\ref{rem:chaos} and lower semicontinuity, for either reference $u_t$,
\[
 D_{\mathrm{KL}}(g_t^h\,\|\,u_t)
 \le\liminf_{N\to\infty}\frac1N
 D_{\mathrm{KL}}(F_t^{N,h,\gamma,s}\,\|\,u_t^{\otimes N}).
\]
Thus~\eqref{eq:boltzmann-bound} and~\eqref{eq:landau-bound} give the first two estimates of Corollary~\ref{cor:one-particle}. The third follows from Lemma~\ref{lem:renyi} at $\beta=\gamma$ for $s<1$ and equality at $s=1$.

\noindent\textbf{Uniformity in $h$.}
Put $L=\log(e+R)$. For~\eqref{eq:uniform-marginals} it suffices to take $R\ge1$ and $k\le L$ since the distance is at most two.
If $h\le4(1+T)/L$, compare both laws with $(f_t^{\gamma,s})^{\otimes k}$. By Remark~\ref{rem:chaos},~\eqref{eq:boltzmann-bound} and additivity for products in Corollary~\ref{cor:one-particle}, the combined error is at most
\[
 C_T\sqrt{k}\left(\sqrt h+\frac1{\sqrt R}+\frac{\log^2(e+N)}{\sqrt N}\right)
 \le C_T\sqrt{k/L},
\]
since $R\le N$. Otherwise $e^{2T/h}\le\sqrt{e+R}$, so~\eqref{eq:fixed-h} gives $C(\sqrt k\,R^{-3/8}+k^2/\sqrt R)\le C\sqrt{k/L}$.

For~\eqref{eq:uniform-flow} use product data. By~\eqref{eq:uniform-marginals} replacing both laws by first marginals costs $2C_T/\sqrt{\log(e+N)}$. Apply~\eqref{eq:fixed-n-grazing} at fixed $N$, then let $N\to\infty$.
\end{proof}

\end{document}